\documentclass[reqno,english]{amsart}
\usepackage{babel}
\usepackage{amsfonts,amsmath,amssymb,amsthm,mathtools}
\usepackage{color}
\usepackage[colorlinks=true]{hyperref}
\definecolor{equationlink}{rgb}{0.57,0.06,0.06}
\definecolor{citationlink}{rgb}{0,0.34,0.16}
\hypersetup{
  linkcolor=equationlink,citecolor=citationlink,urlcolor=black,
  pdfauthor={Senping Luo and Juncheng Wei},
  pdftitle={BCC crystallization for three-point periodic Coulomb systems}
}

\let\oldbibliography\thebibliography
\renewcommand{\thebibliography}[1]{%
  \oldbibliography{#1}%
  \setlength{\itemsep}{0pt}%
}
\numberwithin{equation}{section}
\newtheorem{theorem}{Theorem}[section]
\newtheorem{lemma}[theorem]{Lemma}
\newtheorem{proposition}[theorem]{Proposition}
\newtheorem{corollary}[theorem]{Corollary}
\theoremstyle{definition}
\newtheorem{numclaim}[theorem]{Numerical claim}
\newtheorem{numlemma}[theorem]{Numerical lemma}
\theoremstyle{plain}
\allowdisplaybreaks[2]
\begin{document}

\title[On BCC crystallization for three-point periodic Coulomb systems]
{\bfseries On BCC crystallization for three-point periodic Coulomb systems}

\author{Senping Luo}
\author{Juncheng Wei}

\address[S.~Luo]{School of Mathematics and Statistics, Jiangxi Normal University,
Nanchang 330022, China}
\address[J.~Wei]{Department of Mathematics, The Chinese University of Hong Kong,
Shatin, NT, Hong Kong}

\email[S.~Luo]{luosp1989@163.com}
\email[J.~Wei]{wei@math.cuhk.edu.hk}

\subjclass[2020]{Primary 82B20, 52C07. Secondary 49K30, 65G30}
\keywords{Crystallization, Coulomb energy, periodic point sets, BCC lattice, stability}

\begin{abstract}
We settle the three-site case of the open problem posed by Muratov
and Novaga \cite[Section~7]{MN}. Among unions of three distinct
translates of a lattice in $\mathbb R^3$ at fixed density, the
body-centred cubic lattice (BCC) uniquely minimizes the Coulomb
energy up to rigid motions.
We classify the minimizing triples and prove a quadratic stability
estimate uniform in the period lattice. This gives a three-site
form of the renormalized energy conjecture of Petrache and Serfaty
\cite[p.~505]{PS}. Stability persists under weak Yukawa screening.
For Riesz exponents near one, we prove the three-site analogue of
the generalized Abrikosov conjecture \cite[(1.18)]{CP}
(Lewin's Conjecture~35 \cite{Lewin}). In this range we also
extend the BCC conclusion of B\'etermin, \v{S}amaj and Trav\v{e}nec
\cite[Conjecture~1]{BST} to three-site periodic configurations.

\end{abstract}
\maketitle

\section{Introduction}

In three dimensions, the body-centred cubic lattice (BCC) is the
conjectured ground state of classical Coulomb jellium. Here identical
point charges interact through the potential $1/|x|$ in a uniform
neutralizing background. The crystallization problem for this model
goes back to Wigner \cite{Wigner}.

Muratov and Novaga \cite[Section~7]{MN} asked whether BCC minimizes
the Coulomb energy per particle among all periodic configurations
of a given density. We settle this question for configurations with
three charges per period cell.

Every Bravais lattice is the disjoint union of three translates of
an index-three sublattice. If we move these translates independently,
their union need no longer be a lattice. We prove that at a minimum
the vector joining any two of the three sites is itself a period of
the entire configuration. Thus the three translates form a single
Bravais lattice, which we show is congruent to BCC.

Let $\Lambda\subset\mathbb R^3$ be a lattice of covolume $V$. Its mean-zero
Green function and the regular part at the pole are given by
\[
 -\Delta G_\Lambda=4\pi(\delta_0-V^{-1}),\qquad
 \int_{\mathbb R^3/\Lambda}G_\Lambda=0,\qquad
 R_\Lambda=\lim_{x\to0}\big(G_\Lambda(x)-|x|^{-1}\big).
\]
Let $p_1,\ldots,p_n$ represent distinct sites on $\mathbb R^3/\Lambda$.
For unit charges at these sites and a uniform background of density
$-\rho=-n/V$, we write
\begin{equation}\label{eq:energy}
 X=\bigcup_{j=1}^n(\Lambda+p_j),\qquad
 e(X)=\tfrac12 R_\Lambda+\frac1n\sum_{1\le i<j\le n}G_\Lambda(p_i-p_j).
\end{equation}
The energy per particle is independent of the period cell and
satisfies $e(tX)=t^{-1}e(X)$ for $t>0$.

Let $B_0$ be the body-centred cubic lattice (BCC) of density two
and $B$ its rescaling to unit density,
\[
 B_0=\mathbb Z^3\cup\big(\mathbb Z^3+\tfrac12(1,1,1)\big),\qquad
 B=2^{1/3}B_0.
\]

\begin{theorem}[BCC crystallization for three sites]\label{thm:main}
Let $\Lambda$ have covolume three. For any three distinct sites on
$\mathbb R^3/\Lambda$ we have
\[
                       e(X)\ge e(B).
\]
Equality holds if and only if $X$ is congruent to the body-centred
cubic lattice $B$ of unit density.
\mbox{Equivalently,} there is an orthogonal map $Q$ such that
$\Lambda$ is an index-three sublattice of $QB$ and
\[
 \{p_1,p_2,p_3\}=p_1+\{0,h,-h\}\quad\text{in }\mathbb R^3/\Lambda,
\]
where $h$ generates the cyclic group $QB/\Lambda$.
\end{theorem}

On a fixed torus a minimum exists since collisions have infinite
energy. Exactly three isometry classes of tori attain $e(B)$.
They admit one, one and two minimizing triples, respectively,
up to translation and permutation (Proposition~\ref{prop:classes}).

\subsection*{Distance to a lattice triple}
The $26$ points $h$ of order three on $\mathbb R^3/\Lambda$
occur in opposite pairs. They give thirteen extensions
$L_h=\Lambda+\mathbb Zh$, where any lift of $h$ gives the same lattice.
Read the site indices cyclically, $p_{j+3}=p_j$, and put
\[
 T_h^2=\frac13\sum_{j=1}^3
       \operatorname{dist}(p_{j+1}-p_j-h,\Lambda)^2 .
\]
Here $\operatorname{dist}(v,\Lambda)=\min_{\ell\in\Lambda}|v-\ell|$.
Reversing the cycle interchanges $h$ and $-h$. Unless otherwise
specified, $\min_h$ ranges over all $26$ points of order three.

\begin{theorem}[Global comparison on a fixed torus]\label{thm:global}
There is an absolute constant $c>0$ such that, on every torus
of volume three,
\begin{equation}\label{eq:global}
 e(X)-e(B)\ \ge\ c\min_h\big\{e(L_h)-e(B)+T_h^2\big\}.
\end{equation}
In particular,
\[
 c\min_h\big(e(L_h)-e(B)\big)
 \ \le\ \min_{p_1,p_2,p_3}e(X)-e(B)
 \ \le\ \min_h\big(e(L_h)-e(B)\big).
\]
\end{theorem}

The constant is uniform even for degenerating tori. By
Lemma~\ref{lem:threepairs},
\[
 e(X)-e(B)\ge c'\sum_{j=1}^3
 \operatorname{dist}(2p_j-p_{j-1}-p_{j+1},\Lambda)^2 .
\]
The sum vanishes precisely for lattice triples. In \eqref{eq:global}
the exponent two is sharp at both ends, by perturbing a single site
of BCC and by taking long thin cells (Section~\ref{sec:stability}).

\subsection*{Riesz and Yukawa interactions}
For $0<s<3$ and $\kappa\ge0$ put
\begin{align}
 E_{s,\kappa}(X)&=\frac{\pi^{s/2}}{2\Gamma(s/2)}
 \int_0^\infty t^{s/2-1}\mathrm e^{-\kappa^2/(4\pi t)}
 \big(\Theta_X(t)-1-\rho t^{-3/2}\big)\,dt,\label{eq:mellin}\\
 \Theta_X(t)&=\frac1n\sum_{i,j=1}^n\sum_{\ell\in\Lambda}
             \mathrm e^{-\pi t|\ell+p_i-p_j|^2}.\notag
\end{align}
Then $E_{1,0}=e$, while $E_{s,0}$ and $E_{1,\kappa}$ correspond to
$r^{-s}$ and $\mathrm e^{-\kappa r}/r$ with a neutralizing background.
For $|s-1|+\kappa$ small we prove quadratic stability of BCC under
strain and displacement (Corollary~\ref{cor:perturb}). On any torus
with $\min_h E_{s,\kappa}(L_h)$ sufficiently close to
$E_{s,\kappa}(B)$, every minimizer is a lattice triple
(Theorem~\ref{thm:tori}).

\subsection*{Relation to crystallization}
For $n$ sites, integration by parts outside the balls $B_r(p_j)$ gives
\[
 8\pi e(X)=\lim_{r\downarrow0}\left(
 \frac1n\int_{(\mathbb R^3/\Lambda)\setminus\bigcup_{j=1}^n B_r(p_j)}
 \Big|\sum_{j=1}^n\nabla G_\Lambda(x-p_j)\Big|^2\,dx-\frac{4\pi}r\right).
\]
Indeed, the volume term tends to zero by the mean-zero condition.
At $p_i$ the boundary integral divided by $4\pi$ equals
$r^{-1}+R_\Lambda+\sum_{1\le j\le n,\,j\ne i}G_\Lambda(p_i-p_j)+o(1)$.
At unit density the limit is the renormalized energy of Petrache
and Serfaty \cite[Proposition~1.5]{PS}. Thus \eqref{eq:global}
also bounds its excess over BCC.

Blanc and Lewin \cite{BL} and Lewin \cite{Lewin} survey the
crystallization problem.
For the thermodynamic limit and renormalized energies, we refer to
\cite{Lau,LLS,LN} and \cite{PS,RS}, respectively. Cohn, Kumar, Miller,
Radchenko and Viazovska \cite{CKMRV} proved the universal optimality
of $E_8$ and the Leech lattice in dimensions $d=8$ and $d=24$,
respectively. By the theorem of Petrache and Serfaty \cite{PSU},
these lattices minimize the renormalized energy for $d-2\le s<d$.
For planar charges interacting by $1/r$, Muratov and Simon
\cite{MS} proved triangular crystallization in compatible periodic boxes.

For Bravais lattices the BCC result was proved by Muratov and Novaga
\cite[Theorem~1]{MN} and in our previous work \cite[Corollary~1.1]{LWY}
at zero screening. We recover it in Lemma~\ref{lem:bravais} by
using three period cells of the same lattice.

For a lattice $L$ of covolume one, analytic continuation of
$Z_L(z)=\sum_{p\in L\setminus\{0\}}|p|^{-2z}$ from
$\operatorname{Re}z>3/2$ gives, by \eqref{eq:mellin},
\[
 E_{s,0}(L)=\tfrac12 Z_L(s/2)\quad(0<s<3),\qquad
 e(L)=\tfrac12 Z_L(1/2).
\]
The Madelung constant in \cite[Eq.~(2)]{MN} is
$(3/(4\pi))^{1/3}e(L)$. Since every Bravais lattice is admissible,
Corollary~\ref{cor:perturb} gives
\[
 \min_{X\ \text{three-site}} E_{s,0}(X)
 =\min_{L\ {\rm lattice}}E_{s,0}(L)=\tfrac12 Z_B(s/2),
 \qquad \rho=1,\quad |s-1|\le\varepsilon .
\]
This is the three-site analogue of Lewin's conjecture
\cite[Conjecture~35, (107)]{Lewin} and of the generalized
Abrikosov conjecture of Cotar and Petrache \cite[(1.18)]{CP}
for the thermodynamic limit.

In our previous work \cite[Theorems~1.1 and~1.2]{LWSS} on the
conjecture of Sarnak and Str\"ombergsson \cite[Section~5]{SS},
we proved that the minimizer of $\Theta_L(t)$ changes from BCC to
the face-centred cubic lattice (FCC) at $t=1$. We also proved that
FCC uniquely minimizes $Z_L(z)$ up to isometry for real $z>3/2$.

B\'etermin, \v{S}amaj and Trav\v{e}nec
\cite[Conjecture~1, third part]{BST} conjectured BCC optimality among
Bravais lattices and hexagonal close packing (HCP) for $0<s<3/2$.
Near one we may include all three-site configurations. Indeed,
in the comparison of B\'etermin and Petrache \cite{BP}, stack
triangular layers $\Gamma$ at spacing $a$ with hole shift $u$.
HCP and FCC repeat the shifts $(0,u)$ and $(0,u,2u)$, respectively.
Since $3u\in\Gamma$ and the sums at $\pm u$ agree, for $t>0$
\[
 \Theta_{\rm HCP}(t)-\Theta_{\rm FCC}(t)
 =\sum_{p\in\Gamma}\bigl(\mathrm{e}^{-\pi t|p|^2}
             -\mathrm{e}^{-\pi t|p+u|^2}\bigr)
  \sum_{m\in\mathbb Z}\bigl(\mathrm{e}^{-4\pi ta^2m^2}
             -\mathrm{e}^{-9\pi ta^2m^2}\bigr)>0 .
\]
The first factor is positive by Poisson summation since $u\notin\Gamma$. By \eqref{eq:mellin} and Corollary~\ref{cor:perturb},
\[
 E_{s,0}(B)< E_{s,0}(\mathrm{FCC})<E_{s,0}(\mathrm{HCP}),
 \qquad |s-1|\le\varepsilon .
\]

A primitive two-site crystal has an even number of sites in every
cell, so Theorem~\ref{thm:main} leaves the two-site problem open.
For the equal-charge $\mathrm{MgB}_2$ structure
\cite{Kozhberov,KP}, Section~\ref{sec:stability} gives a uniform
positive gap under volume-preserving affine maps.

By Proposition~\ref{prop:split}, every periodic configuration $X$
of unit density satisfies
\[
 e(X)\ge -1.4481086.
\]
Whether $e(X)\ge e(B)$ holds for all such configurations remains open.

\subsection*{Why the three steps must agree}

For three sites the successive differences account for all unordered
pairs. Hence
\[
 e(X)=\tfrac12R_\Lambda+\tfrac13\sum_{j=1}^3G_\Lambda(p_{j+1}-p_j).
\]
Their sum vanishes only modulo $\Lambda$ and each may have infinite
order. We prove that for some lattice $L$ of covolume one,
\[
 e(X)\le e(B)\quad\Longrightarrow\quad
 e(X)-e(L)\ge c\min_h T_h^2 .
\]
The shear in Proposition~\ref{prop:twist} explains why we allow
the period to vary.

\emph{Varying the period.}
Order the sites by height. For each nonzero horizontal frequency,
let $A_j$ be the amplitude due to all layers up to and including
layer $j$, and $z_j$ the multiplier for the next step.
For positive gaps $|z_j|<1$. With
$\langle u_j\rangle=\tfrac13\sum_{j=1}^3u_j$, we have
\[
 A_{j+1}=1+z_j A_j,\qquad
 1=|\langle(1-z_j)A_j\rangle|^2
 \le\langle(1-|z_j|^2)|A_j|^2\rangle
       \left\langle\frac{|1-z_j|^2}{1-|z_j|^2}\right\rangle .
\]
The factors on the right are the mode energy before subtraction
of the self-interaction and the mean reciprocal Poisson kernel.
For odd periods the map $v_j\mapsto(v_j+v_{j+1})/2$ is invertible.
Lemma~\ref{lem:odd} uses this fact to retain a variance term.

A tangent to the reciprocal function separates the steps.
For shapes near equality it suffices to find a supporting line,
\[
 J(d,\alpha)\ge J(0,\alpha_*)+\ell d,\qquad
 \sum_{j=1}^3 d_j=0 .
\]
Here $d_j$ is the deviation of the $j$th relative gap from $1/2$,
$\alpha$ is the horizontal shift in lattice coordinates and
$\alpha_*=(1/2,1/2)$. We take $J$ at zero slope in \eqref{eq:J},
so the terms $\ell d_j$ cancel on averaging.
After removal of the quadratic background, minimization over the
shifts gives a concave function of the gap by harmonicity.
The same argument applies to the total height at fixed relative gaps.

Both basis modes are minimized at the half-period.
After division by the weight of the second mode, the competing
weights decrease with the gap. Thus one matrix inequality at the
shortest gap suffices. Comparison with the square lattice gives
the quadratic cost of changing the gap.

For the remaining shapes we use the following inequality, with
$v_+=\max\{v,0\}$,
\[
 f''\le2w\quad\Longrightarrow\quad
 \min_{[0,1]}f\ge\min\{f(0),f(1)\}
 -\frac{(w-|f(1)-f(0)|)_+^2}{4w}\qquad(w>0).
\]
A trigonometric identity eliminates one angle. In the two planar
variables we use a bound on the sum of the curvatures and the
minimum principle to reduce the interpolation error
(Lemma~\ref{ip:strict}).

\emph{Keeping the period.}
A projected orbit of order three has three lattice lifts.
The three vertical steps give unit complex phases $z_1,z_2,z_3$
with $z_1z_2z_3=1$ as in \eqref{tr:lifts}. Their mean lies in
the triangle spanned by the cube roots of unity. Its barycentric
coordinates $\mu_0,\mu_1,\mu_2$ satisfy
\[
 \langle z_j\rangle=\sum_{k=0}^2\mu_k\mathrm e^{2\pi\mathrm i k/3},\qquad
 1-|\langle z_j\rangle|^2=3\sum_{0\le i<j\le2}\mu_i\mu_j.
\]
Thus the first harmonics agree. For higher harmonics we distribute
the exponent as evenly as possible among the three phases.
The errors telescope against the decrease in the sum of the
squared exponents. Theorem~\ref{thm:spread} compares the resulting
weighted mean energy with the least of the three energies.

For the gaps, the displacements of columns and the radii in a
triangular shell we use the same fact. At fixed mean and variance,
if $f'''$ has one sign on the full range of arguments, an extremum of $\sum_{j=1}^3 f(t_j)$
occurs with two equal arguments (Lemma~\ref{lem:triple-average}).

Finally, let $L$ be a minimizing lattice and $L^*$ its reciprocal
lattice. Applying the half-period condition to three cells gives,
for each vector $\xi$ of a suitable basis of $L^*$,
\[
        u-\frac{2u\cdot\xi}{|\xi|^2}\xi\in L^*
                      \qquad (u\in L^*).
\]
These reflections determine the Gram matrix of FCC. Its dual is BCC.

In Section~\ref{sec:reduction} we prove the splitting estimates,
reduce the problem to two comparisons and derive the reflection
criterion. We prove the layer and column comparisons in
Sections~\ref{sec:gaps} and~\ref{sec:triangle}, respectively.
In Section~\ref{sec:stability} we prove the stability estimates and
study the thirteen extensions. In Section~\ref{sec:polygon} we extend
the layer and phase inequalities to arbitrary periods.
The computer-assisted part of the layer comparison is confined
to Numerical lemma~\ref{nc:layer} in Section~\ref{ip:cover}.
All terminating decimals in inequalities are exact rationals.

\section{The geometric reduction and the Fourier bounds}\label{sec:reduction}

In this section we reduce Theorem~\ref{thm:main} to two comparisons
with Bravais lattices. Short reciprocal vectors determine which
comparison applies. The half-period condition then determines BCC.

\subsection{The three steps and the period lattice}\label{sec:shapes}
The three second differences determine the distance to lattice triples.
In the next lemma $j$ runs cyclically through $1,2,3$, and $h,z$ lie
in $\mathbb R^3/\Lambda$.

\begin{lemma}[Projection onto triples with equal steps]\label{lem:threepairs}
For fixed $h$ with $3h=0$,
\begin{equation}\label{eq:threepairs}
 T_h^2\le\min_z\sum_{j=1}^3
 \operatorname{dist}(p_j-z-(j-1)h,\Lambda)^2\le 2T_h^2 .
\end{equation}
Write $a_j=2p_j-p_{j-1}-p_{j+1}$.
Minimizing also over $h$, including $h=0$, gives
\begin{equation}\label{eq:projection}
\begin{aligned}
 \min_{3h=0}T_h^2
 &=\min_{3h=0,\,z}\sum_j
 \operatorname{dist}(p_j-z-(j-1)h,\Lambda)^2\\
 &=\frac19\min_{\substack{v_j\equiv a_j\pmod\Lambda\\
                          v_1+v_2+v_3=0}}\sum_j |v_j|^2 .
\end{aligned}
\end{equation}
In particular, with both constants sharp,
\begin{equation}\label{eq:midpoints}
 \sum_j\operatorname{dist}(a_j,\Lambda)^2
 \ \le\ 9\min_{3h=0}T_h^2
 \ \le\ 2\sum_j\operatorname{dist}(a_j,\Lambda)^2 .
\end{equation}
\end{lemma}
\begin{proof}
For any three vectors,
\[
 \sum_j|u_{j+1}-u_j|^2=3\sum_j|u_j|^2-\Big|\sum_j u_j\Big|^2.
\]
Applied to shortest lifts of $p_j-z-(j-1)h$, this gives the lower
bound in \eqref{eq:threepairs}. For the upper bound average over
$z=p_i-(i-1)h$, $i=1,2,3$.

Now take shortest lifts $u_j$ of $p_{j+1}-p_j-h$. Then
\[
 v_j=u_{j-1}-u_j\equiv a_j\pmod\Lambda,\qquad
 \sum_jv_j=0,\qquad \sum_j|v_j|^2\le3\sum_j|u_j|^2=9T_h^2.
\]
Conversely, for any admissible lifts in \eqref{eq:projection},
$2v_j-v_{j-1}-v_{j+1}=3v_j$. Thus $p_j-v_j/3$ have zero
second differences on the torus and hence a common step $h$ with
$3h=0$. This proves \eqref{eq:projection}.

Dropping the constraint $\sum_j v_j=0$ gives the lower bound in
\eqref{eq:midpoints}, with equality for small perturbations of a
subgroup of order three. For the upper bound order the $a_j$ by
increasing distance to $\Lambda$, lift the first two minimally
and put $v_3=-v_1-v_2$. Then
\[
 \sum_j|v_j|^2\le3(|v_1|^2+|v_2|^2)
 \le2\sum_j\operatorname{dist}(a_j,\Lambda)^2 .
\]
For $\Lambda=\mathbb Z^2\times3\mathbb Z$ and successive steps
$(k/3,1/3,0)$, $k=-1,0,1$, all $a_j\equiv(-1/3,0,0)$.
The least sum of squares under the constraint is
$(1+1+4)/9=2/3$, twice the unconstrained minimum.
\end{proof}

Since $T_0^2$ is the mean squared pairwise distance, the minimizing
step in \eqref{eq:projection} is nonzero if the minimum is less
than the least squared pairwise distance.

We take $n=V=3$ before rescaling and write
$\Lambda^*=\{v\in\mathbb R^3:v\cdot\Lambda\subset\mathbb Z\}$.
We shall use the following consequence of Section~\ref{sec:split}.

\begin{lemma}[Short vectors]\label{lem:shortboth}
If $X$ has density one and $e(X)\le e(B)$, then every nonzero
period of $X$ has length greater than $0.98$. If $X$ is a
lattice, the same bound holds for every nonzero vector of $X^*$.
\end{lemma}

Choose a shortest nonzero $k\in\Lambda^*$ and put
$\lambda=|k|$, $q=2/\sqrt{27\lambda^3}$. Since $k$ is primitive,
the projection of $\Lambda^*$ onto $k^\perp$ has covolume
$1/(3\lambda)$. We lift a reduced basis
\[
 \frac{(1,0)}{\sqrt{3\lambda y}},\qquad
 \frac{(x,y)}{\sqrt{3\lambda y}},\qquad
 0\le x\le\tfrac12,\quad y>0,\quad x^2+y^2\ge1
\]
to $h,g\in\Lambda^*$. Reduce the axial components $ak,bk$ of $h,g$
modulo $\mathbb Zk$, reversing $k$ if necessary. In the basis
$k,h,g$ we have, for $i,j,l\in\mathbb Z$,
\begin{equation}\label{coordinates}
 \frac{|ik+jh+lg|^2}{\lambda^2}
 =(i+ja+lb)^2+\frac{9q^2}4
       \left(\frac{(j+lx)^2}{y}+l^2y\right),
 \qquad 0\le a\le\tfrac12,\quad |b|\le\tfrac12 .
\end{equation}
In particular,
\[
 1\le\frac{|h|^2}{\lambda^2}=a^2+\frac{9q^2}{4y}
 \quad\Longrightarrow\quad
                 \sqrt3/2\le y\le3q^2,\qquad q>0.53.
\]

At density two, $2^{-1/3}X$ has normal reciprocal vector
$2^{1/3}k$ of length $2/(3H)$, where $H=q^{2/3}$.
The period planes orthogonal to $k$ have spacing $3H/2$ and
common period lattice $\Gamma$ satisfying
\[
 |\mathbb{R}^2/\Gamma|=1/H,\qquad
 \Gamma^*=\sqrt{H/y}\bigl(\mathbb{Z}(1,0)+\mathbb{Z}(x,y)\bigr).
\]
We have
\begin{equation}\label{eq:compact}
 e(X)\le e(B)\ \Longrightarrow\
 Hy<1.69,\qquad y\le2,\qquad q\le3 .
\end{equation}
Indeed $(0,1/\sqrt{Hy})\in\Gamma$, so Lemma~\ref{lem:shortboth}
at unit density and \eqref{coordinates} give
\[
 Hy<\frac{2^{2/3}}{0.98^2}<1.69,\qquad
 y^4\le3(Hy)^3<16,\qquad q^2\le(3.38/\sqrt3)^3<9 .
\]

\paragraph{The choice of comparison.}
Two tests, independent of $x$, suffice. The squared length
$1/(3\lambda y)$ of the shorter projected vector determines the
Fourier exclusion region
\begin{equation}\label{eq:widerlow}
 q\le\frac34,\qquad \frac1{3\lambda y}\ge0.944-1.22\lambda^2 .
\end{equation}
In the triangle region
\begin{equation}\label{eq:keepregion}
                 q\le0.7775,\qquad y\ge1.48 ,
\end{equation}
three short reciprocal vectors with sum zero control the
projected sites. Here $y\le3q^2$ gives $q>0.695$.
The remaining shapes form the layer region, where we allow the
period to vary.

\begin{proposition}[Exclusion by the reciprocal triangle]\label{prop:low}
In the Fourier exclusion region, $e(X)>e(B)$.
\end{proposition}
\begin{proposition}[Changing the period]\label{prop:layers}
Suppose $e(X)\le e(B)$ in the layer region. Then $q>0.958$.
Let $a_*$ have coordinates $(1/2,1/2)$ dual to the reduced
basis of $\Gamma^*$ and put
\[
 L_*=2^{1/3}\big((\Gamma\times\{0\})+\mathbb Z(a_*,H/2)\big).
\]
We have $e(X)\ge e(L_*)$. Equality requires all three steps
of the contracted triple to equal $(a_*,H/2)$ modulo $\Gamma$.
\end{proposition}

\begin{proposition}[Keeping the period]\label{prop:keep}
Suppose $e(X)\le e(B)$ in the triangle region. There is an
index-three extension $L$ of $\Lambda$ with $e(L)\le e(X)$.
The inequality is strict for every nonlattice triple.
\end{proposition}

We prove Propositions~\ref{prop:low}, \ref{prop:layers} and
\ref{prop:keep} in Sections~\ref{sec:low}, \ref{sec:gaps} and
\ref{sec:triangle}, respectively, without assuming BCC optimality
among lattices.

\subsection{How the half-period condition determines BCC}\label{sec:selection}

Assume the three propositions and $e(X)\le e(B)$. The Fourier
region is excluded. In both remaining regions the proofs yield
a lattice $L$ of covolume one with
\begin{equation}\label{eq:descent}
              e(X)-e(L)\ge c\min_h T_h^2
                       \qquad(c>0).
\end{equation}
In the triangle region $L$ extends $\Lambda$, whereas in the
layer region the period may change. By \eqref{eq:threepairs}
the decrease controls the squared distance to a lattice triple
on the original torus.

\begin{lemma}[Bravais lattices]\label{lem:bravais}
Among lattices of covolume one, $B$ uniquely minimizes $e$
up to orthogonal transformations.
\end{lemma}
\begin{proof}
\emph{Compactness.}
Suppose $e(L)\le e(B)$. Take a shortest nonzero $v\in L^*$,
$a=|v|>0.98$ by Lemma~\ref{lem:shortboth}. Lift a reduced
basis of the projection onto $v^\perp$ to $b,c$ with axial
components in $[-a/2,a/2]$. The projected lengths are at least
$\sqrt3\,a/2$, their included angle lies in $[60^\circ,90^\circ]$,
and their parallelogram has area $1/a$. Hence each projected
length is at most $4/(3a^2)$ and
\[
 a\le 2/\sqrt3,\qquad
 \max(|b|^2,|c|^2)\le\frac{16}{9a^4}+\frac{a^2}4<(8/5)^2 .
\]
Along a minimizing sequence in this sublevel the bases
$(v,b,c)$ thus converge, up to a subsequence, to a basis of
determinant $\pm1$. Uniform Gaussian decay in the direct and
reciprocal sums at $\infty$ and $0$, respectively, gives
continuity in \eqref{eq:mellin} and hence a minimizer.

\emph{Reflections.}
Let $L$ minimize $e$. For every primitive $\xi\in L^*$ with
$|\xi|\le8/5$, in particular $v,b,c$, take
\[
 \Lambda=\{p\in L:\xi\cdot p\in3\mathbb Z\},\qquad
 \Lambda^*=L^*+\mathbb Z\xi/3 .
\]
The vector $\xi/3$ is shortest in $\Lambda^*$, since
$|\xi|^2<3a^2$ and for $u\in L^*\setminus\{0,\xi\}$,
\[
 |3u-\xi|^2-|\xi|^2
 =3(2|u|^2+|u-\xi|^2-|\xi|^2)>0 .
\]
Now $q=2/|\xi|^{3/2}>0.98$, so this cell lies in the layer
region. For $p\in L$ with $\xi\cdot p=1$, the layers have
common step $p$. Minimality and Proposition~\ref{prop:layers}
force its projection to be a half-period. Thus
\[
 2\xi/|\xi|^2=2p-2\operatorname{proj}_{\xi^\perp}p\in L,
\]
or equivalently
\begin{equation}\label{eq:half}
            \frac{2u\cdot\xi}{|\xi|^2}\in\mathbb Z
                       \qquad (u\in L^*).
\end{equation}

\emph{The Gram matrix.}
For $\xi=v$, the projected step has both coordinates $1/2$
modulo one. Since $p\cdot b,p\cdot c\in\mathbb Z$, we may choose
the lifts so that $v\cdot b=v\cdot c=a^2/2$. By \eqref{eq:half},
\[
 \frac{a^2}{|b|^2},\,\frac{a^2}{|c|^2}\in\mathbb Z\cap(0,1],
 \qquad\text{so}\qquad |b|=|c|=a.
\]
The projected angle is nonobtuse, whence $0<b\cdot c<a^2$.
Applying \eqref{eq:half} once more gives $b\cdot c=a^2/2$. Thus
\[
 \operatorname{Gram}(v,b,c)=\frac{a^2}2
 \begin{pmatrix}2&1&1\\1&2&1\\1&1&2\end{pmatrix},
 \qquad a^6=2 .
\]
This is the Gram matrix of the basis
$2^{-1/3}(1,1,0),2^{-1/3}(1,0,1),2^{-1/3}(0,1,1)$ of $B^*$.
\end{proof}

\begin{proof}[Proof of Theorem~\ref{thm:main}]
By \eqref{eq:descent}, Lemma~\ref{lem:bravais} and
\eqref{eq:midpoints}, if $e(X)\le e(B)$, then
\[
 0\ge e(X)-e(B)\ge e(L)-e(B)+c\min_h T_h^2
 \ge \frac c9\sum_{j=1}^3\operatorname{dist}(2p_j-p_{j-1}-p_{j+1},\Lambda)^2 .
\]
The three steps coincide and the sites are distinct. Thus their
common step has order three and $X$ is a lattice up to translation.
Lemma~\ref{lem:bravais} identifies it with $B$ up to a rigid motion.
The index is the ratio of covolumes. Conversely the three cosets
in the statement give equality by independence of the period cell.
\end{proof}

\emph{The two possible heights.}
Under the hypotheses of Proposition~\ref{prop:layers}, we now
have $[B:\Lambda]=3$ up to a rigid motion. Hence $3k\in B^*$ and
\[
 4q^{-4/3}=2^{2/3}|3k|^2\in2\mathbb Z_{>0},\qquad
 q>0.958\quad\Longrightarrow\quad q\in\{1,2^{3/4}\}.
\]

\subsection{Poisson summation and planar deformations}
We return to $n$ sites per cell of volume $V$, with $\rho=n/V$.
The full period group is discrete, being contained in $X-p_1$.
Any two period lattices thus share a sublattice of finite index.
Passing to it leaves $\Theta_X(t)$ unchanged, since this is the
average of $\sum_{y\in X}\mathrm e^{-\pi t|p_j-y|^2}$ over $1\le j\le n$.
This proves independence of the cell in \eqref{eq:mellin}.

For $v\in\Lambda^*$ and a radial kernel $f$, define the structure
factor and the pair sum per cell by
\[
 S_v=\frac1n\sum_{j=1}^n\mathrm e^{2\pi\mathrm i v\cdot p_j},
 \qquad
 \mathcal P_X(f)=\frac12\sum_{i,j=1}^n
 \sum_{\substack{\ell\in\Lambda\\ \ell+p_i-p_j\ne0}} f(|\ell+p_i-p_j|).
\]
The sum in $\mathcal P_X$ runs over ordered pairs, excluding only
$i=j$ with $\ell=0$.
In a primed sum over $\Lambda^*$ we count each pair $\{v,-v\}$,
$v\ne0$, once. Poisson summation over the full reciprocal lattice
(including $v=0$) gives
\begin{equation}\label{eq:poisson}
 \Theta_X(t)=\rho\,t^{-3/2}\sum_{v\in\Lambda^*}
                \mathrm e^{-\pi|v|^2/t}|S_v|^2 .
\end{equation}
By \eqref{eq:poisson} and the direct sum, respectively,
\[
 \Theta_X(t)-\rho t^{-3/2}=O(\mathrm e^{-c/t})\quad(t\downarrow0),
 \qquad \Theta_X(t)-1=O(\mathrm e^{-ct})\quad(t\to\infty).
\]
Hence \eqref{eq:mellin} converges for $0<s<3$. For periodic Riesz
kernels and Ewald sums see Hardin, Saff and Simanek \cite{HSS}.
In the Coulomb case, for $x\notin\Lambda$,
\[
 G_\Lambda(x)=\int_0^\infty\left(\sum_{\ell\in\Lambda}
 \mathrm e^{-\pi t|x+\ell|^2}-\frac{t^{-3/2}}V\right)\frac{dt}{\sqrt t}.
\]
Indeed, the integral has mean zero and Fourier coefficients
$V^{-1}\int_0^\infty\mathrm e^{-\pi|v|^2/t}\,dt/t^2
=1/(\pi V|v|^2)$ for $v\in\Lambda^*\setminus\{0\}$. The integrand in parentheses
decays exponentially in $1/t$ near zero by Poisson summation
and has $L^1$ norm at most $2t^{-3/2}$ for $t\ge1$.
Omitting $\ell=0$ subtracts $1/|x|$, giving $R_\Lambda$ as $x\to0$.
Using $\int_0^\infty\mathrm e^{-\pi tr^2-\kappa^2/(4\pi t)}\,dt/\sqrt t
=\mathrm e^{-\kappa r}/r$ for $r>0$, we find
\[
 E_{1,0}=e,\qquad
 E_{1,\kappa}(X)=\frac1n\mathcal P_X(\mathrm e^{-\kappa r}/r)
                  -\frac{2\pi\rho}{\kappa^2}\quad(\kappa>0).
\]

\begin{numclaim}[BCC energy]\label{nc:bcc}
At densities one and two, respectively,
\begin{equation}\label{eq:bcc}
 -1.444230752<e(B)<-1.444230751,\qquad
 1.81961672<-e(B_0)<1.81961673 .
\end{equation}
\end{numclaim}
\begin{proof}
For $r>0$ and integers $m\ge1$ put
\[
 R_m=\frac{\int_0^\infty v^m\mathrm e^{-\pi v^2-2\pi rv}\,dv}
 {\int_0^\infty v^{m-1}\mathrm e^{-\pi v^2-2\pi rv}\,dv}.
\]
With $\operatorname{erfc}(x)=\frac2{\sqrt\pi}\int_x^\infty\mathrm e^{-t^2}\,dt$,
integration by parts gives
\[
 R_m=\frac m{2\pi(r+R_{m+1})},\qquad
 \frac{\operatorname{erfc}(\sqrt\pi r)}r
 =\frac{\mathrm e^{-\pi r^2}}{\pi r(r+R_1)} .
\]
Each substitution reverses order. By Cauchy's inequality $R_m<R_{m+1}$,
so $R_m/m$ decreases by the recurrence. Substituting
$R_m<R_{m+1}<(1+1/m)R_m$ and solving gives
\[
 \frac m{\pi(r+\sqrt{r^2+2(m+1)/\pi})}
 <R_m<
 \frac m{\pi(r+\sqrt{r^2+2m/\pi})}.
\]

For each integer $n\ge1$ let $a_n,b_n$ count the vectors
$v\in\mathbb Z^3$ of squared length $n$ with
$v_1\equiv v_2\equiv v_3\pmod2$ and with $v_1+v_2+v_3\equiv0\pmod2$,
respectively.
Splitting \eqref{eq:mellin} at $2$ and using Poisson summation gives
\[
 2e(B_0)+1+2\sqrt2
 =\sum_{n\ge1}\frac{2\mathrm e^{-\pi n/2}}{\pi n}
 \left(b_n+\frac{\sqrt2\,a_n}{1+R_1/r}\right),
 \qquad r=\sqrt{n/2}\ \text{in the $n$th term}.
\]
Since $a_n,b_n\le27n^{3/2}$, the tail beyond $18$ is at most
$54\sum_{n\ge19}\sqrt n\,\mathrm e^{-\pi n/2}
 \le72\sqrt{19}\,\mathrm e^{-19\pi/2}<4\cdot10^{-11}$.
For $1\le n\le18$, $a_n,b_n$ are the coefficients of $t^n$ in
the respective polynomials
\[
 (1+2t^4+2t^{16})^3+(2t+2t^9)^3,\qquad
 (1+2t^4+2t^{16})^3+3(1+2t^4+2t^{16})(2t+2t^9)^2 .
\]
Starting the recurrence with the two bounds on $R_m$ at
$m=\lceil30/n\rceil$ for each $a_n\ne0$, $n\le18$, gives
\[
 0.1891936750<2e(B_0)+1+2\sqrt2<0.1891936757.
\]
Here $\sum_{j=0}^{m}(-\pi/2)^j/j!$ at $m=21,22$ gives
$0.2078795763507<\mathrm e^{-\pi/2}<0.2078795763508$.
In $\pi=16\arctan(1/5)-4\arctan(1/239)$ we use
$\sum_{j=0}^{m}(-1)^j x^{2j+1}/(2j+1)$ at $m=15,16$ for $\arctan x$
and bound radicals by
squaring or cubing to $15$ decimal places. Now
$e(B)=2^{-1/3}e(B_0)$ gives \eqref{eq:bcc}.
\end{proof}

The sum of the direct and reciprocal second moments in the plane
of deformation is fixed by Poisson summation.

\begin{lemma}[Planar deformation]\label{lem:planar-deformation}
At density one, let the two horizontal basis vectors be fixed
common multiples of $(\sqrt y,-x/\sqrt y)$ and $(0,1/\sqrt y)$.
Vary $x,y$ while fixing all horizontal coordinates in this basis
and all vertical coordinates. For $s=\log y$ put
\[
                 G=\tfrac14\log(53/16+2e(X)).
\]
Then $y^2G_{xx}\le1$, $G_{ss}\le1$ and $G_{ss}+y^2G_{xx}\le1$.
\end{lemma}
\begin{proof}
Write $R(t)=\sum_{v\in\Lambda^*}|S_v|^2\mathrm e^{-\pi t|v|^2}$.
By \eqref{eq:poisson}, $z:=\Theta_X(1)-1=R(1)-1$.
Split \eqref{eq:mellin} at one to obtain
\[
 I:=3+2e(X)=
 \underbrace{\int_1^\infty t^{-1/2}(\Theta_X(t)-1)\,dt}_{I_D}
 +\underbrace{\int_1^\infty (R(t)-1)\,dt}_{I_R}\ge0 .
\]
We use the direct and reciprocal sums over nonzero vectors,
\[
 \sum_D f(p)=\frac1n\sum_{i,j=1}^n
 \sum_{\substack{\ell\in\Lambda\\\ell+p_i-p_j\ne0}} f(\ell+p_i-p_j),
 \qquad
 \sum_R f(p)=\sum_{p\in\Lambda^*\setminus\{0\}}|S_p|^2 f(p).
\]
Put $u=\pi|p|^2$ and $m=|p_{\rm hor}|^2/|p|^2$, where $p_{\rm hor}$
is the horizontal projection of $p$.
In \eqref{eq:poisson} multiply squared horizontal lengths by
$a$ in the direct sum and $a^{-1}$ in the reciprocal sum,
so the density becomes $a^{-1}$. Differentiation at $a=t=1$
in the horizontal and full scalings, respectively, gives
\[
 \Big(\sum_D+\sum_R\Big)mu\mathrm e^{-u}=1+z,\qquad
 \Big(\sum_D+\sum_R\Big)u\mathrm e^{-u}=\tfrac32(1+z).
\]
Gaussian decay justifies differentiation throughout.

In either sum $mu=(a+bx)^2/y+b^2y$ for fixed real $a,b$.
With $v=b^2y$ we have
\[
 u_{ss}=mu,\qquad y^2u_{xx}=2v,\qquad
 y^2u_x^2=4v(mu-v)=(mu)^2-u_s^2 .
\]
Since $4t^2v(mu-v)-2tv\le(tmu-1/2)^2$, for
$L=\partial_s^2$, $y^2\partial_x^2$ or their sum,
\[
 L\mathrm e^{-tu}\le
 \big(m((tu)^2-tu)+1/4\big)\mathrm e^{-tu}.
\]
For $\nu=1/2$ in the direct sum and $\nu=0$ in the reciprocal sum,
integration by parts gives
\[
 \int_1^\infty t^{-\nu}\big((tu)^2-tu\big)\mathrm e^{-tu}\,dt
 =(u+1-\nu)\mathrm e^{-u}
  +(1-\nu)^2\int_1^\infty t^{-\nu}\mathrm e^{-tu}\,dt .
\]
Summing and using $m\le1$ gives
$LI\le 1+\tfrac52z+\tfrac12 I_D+\tfrac54 I_R$.
By $t^{-1/2}\ge\mathrm e^{-(t-1)/2}$ and Cauchy's inequality,
\begin{align*}
 \tfrac72 I_D+\tfrac{11}4 I_R
 &\ge\tfrac72\sum_D\frac{\mathrm e^{-u}}{u+1/2}
       +\tfrac{11}4\sum_R\frac{\mathrm e^{-u}}u\\
 &\ge\frac{(\sqrt{7/2}+\sqrt{11/4})^2z^2}{3/2+2z}
 \ge \tfrac52z-\tfrac14 ,
\end{align*}
where the last step follows from
$(\sqrt{7/2}+\sqrt{11/4})^2>49/4$ and $58z^2-26z+3>0$.
Thus $LI\le4(I+5/16)$, whence $LG\le1$ by concavity of the logarithm.
\end{proof}

\subsection{A one-dimensional splitting function}\label{sec:split}

For even $g\in C_c^2(\mathbb R)$ of integral one and $r>0$, put
\[
 U(r)=\frac2r\int_r^\infty g(t)\,dt,\qquad
 w(r)=\frac{\widehat g(r)}{\pi r^2}.
\]
At density one we have the identity
\begin{equation}\label{sp:identity}
 e(X)+g(0)+\pi\int_{\mathbb R}t^2g(t)\,dt
   =\frac{\mathcal P_X(U)}n+\sideset{}{'}\sum_{v\in\Lambda^*}w(|v|)|S_v|^2 .
\end{equation}
Only the tail integral and Fourier transform enter the sums, so
$g$ may change sign. Indeed, with kernel $\mathrm e^{-2\pi\mathrm i x\cdot v}$,
integration by parts using $(rU)'=-2g$ gives
\[
 \pi|v|^2\widehat U(v)=1-\widehat g(|v|),\qquad
 \int_{\mathbb R^3}U(|x|)\,dx=2\pi\int_{\mathbb R}t^2g(t)\,dt .
\]
Comparing Fourier coefficients on the torus of volume $n$ gives
\[
 G_\Lambda(x)=\sum_{\ell\in\Lambda}U(|x+\ell|)-\frac1n\int_{\mathbb R^3}U(|y|)\,dy+
 \frac1n\sum_{v\in\Lambda^*\setminus\{0\}}
           w(|v|)\mathrm e^{2\pi\mathrm i x\cdot v}
 \qquad(x\notin\Lambda).
\]
Since $w(r)=O(r^{-4})$ at infinity, the last sum converges
absolutely. Summing over $1\le i,j\le n$ at $x=p_i-p_j$ and using
$\lim_{r\downarrow0}(U(r)-1/r)=-2g(0)$ on the diagonal gives
\eqref{sp:identity}.

\paragraph{Double zeros in the two variables.}
In \eqref{sp:identity} we prescribe seven double zeros of a
Fourier polynomial and three of the direct remainder.
Let $h=1/8$ and let $M$ be the convolution of six copies of
the indicator of $[-1/2,1/2]$. For a polynomial $Q$ of degree at most
six put
\begin{equation}\label{eq:coefficients}
 P(z)=Q(1-z)\prod_{a\in A}(z-a)^2 ,
\end{equation}
where $A=\{-0.987,-0.902,-0.753,-0.582,-0.191,0.101,0.62394\}$.
Write $P(\cos\theta)=\sum_{j=-20}^{20}b_j\mathrm e^{\mathrm i j\theta}$
and set
\begin{equation}\label{sp:spline}
 g(t)=\frac1h\sum_{j=-20}^{20}b_j M(t/h-j),\qquad
 H(s)=\int_{hs}^\infty g(t)\,dt .
\end{equation}
We determine $Q$ by the seven linear conditions
\[
 P(1)=1,\qquad H(r/h)=H'(r/h)=0
     \quad\big(r\in\{1.1422,1.871,2.245\}\big).
\]
At unit density let $\rho$ denote the scale of $\rho^{-1}g(t/\rho)$.
We take $\rho=1$ for separation and $\rho=0.97$ for the reciprocal triangle.

\begin{numlemma}[The splitting estimates]\label{nc:splitting}
The interpolation problem has a unique solution. The resulting
$g$ is even, of class $C^4$, supported on $[-23h,23h]$, and has
integral one. Its Fourier transform is nonnegative. We have
\[
 2\int_r^\infty g(t)\,dt\ge0.619(1.03-r)_+^2\quad(r\ge0),
 \qquad U(r)>0.0044\quad(0<r\le0.98).
\]
The quantity $g(0)/\rho+\pi\rho^2\int_{\mathbb R}t^2g(t)\,dt$
is less than $1.4481086$ at $\rho=1$ and less than $1.4494386$
at $\rho=0.97$.
\end{numlemma}
\begin{proof}
By the inclusion-exclusion principle on the unit cube, we have
\begin{equation}\label{ar:sixdiff}
 H(s)=\frac1{720}\sum_{j=-20}^{20}b_j
 \sum_{k=0}^6(-1)^k\binom6k(j+3-k-s)_+^6.
\end{equation}
Write $[w^k]$ for the coefficient of $w^k$. The columns for
$Q(u)=u^j$, $0\le j\le6$, follow from
$b_k=[w^k]P((w+w^{-1})/2)$, $|k|\le20$, and \eqref{ar:sixdiff}. The absolute
determinant lies in $(1.5,1.6)\cdot10^{-23}$, and elimination gives
\[
 \big(\lfloor 10^4 [u^j]Q(u)\rfloor\big)_{j=0}^6
   =(561,2443,7655,9544,16007,-7513,29555).
\]
In particular, for $u\ge0$,
\[
 Q(u)>\tfrac1{20}+u^4(1.6-0.76u+2.95u^2)\ge\tfrac1{20}.
\]
Hence
\[
 \widehat g(r)=\left(\frac{\sin\pi hr}{\pi hr}\right)^6
 P(\cos(2\pi hr))\ge0,\qquad \widehat g(0)=P(1)=1 .
\]
Symmetry, regularity and support follow from $b_{-j}=b_j$ and the definition of $M$.

For any finitely supported sequence $(c_j)_{j\in\mathbb Z}$,
$\sum_{j\in\mathbb Z} c_jM(s-j)$ has at most as many sign changes as
$(c_j)$, zeros omitted. Indeed,
\[
 M(s)=2^{-5}\sum_{k=0}^6\binom6k M(2s+3-k).
\]
Thus refinement inserts zeros and takes adjacent sums six times.
Neither operation increases sign changes, as sums alternating in
sign select corresponding summands in strictly increasing order.
After enough refinements, any finite set of distinct arguments
uses disjoint ordered blocks of coefficients. The result follows
from $M\ge0$.

For $0\le j\le20$ only $b_9,b_{10},b_{11},b_{15},b_{18},b_{19}$
are negative. Thus $H'=-\sum_{j=-20}^{20} b_jM(\cdot-j)$, being even, changes
sign at most six times on $(0,23)$. By \eqref{ar:sixdiff},
$H''>5\cdot10^{-6}$ at all three contacts.
These three upward crossings and $H'<0$ near $23$ on the left
force one downward crossing after each upward one. Hence $H$
decreases to its first zero and between consecutive contacts
(including $23$) first increases and then decreases. In particular
\[
 H\ge0\quad(s\ge0),\qquad
 2H(s)\ge2H(7.84)>0.00439\quad(0\le s\le7.84),
\]
which gives the bound on $U$.

For $F(s)=2H(s)-0.619(1.03-hs)^2$ on $[0,8.24]$,
\[
 -\tfrac12 F'(s)=\sum_{j=-2}^{11}\big(b_j-0.619h(1.03-hj)\big)M(s-j).
\]
This follows by affine reproduction for the triangular density,
preserved by centred convolution. Only the coefficient at $j=7$
is negative. Thus $F'$ changes sign at most twice. By
\eqref{ar:sixdiff}, $F'(6.42)<0<F'(6.44)$ and $F'(8)<0$.
Since $F(0),F(8.24)\ge0$, it suffices to consider
$6.42\le s\le6.44$, where monotonicity of $H$ gives
\[
 F(s)\ge2H(6.44)-0.619(1.03-6.42h)^2>0.0005 .
\]

Finally, the values $M(0),M(1),M(2)$ are given by $(66,26,1)/120$,
and the second moment of $M$ is $1/2$. Thus
\[
 g(0)=\frac{66b_0+52b_1+2b_2}{120h}<0.9654036,\qquad
 \int_{\mathbb R}t^2g(t)\,dt
 =h^2\left(\tfrac12+2\sum_{j=1}^{20}j^2b_j\right)<0.15364976.
\]
The two moment bounds now follow from $\pi<3.141592654$.
\end{proof}

\begin{proposition}[A bound for the structure factors]\label{prop:split}
For the function $g$ constructed in Numerical
lemma~\ref{nc:splitting} we have $w\ge0$ and
\[
 U(r)\ge0.619\,\frac{(1.03-r)_+^2}{r}.
\]
For every periodic configuration of density one,
\begin{equation}\label{eq:split}
 e(X)+1.4481086\ge
 \sideset{}{'}\sum_{v\in\Lambda^*} w(|v|)|S_v|^2+\frac1n\mathcal P_X(U).
\end{equation}
\end{proposition}
\begin{proof}
Apply \eqref{sp:identity} with the moment bound of
Numerical lemma~\ref{nc:splitting}.
\end{proof}

\paragraph{The shape of the Fourier weight.}
For $p=3.141592654$ and $v=p^2t/16$, put
\begin{equation}\label{ar:Phi}
 C(v)=1-\frac v2+\frac{v^2}{24}-\frac{v^3}{720},\qquad
 P_*(t)=(1-v/24)^6P(C(v)).
\end{equation}
On $0\le t\le1.30$, $\sqrt{P_*}$ is positive, decreasing and
convex, and $P_*$ is log-concave. Indeed, on $0\le u\le3/8$,
\[
       4<\frac{Q'}Q<5,\qquad 20<\frac{Q''}Q<28.
\]
The coefficient bounds above give
\begin{align*}
 5Q-Q' &>0.036-0.31u+u^2(0.96-1.64u+5.7u^2)\\
        &\ge0.036-0.31u+0.84u^2>0,\\
 Q''-20Q &>u^2(9-35u+48u^2),\\
 28Q-Q'' &>0.03+u^3(41-44u-22u^2).
\end{align*}
Here $11.7-21.5u+14.7u^2>5.7$ in the first estimate.
In the second we used $1\ge(8u/3)^2$, $u\ge8u^2/3$ and
$u^6\le(3/8)^2u^4$. Both lower bounds on $Q''-20Q$ and
$28Q-Q''$ are nonnegative.
Thus $(Q'-4Q)'=Q''-4Q'>0$, and $Q'(0)>4Q(0)$.

For $5/8\le z\le1$, separate the largest element of $A$ in \eqref{eq:coefficients}
and put
\[
 a=\frac1{z-0.62394},\qquad
 (b,c)=\sum_{\substack{\alpha\in A\\\alpha\ne0.62394}}
 \left(\frac1{z-\alpha},\frac1{(z-\alpha)^2}\right).
\]
By the endpoint values,
$a>5/2$, $b>4.1$ and $c<8$. Each reciprocal exceeds $1/2$,
so $2c>b$. Put $r(u)=Q'/Q$ and evaluate it at $u=1-z$. Then $-5<r'(u)<12$.
Hence
\[
 \frac{(\sqrt P)'}{\sqrt P}=a+b-r/2>0,\qquad
 \frac{(\sqrt P)''}{\sqrt P}
 =2a(b-r/2)+(b-r/2)^2-c+\tfrac12r'(u)>0,
\]
since $5(1.6)+1.6^2-8-5/2>0$.
Moreover,
\[
 (\log P)''+\tfrac12(\log P)'=
 -(2a^2-a)-(2c-b)+r'(u)-r/2<-10+12-2=0.
\]
For $v=p^2t/16$ in the stated range we have $C(v)>5/8$,
$C'<0$ and $0<2C''<(C')^2$. Thus $\log P(C(v))$ is concave,
and $(1-v/24)^3\sqrt{P(C(v))}$ is a product of positive, decreasing,
convex functions.

The alternating series give $C(v)\le\cos(\pi\sqrt t/4)$ and
$\sin(\pi\sqrt t/8)/(\pi\sqrt t/8)\ge1-v/24$. Hence
$P_*(1.30)>10^{-6}$ by substitution, and
for $\rho,t>0$ with $\rho^2t\le1.30$,
\begin{equation}\label{ar:weight}
 \rho^2w(\rho\sqrt t)\ge\frac{P_*(\rho^2t)}{pt}.
\end{equation}
Substitution at $r=0.98,0.71$ gives
\begin{equation}\label{eq:shortweight}
 w(r)>
 \begin{cases}
 0.004836,&0<r\le0.98,\\
 0.11,&0<r\le0.71.
 \end{cases}
\end{equation}
Two tangents to the square root suffice for the gaps in
Section~\ref{sec:gaps}. For the projected sites in
Section~\ref{sec:triangle} we use a tangent to $P_*$ itself.
\begin{equation}\label{ar:linear}
 \begin{aligned}
 r\sqrt{w(r)}
 &\ge \max\left\{0,\frac{27}{50}-\frac{13}{20}r^2,
                        \frac{39}{80}-\frac12r^2\right\} &&(r>0),\\
 \frac{P_*(z)}p&>0.1613-0.21z &&(0\le z\le9/16).
 \end{aligned}
\end{equation}
Indeed, by the coefficient bounds in Numerical lemma~\ref{nc:splitting},
the tangents to $\sqrt{P_*(z)/p}$ at $0.242,0.477$ have intercepts
$>0.5405,0.4876$ and slopes $>-0.65,-0.5$, respectively.
Use \eqref{ar:weight} up to $r^2=39/40$ and $w\ge0$ thereafter.
The tangent to $P_*/p$ at $0.5305$ exceeds $0.1613-0.21z$
at both endpoints by more than $10^{-4}$.

\begin{proof}[Proof of Lemma~\ref{lem:shortboth}]
Choose a period lattice containing the period $p\ne0$.
In \eqref{sp:identity}, the translates $\pm p$ contribute
$U(|p|)$ to $\mathcal P_X(U)/n$. Thus
\[
 U(|p|)\le e(B)+1.4481086<0.003878
 \quad\Longrightarrow\quad |p|>0.98
\]
by Numerical lemma~\ref{nc:splitting}.
In a primitive lattice cell $|S_v|=1$, so \eqref{eq:split} gives $w(|v|)<0.003878$
for every $v\in X^*\setminus\{0\}$. The conclusion follows from
\eqref{eq:shortweight}.
\end{proof}

For a triple at density one with $e(X)\le e(B)$, \eqref{eq:split}
and \eqref{eq:bcc} now give
\begin{equation}\label{eq:budget}
 \sideset{}{'}\sum_{v\in\Lambda^*}w(|v|)|S_v|^2+\tfrac13\mathcal P_X(U)<0.003878 .
\end{equation}

\subsection{The character of order three}\label{sec:low}

For $v\in\Lambda^*$ put $\omega=\mathrm e^{2\pi\mathrm i/3}$,
$u=(1,\omega,\omega^2)$ and
$z_v=(\mathrm e^{2\pi\mathrm i v\cdot p_j})_{j=1}^3$.
With $\langle z,z'\rangle=\tfrac13\sum_{j=1}^3\overline z_jz'_j$
we have $\langle z_{v'},z_v\rangle=S_{v-v'}$. We compare $z_v$ with
$u,\bar u$ to determine a character of $\Lambda^*$.
In Section~\ref{sec:triangle} the same Fourier coefficients
weight the three lattice energies.

\paragraph{The triangle of Fourier coefficients.}
For triples $z,z'\in\mathbb C^3$ with all entries of modulus one,
the distance modulo a common phase
\[
 d(z,z')=\sqrt{1-|\langle z,z'\rangle|^2}
        =\frac{\|zz^*-z'(z')^*\|_{\mathrm F}}{3\sqrt2}
\]
satisfies the triangle inequality and is invariant under common
coordinatewise multiplication by a unimodular triple.
Here $z^*$ is the conjugate transpose and $\|\cdot\|_{\mathrm F}$ the
Frobenius norm. We take powers of triples componentwise.

\begin{lemma}[Three phases]\label{lem:heron}
Let $a_k=\langle u^k,z\rangle$, $k=0,1,2$. As $z$ varies over
unimodular triples, the weights $\mu_k=|a_k|^2$ range over the
probability vectors satisfying
\begin{equation}\label{ph:heron}
 (\mu_0\mu_1+\mu_1\mu_2+\mu_2\mu_0)^2\le4\mu_0\mu_1\mu_2 .
\end{equation}
With $j=1,2,3$ and $k=0,1,2$ read cyclically, let
$Z=\tfrac13\sum_j\overline z_jz_{j+1}$ and $U=1-|Z|^2$. Then
\[
 Z=\sum_k\mu_k\omega^k,\qquad
 \mu_k=\frac{1+2\operatorname{Re}(Z\omega^{-k})}3\ge\frac U8,
 \qquad 1-\max_k\mu_k\ge\frac U3 .
\]
\end{lemma}
\begin{proof}
Fourier inversion gives
\[
 |z_j|=1\ \ (\forall j)
 \quad\Longleftrightarrow\quad
 \sum_k|a_k|^2=1,\qquad \sum_k\overline a_ka_{k+1}=0 .
\]
By Heron's formula, \eqref{ph:heron} is precisely the triangle
condition for the lengths $\sqrt{\mu_i\mu_j}$, $0\le i<j\le2$.
Conversely, for positive weights rotate the three oriented sides
until their product is positive. Their arguments then sum to
zero modulo $2\pi$, hence are successive differences of the
arguments of the $a_k$. A vanishing weight forces a vertex,
realized by $z=u^k$.

Diagonalizing the cyclic shift gives the formulas for $Z,\mu_k$
and $U=3\sum_{0\le i<j\le2}\mu_i\mu_j\le3(1-\max_k\mu_k)$.
For positive weights order the moduli $|a_k|$ as $a\ge b\ge c>0$
and put $t=b/c$.
Since $ab\le ac+bc$, we have $a(t-1)\le b$, $1\le t\le2$ and
\[
 1=a^2+b^2+c^2\ge a^2[1+(t-1)^2(1+t^{-2})]
   =a^2(t^2-t+1)^2/t^2.
\]
Thus \eqref{ph:heron} and $(t-2)^2\ge0$ give
\begin{equation}\label{ph:ratio}
 U\le6abc\le\frac{6b^2}{t^2-t+1}\le8c^2 .
\end{equation}
\end{proof}

\begin{lemma}[Distance to a character]\label{orientation}
For $s=|\tfrac13\sum_{j=1}^3 z_j|$ the sharp estimate is
\[
 \min_{\epsilon=\pm1}d(z,u^\epsilon)^2
 \le s^2+
 \begin{cases}
 \frac14\big(1+s-\sqrt{(1+s)(1-3s)}\big)^2,&s\le1/3,\\
 (1-s^2)/2,&s\ge1/3 .
 \end{cases}
\]
In particular the left side is at most $5s^2$, and at most
$3s^2$ if $s\le1/4$.
\end{lemma}
\begin{proof}
Order $|a_1|,|a_2|$ as $b\ge c$. Since $|a_0|=s$, the left side is
$s^2+c^2$. Since $bc\le s(b+c)$ and $b^2+c^2=1-s^2$,
\[
 b+c\le1+s,\qquad
 (b-c)^2=2(1-s^2)-(b+c)^2\ge(1+s)(1-3s).
\]
For $s\le1/3$ equality holds for coefficients $(-s,b,c)$
with $b+c=1+s$, $bc=s(1+s)$. For $s\ge1/3$ we attain
$c^2=(1-s^2)/2$ by $z=(\mathrm e^{\mathrm i\theta},1,1)$,
$|2+\mathrm e^{\mathrm i\theta}|=3s$. Finally $c\le2s$, and
rationalizing the first bound gives $c\le2s/(1+1/\sqrt5)$
for $s\le1/4$.
\end{proof}

\paragraph{A hexagon in the reciprocal plane.}
The frequencies $k,-h,h-k$ sum to zero. When their phases
approximate the same character, we test a fourth frequency
against both orientations of this triangle.

\begin{lemma}[Two orientations]\label{lem:twoorient}
Let $a,b,r$ be the three weights of Lemma~\ref{lem:heron} in any
order with $a\ge b$. For $0<\gamma\le4/9$ and $0\le x\le1$ we have
\[
 f_a(x)+f_b(x)+(1+9\gamma)r+x^2/\gamma\ge1,\qquad
 f_t(x)=\big(\sqrt{t(1-x^2)}-x\sqrt{1-t}\big)_+^2 .
\]
\end{lemma}
\begin{proof}
We claim that $\sqrt{a(1-a)}+\sqrt{b(1-b)}\le3\sqrt r$.
For $r\ge1/9$ use $t(1-t)\le1/4$. Otherwise \eqref{ph:heron}
gives $\sqrt{ab}\le\sqrt r+r\le4\sqrt r/3$, so
\[
 \left(\sqrt{a(1-a)}+\sqrt{b(1-b)}\right)^2
 =(\sqrt{ab}+\sqrt{ab+r})^2-r^2\le9r .
\]
For $x\le\sqrt b$, expansion yields
\[
 f_a(x)+f_b(x)\ge1-r-6x\sqrt r
 \ge1-(1+9\gamma)r-x^2/\gamma .
\]

For $x\ge\sqrt b$ we maximize $1-f_a(x)-x^2/\gamma$.
The left endpoint is settled and the function decreases for
$x\ge\sqrt a$. At an interior maximum we have
\[
 x/\gamma\le\sqrt{1-f_a(x)}
 =\sqrt{(b+r)(1-x^2)}+x\sqrt a\le\sqrt{b+r}+x ,
\]
since the derivative of the middle expression is at most one.
Thus $(1-\gamma)\sqrt b\le\gamma\sqrt{b+r}$. Completing the
square gives
\[
 1-f_a(x)-x^2/\gamma\le\frac{b+r}{1-\gamma}
 \le\frac{1-\gamma}{1-2\gamma}\,r\le(1+9\gamma)r .
\]
\end{proof}

\begin{proof}[Proof of Proposition~\ref{prop:low}]
Suppose $e(X)\le e(B)$. In \eqref{sp:identity} replace $g(t)$
by $\rho^{-1}g(t/\rho)$, $\rho=0.97$. The tail integral
remains nonnegative. By Numerical lemma~\ref{nc:splitting}
and \eqref{eq:bcc},
\begin{equation}\label{phase:budget}
 \sideset{}{'}\sum_{v\in\Lambda^*} W_v|S_v|^2<1,\qquad
 W_v=\rho^2w(\rho|v|)/0.005208\quad(v\ne0).
\end{equation}
Return to the reciprocal basis $k,h,g$ in \eqref{coordinates}.
Choose the signs of $k,h$ so that $z_k,z_h$ are nearer to
$u,\bar u$, respectively, allowing ties. Put
\[
 (v_1,v_2,v_3)=(k,-h,h-k),\qquad
 T=\sum_{i=1}^3 W_{v_i}|S_{v_i}|^2,\qquad m=W_{k+h}.
\]
Translating $g$ by $\mathbb Zk+\mathbb Zh$, we may assume that its
orthogonal projection onto the plane of $k,h$ lies in both triangles with
vertices $v_i$ and $-v_i$, $1\le i\le3$. Indeed, the linear map
sending $k,h$ to unit vectors
at angle $\pi/3$ sends the intersection to the regular Voronoi
hexagon.

By Numerical claim~\ref{nc:low}, for some $0<\gamma\le4/9$ and
each sign separately,
\[
 1-|S_{k+h}|^2\le T,\quad d(z_{v_i},u)^2\le\gamma T\ (1\le i\le3),\quad
 W_g\ge1+9\gamma,\quad \sum_{i=1}^3 W_{g\mp v_i}\ge1-m .
\]
In particular $T+m(1-T)<1$, so $m<1$.
For $x=\sqrt{\gamma T}$, projection onto $u$ gives
\[
 |S_{g-v_i}|^2=|\langle z_g,z_{v_i}\rangle|^2
 \ge f_{|\langle z_g,u\rangle|^2}(x).
\]
For $g+v_i$ replace $u$ by $\bar u$. Writing $a,b$ for these
two Fourier weights of $z_g$ in decreasing order, we obtain
from \eqref{phase:budget} and Lemma~\ref{lem:twoorient},
since the frequencies are distinct up to sign,
\[
 1>T+m(1-T)+(1-m)\big[(1+9\gamma)|S_g|^2+f_a(x)+f_b(x)\big]
 \ge T+m(1-T)+(1-m)(1-T)=1 .
\]
\end{proof}

\begin{numclaim}[The two triangles]\label{nc:low}
Under \eqref{phase:budget}, with the signs and lifts chosen above,
the phase and weight bounds in the proof of
Proposition~\ref{prop:low} hold throughout \eqref{eq:widerlow}
with $\gamma=\min\{4/9,|k|^2+|h|^2-0.65\}$.
\end{numclaim}
\begin{proof}
Write $A=|k|^2$. For $q\le0.668$, $A>0.4794$ gives
$1/(3\sqrt A\,y)\ge3A/4>0.944-1.22A$.
For $q\le0.75$, $A>0.4108$ and $\sqrt A(0.944-1.22A)$
decreases. Thus \eqref{eq:widerlow} includes all such shapes
with $y\le1.16$.

\emph{Two minorants.}
With $p=3.141592654$ as in \eqref{ar:Phi}, for $0<t=|v|^2\le1.31$
define $Y(t)>0$ by
\[
 W_v\ge Y(t)^{-2}:=\frac{P_*(\rho^2t)}{0.005208\,pt}.
\]
The inequality follows from \eqref{ar:weight}. By Section~\ref{sec:split},
$Y^{-1},Y^{-2}$ are products of
positive decreasing convex functions, and $Y^2$ is increasing
and convex since $1/P_*$ is increasing and log-convex.
We use
\begin{equation}\label{eq:minorant}
 W_v\ge\max\left\{\frac{(1.31-t)_+^2}{0.321^2},\ 25.75-27t\right\}.
\end{equation}
Indeed, at both ends of $[0,1.31]$ the tangents to $Y^{-1}$
at $1.1108$ and to $Y^{-2}$ at $0.7965$ exceed
$(1.31-t)/0.321$ and $25.75-27t$ by more than $0.001$ and
$0.04$, respectively, by \eqref{ar:Phi}. For $t>1.31$ use $W_v\ge0$.

\emph{The planar phases.}
Put $\alpha=k\cdot h/A$ and $J=1/(3\sqrt A\,y)$. Then
\[
 B=|h|^2=J+\alpha^2A,\quad C=|h-k|^2=J+(1-\alpha)^2A,\quad
 s=|h+k|^2=J+(1+\alpha)^2A .
\]
By \eqref{coordinates}, $|\alpha|\le1/2$ and
$3A/4\le J\le2/(3\sqrt{3A})$. The upper bound is convex, so
\[
 0.4108\le A\le0.642,\quad A\le B\le0.705,\quad
 J\le0.815-0.52A .
\]
Since $|S_v|\le1/\sqrt{W_v}\le Y(t)$, Lemma~\ref{orientation} gives
\[
 \min_{\epsilon=\pm1}d(z_v,u^\epsilon)^2\le R(t)W_v|S_v|^2,\qquad
 R(t)=Y(t)^2\left(1+
 \frac4{(1+\sqrt{(1-3Y(t))_+/(1+Y(t))})^2}\right).
\]
Indeed, the factor in parentheses increases with $Y$ and is
obtained by rationalizing the bound for $s\le1/3$.
For $t\le0.65$ we have $Y(t)<1/3$, and $R$ is convex since the
expansion of
$R-Y^2=(1+Y-\sqrt{1-2Y-3Y^2})^2/4$ has nonnegative
coefficients in $Y^k=(Y^2)^{k/2}$, $k\ge2$.

The triangle and Cauchy inequalities yield
\[
 1-|S_{k+h}|^2,\ d(z_{v_i},u)^2\le(R(A)+R(B))T.
\]
Since $R(0.642)+R(0.705)<0.991$, \eqref{phase:budget} implies
$m<1$, hence $s>1$ by $Y(1)<1$.
Projection onto $z_k$ also gives
\[
 d(z_h,\bar u)^2\le |S_h|^2+\big(|S_{h-k}|+d(z_k,u)\big)^2.
\]
Replacing $(h,k,u)$ by $(h-k,-k,\bar u)$ and using $B\le C$,
we may therefore bound $d(z_{v_i},u)^2$ by
$(R(A)+Y(C)^2)T$ whenever $C\le1.31$.

If $A+4B\le3$, the convex function $R(A)+R(B)-\gamma$
is negative at all three vertices of
$0.4108\le A\le B\le(3-A)/4$, since
\[
 R(0.4108)<0.059,\qquad R(0.6)<0.222,\qquad R(0.6473)<0.343.
\]
Otherwise $\alpha>0$, since $-1/2\le\alpha\le0$ would give
$s+3B\le4J+A\le3.26-1.08A$, hence $s<1.01-0.33A<1$.
For $b=\max\{A,(3-A)/4\}$ we then have
\[
 C\le A+B-2\sqrt{A(B-0.815+0.52A)}
   \le A+b-2\sqrt{A(b-0.815+0.52A)},
\]
since $0<b-0.815+0.52A\le B-0.815+0.52A\le A/4$.
The last bound is convex on each linear piece of $b$ by
concavity of the geometric mean. At $A=0.4108,0.6,0.642$ it is
below $0.784,0.718,0.642$, respectively. Substituting these
bounds gives $R(A)+Y(C)^2<0.28,0.37,0.42$, respectively,
each below $\min\{4/9,A+b-0.65\}$. Convexity and monotonicity
of $Y^2$ give the required estimate throughout.

\emph{The two weight bounds.}
The squared height of $g$ above the plane is $D=1/(9AJ)$.
The hexagon has vertices $\pm(v_i-v_j)/3$, $1\le i<j\le3$, so
$|g|^2\le D+(2B+2C-A)/9$.
Since $1<s\le0.815+((1+\alpha)^2-0.52)A$, we have
$\alpha>-1/8$. On $[-1/8,1/8]$ and $[1/8,1/2]$, respectively,
convexity gives
\[
 \frac{4-4\alpha+7\alpha^2}3\le
 \begin{cases}
 \tfrac{31}{16}-(1+\alpha)^2/2,&|\alpha|\le1/8,\\
 5/4,&1/8\le\alpha\le1/2.
 \end{cases}
\]
Using $s>1$ again, we obtain
\[
 3|g|^2+A+B\le3D+\tfrac73J+\tfrac13(4-4\alpha+7\alpha^2)A
 \le3D+\tfrac73J+\max\{31A/16+(J-1)/2,5A/4\}<3.4 .
\]
For the last inequality the right side is convex in $(A,J)$
and below $3.39$ at the four vertices of
\[
 A\ge0.4108,\qquad
 \max\{0.944-1.22A,3A/4\}\le J\le0.815-0.52A .
\]
Thus \eqref{eq:minorant} gives $W_g\ge1+9\gamma$.

For each choice of sign let $P$ be the orthogonal projection of
$\pm g$ onto the plane of $k,h$. Write
\[
 P=\sum_{i=1}^3\lambda_i v_i,\qquad
 \lambda_i\ge0,\qquad \sum_{i=1}^3\lambda_i=1 .
\]
Below $i$ runs from $1$ to $3$ and $i<j$ means $1\le i<j\le3$.
We test the three distances with the barycentric weights,
giving the additional frequency $h+k$ weight proportional to
$C-B$. Put
\[
 z=\frac{4(C-B)}{5A}=\frac45(1-2\alpha)\in[0,1],\qquad
 \sigma=\frac{11}{20}-\frac z5 .
\]
By \eqref{eq:minorant} and $x_+^2\ge2tx-t^2$ for $t\ge0$,
\begin{align*}
 0.321^2\Big(m+\sum_i W_{g\mp v_i}-1\Big)
 &\ge K-2\sigma\sum_{i<j}\lambda_i\lambda_j(|v_i-v_j|^2-\sigma),\\
 K&=2\sigma(1.31-D)-\sigma^2-0.321^2
       +\tfrac z2(1.31-s)-\tfrac{z^2}{16}.
\end{align*}
Here we took $t=z/4$ for $m$ and $t=\sigma\lambda_i$ for $W_{g\mp v_i}$.
We used $|g\mp v_i|^2=D+|P-v_i|^2$ and
$\sum_i\lambda_i|P-v_i|^2=\sum_{i<j}\lambda_i\lambda_j|v_i-v_j|^2$.
For fixed $\alpha,\lambda_i$ the lower bound is concave in
$(A,J)$, since $D$ is convex and the squared planar lengths
are affine. It suffices to check the four vertices of
\[
 A\ge0.4108,\qquad
 \max\{0.944-1.22A,(1-\alpha^2)A\}\le J\le0.815-0.52A .
\]

Subtracting $\sigma$ from the squared sides gives a new triangle
with squared sides
\[
 a=s-\sigma,\qquad b=2(A+C)-B-\sigma,\qquad c=2(B+C)-A-\sigma.
\]
Indeed $b-a=3(C-B)\ge0$, $c-b=3(B-A)\ge0$ and
$a-(B-A)=(3-5z/4)A-\sigma>0$, so $-2a<a+b-c\le a$.
With the circumcentre as origin and corresponding vertices $w_i$,
\[
 \sum_{i<j}\lambda_i\lambda_j(|v_i-v_j|^2-\sigma)
 =\frac{abc}{\Delta}-\left|\sum_i\lambda_iw_i\right|^2,\qquad
 \Delta=4ab-(a+b-c)^2>0.
\]
We prove $K\Delta>2\sigma abc$ by substituting
$\alpha=(4-5z)/8$. At $A=0.4108$,
\[
 K\Delta-2\sigma abc>\frac3{250}
 \begin{cases}
 (1-5z)^2,&J=0.944-1.22A,\\
 (3-5z)^2,&J=0.815-0.52A .
 \end{cases}
\]
At $J=(1-\alpha^2)A$ we have $B=A$, $c=b$ and
$\Delta=a(4b-a)$. Cancelling $a$ gives the two comparisons
\[
 N^2(1-\alpha^2)\big[K(4b-a)-2\sigma b^2\big]>
 \begin{cases}
 0,&N=2.22-\alpha^2,\quad NA=0.944,\\
 (1-z)^2(\tfrac23+\tfrac32z),&N=1.52-\alpha^2,\quad NA=0.815.
 \end{cases}
\]
Write the left side minus the right side of each inequality as
$\sum_{j=0}^n c_jz^j$, where $n$ is its degree. Then
$c_0>1/20000$ and $\sum_{j=1}^k c_j>1/400$ for $1\le k\le n$.
Indeed, it suffices to check these partial sums at $k=1$ and
at the ends of the negative runs, namely $4,6$ in the first two
cases, $2,5,9$ in the third, and $6,9$ in the fourth.
Summation by parts now gives positivity on $[0,1]$.
\end{proof}

\section{Comparison with equally spaced layers}\label{sec:gaps}

In this section we prove Proposition~\ref{prop:layers} by comparing
three successive steps with a single repeated step. We allow the
period to vary. A common supporting line in the gap variable
suffices, since the three deviations from the mean sum to zero.

\subsection{The gaps and the energy of a stack}\label{sec:layer}

For $H=q^{2/3}$ as in Section~\ref{sec:shapes}, order the sites
of $2^{-1/3}X$ by height in a period of length $3H/2$.
The vertical gaps and horizontal shifts are
\[
 Hs_j=H(1/2+d_j),\qquad \alpha_j\in(\mathbb R/\mathbb Z)^2
 \quad (j=0,1,2),\qquad \sum_{j=0}^2d_j=0 .
\]
Unless otherwise specified, step indices are cyclic modulo three,
sums over steps run from $0$ to $2$, and
$\langle u_j\rangle=\tfrac13\sum_{j=0}^2u_j$.
We use coordinates dual to the basis of $\Gamma^*$ for the shifts.
The last step includes the period shear. For $2^{-1/3}L_*$ we have
$d_j=0$, $\alpha_j=\alpha_*=(1/2,1/2)$.

We first control the gaps by $k,h,h-k$ in \eqref{coordinates}. The following
inequality will also be used in Section~\ref{sec:triangle}.

\begin{lemma}[Three values with fixed mean and variance]\label{lem:triple-average}
Let $t_0,t_1,t_2$ have mean $t$ and variance $a^2/2$, $a\ge0$.
If $f\in C^3$ and $f^{(3)}\ge0$ on an interval containing the
three values and both comparison points below, then
\[
 \sum_{j=0}^2 f(t_j)\ge f(t-a)+2f(t+a/2).
\]
For $f^{(3)}\le0$ the inequality reverses. In particular, for
three angular gaps $0\le\theta_j\le\pi$ of sum $2\pi$, if
$a^2=\tfrac23\sum_{j=0}^2(\theta_j-2\pi/3)^2$ then
\begin{equation}\label{eq:iso}
 3+2\sum_{j=0}^2\cos\theta_j\ge\varphi(a)^2,\qquad
 \varphi(a)=2\cos(\pi/3-a/2)-1 .
\end{equation}
The bound is sharp for the isosceles triangle whose gaps are
$2\pi/3-a,\,2\pi/3+a/2,\,2\pi/3+a/2$.
\end{lemma}
\begin{proof}
Cauchy's inequality on the other two entries gives $|t_j-t|\le a$.
For $a>0$ interpolate $f$ by the quadratic matching its values
at $t-a,t+a/2$ and its derivative at $t+a/2$. Then
\[
 \sum_{j=0}^2 f(t_j)-f(t-a)-2f(t+a/2)
 =\sum_{j=0}^2\frac{f^{(3)}(\xi_j)}6(t_j-t+a)(t_j-t-a/2)^2
\]
for some $\xi_j$ in the interval, by Hermite interpolation and
equality of the first two moments. The case $a=0$ gives equality.
For the angles, $\sum_{j=0}^2\theta_j^2\le2\pi^2$ gives $a\le2\pi/3$, so both
comparison points lie in $[0,\pi]$. Now apply the inequality
to the cosine and use the double-angle formula.
\end{proof}

\begin{lemma}[The variance of the gaps]\label{lem:gapall}
Suppose $q\ge0.66$ and $e(X)\le e(B)$. Define $\delta\ge0$ and $v$ by
\[
 \delta^2=\tfrac23\sum_j d_j^2,\qquad
 v=2\sin\left(\tfrac\pi3(1/2-\delta)\right).
\]
Then $|d_j|\le\delta<1/4$. For any lower bounds $A,B$ satisfying
$0.11\le A\le w(\lambda)$ and
$0\le B\le\min\{A,w(|h|),w(|h-k|)\}$,
\begin{equation}\label{gate}
 (1-v)^2\big(A(1+v)^2+2B\big)<9\cdot0.003878 .
\end{equation}
\end{lemma}
\begin{proof}
The phases at $k$ have gaps $\theta_j=4\pi s_j/3$.
Since $\lambda^3=4/(27q^2)<0.71^3$,
\eqref{eq:shortweight} and \eqref{eq:budget} give
\[
 w(\lambda)>0.11,\qquad
 3|S_k|<\sqrt{9\cdot0.003878/0.11}<\varphi(3/4)<1 ,
\]
using $\sin x\ge x-x^3/6$, $\cos x\ge1-x^2/2$ at $x=3/8$.
Three unit vectors in a semicircle have sum of length at least
one, since the sum of the extreme two has nonnegative scalar
product with the third. Hence $0<\theta_j<\pi$. By
\eqref{eq:iso} and monotonicity of $\varphi$,
\[
  \max_j|\theta_j-2\pi/3|\le4\pi\delta/3<3/4 .
\]
Pairing cosines whose arguments differ by $\theta_j$ yields
\[
 9(|S_h|^2+|S_{h-k}|^2)\ge6-4\sum_j\cos(\theta_j/2).
\]
Add $9A|S_k|^2=A(3+2\sum_j\cos\theta_j)$ to $B$ times this
inequality. Since $\cos(\pi/3+3/8)>1/8$,
\[
 (2A\cos\theta-4B\cos(\theta/2))^{(3)}
 =\sin(\theta/2)(4A\cos(\theta/2)-B/2)\ge0
 \quad(0\le\theta\le2\pi/3+3/4).
\]
By Lemma~\ref{lem:triple-average} the resulting lower bound is
least at $(-\delta,\delta/2,\delta/2)$ in the $d_j$ variables.
Its value is $A(1-v^2)^2+2B(1-v)^2$, proving \eqref{gate}
by \eqref{eq:budget}.
\end{proof}

In the layer region $e(X)\le e(B)$ thus implies $s_j>0$.
For each $p=(i,j)\in\mathbb Z^2\setminus\{0\}$ let
$\sqrt H\,r$ be the length of its vector in $\Gamma^*$. Put
\[
 r^2=(i+jx)^2/y+j^2y,\quad t=2\pi qr,\qquad
 z_k=\mathrm e^{-ts_k+2\pi\mathrm i p\cdot\alpha_k}.
\]
Throughout Section~\ref{sec:gaps}, a prime on a frequency sum
selects the representative of $\{p,-p\}$ with $j>0$ or $(j=0,\ i>0)$.
Here $k$ indexes the layers modulo three. The amplitude at layer
$k$ due to this and all preceding layers satisfies
\[
 A_{k+1}=1+z_k A_k,\qquad
 A_k=1+\sum_{m=1}^\infty\prod_{\ell=1}^m z_{k-\ell}.
\]
The series converges since $|z_k|<1$. For
$f(r)=\operatorname{erfc}(\sqrt\pi r)/r$ and $K=4\pi q/3$,
horizontal Fourier expansion yields
\begin{align}
 \mathcal F:=\frac{e(2^{-1/3}X)-e(B_0)}{\sqrt H}
 &=-2+2\sideset{}{'}\sum_p f(r)-e(B_0)q^{-1/3}
 +\frac{\pi q}{12}+K\langle d_k^2\rangle
 +\sideset{}{'}\sum_p\frac{\mathcal S_p-1}{r},\label{eq:layer}\\
 \mathcal S_p&=2\operatorname{Re}\langle A_k\rangle-1
   =\langle(1-|z_k|^2)|A_k|^2\rangle .\notag
\end{align}
The last identity follows by averaging $|A_{k+1}-1|^2=|z_kA_k|^2$.
For related layer decompositions see B\'etermin and Petrache \cite{BP}.

With $\{\cdot\}$ denoting fractional part and $B_2(u)=u^2-u+1/6$,
the zero mode $3\pi H^2 B_2(\{2v/(3H)\})$ at height $v$ has mean zero
and negative second derivative $4\pi H(\delta_0-2/(3H))$. Since $H^{3/2}=q$, its
normalized contribution is
\[
 \frac{\pi q}{2}\left(3B_2(0)+2\sum_{k=0}^2 B_2(2s_k/3)\right)
 =\frac{\pi q}{12}+K\langle d_k^2\rangle .
\]
For $p\ne0$ the single-layer potential is the decaying solution in
\[
 (-\partial_v^2+4\pi^2Hr^2)\frac{\sqrt H}{r}
 \mathrm e^{-2\pi\sqrt H r|v|}=4\pi H\delta_0 .
\]
Each step multiplies the amplitude by $z_k$. The layers above
and below give conjugate sums on averaging, and the opposite
frequencies cancel the factor $1/2$, giving $(\mathcal S_p-1)/r$.

Within a layer, $\mathcal L=\sqrt H\,\Gamma$ has covolume one.
Splitting the Gaussian integral for $1/r$ at one and applying
Poisson summation on $(0,1)$ gives, in distributions on
$\mathbb R^2/\mathcal L$,
\[
 \sum_{0\ne\xi\in\mathcal L^*}\frac{\mathrm e^{2\pi\mathrm i \xi\cdot z}}{|\xi|}
 =\sum_{0\ne\xi\in\mathcal L^*} f(|\xi|)\mathrm e^{2\pi\mathrm i \xi\cdot z}
 +\sum_{a\in\mathcal L} f(|z-a|)-2 .
\]
Since $\mathcal L^*$ is a rotation of $\mathcal L$ and
$f(r)-1/r\to-2$ at zero, half the regular part is
$-2+2\sum'_p f(r)$. This proves \eqref{eq:layer}.

The shifts cannot be minimized in pairs. For square layers with
$q=y=1$, $x=0$ and zero shear, $\sum_{k=0}^2\alpha_k\in\mathbb Z^2$.
Assigning the half-period to every pair at equal spacing would give,
for $s=\mathrm e^{-\pi r}$, $c=(-1)^{i+j}$,
\[
 \mathcal S_p=1+2\frac{cs+cs^2+s^3}{1-s^3}
 =\frac{1+cs}{1-cs}-\frac{2(1-c)s^2}{(1-s^3)(1+s)}
\]
by summing the two paths around the period. This falls below
the BCC value whenever $i+j$ is odd.

We now allow arbitrary shear. Thus $\min_\alpha\mathcal F$ minimizes
over all three shifts $\alpha_0,\alpha_1,\alpha_2$ independently.

\begin{proposition}[The height of a stack]\label{prop:height}
Fix $x,y$ and $s_j>0$ with $\sum_j s_j=3/2$. Let $X_q$ denote
the unit-density configuration with these data and prescribed
shifts in \eqref{eq:layer}. Then
\[
 q\longmapsto
 \min_{\alpha_0,\alpha_1,\alpha_2}
    \frac{e(2^{-1/3}X_q)}{q^{1/3}}
    -\pi q\left(\frac1{12}+\frac43\langle d_j^2\rangle\right)
\]
is strictly concave and strictly increasing on $(0,\infty)$.
\end{proposition}
\begin{proof}
Translate each $\alpha_j$ by $s_jv$, $v\in\mathbb R^2$. A path
with total gap $z$ and shift $b$ then satisfies
\[
 \left(\partial_q^2+\frac{(\partial_{v_1}+x\partial_{v_2})^2}{y}
       +y\partial_{v_2}^2\right)
 \mathrm e^{-2\pi qrz}\cos(2\pi p\cdot(b+zv))=0 .
\]
The sum over all starting layers, path lengths $m\ge1$
and primed frequencies is harmonic by exponential convergence.
The term subtracted in the proposition is the zero mode.

Subtract the chord joining the minima at any two heights.
If the difference attains its minimum at an interior height,
fix the minimizing shifts. The strong minimum principle at
$v=0$ and analyticity give constancy for all $q>0$ and $v$.
Choose $v$ such that $\sum_j(\alpha_j+s_jv)=0$ modulo
$\mathbb Z^2$. The vertical period $2^{1/3}(3/2)q^{2/3}$
at unit density tends to zero with $q$, so \eqref{eq:split}
forces $e(X_q)\to\infty$, contradicting affine dependence of
the normalized expression on $q$. This proves strict concavity.
As $q\to\infty$, the interlayer terms vanish uniformly. Strict
increase follows from the finite limit $-2+2\sum'_p f(r)$.
\end{proof}

Thus only $-e(B_0)q^{-1/3}$ can lower $\min_\alpha\mathcal F$
below its chord in $q$ (Lemma~\ref{ip:strict}).
At a minimum over shifts and heights with fixed relative gaps,
\[
 0<-\frac{e(2^{-1/3}X_q)}{3q^{4/3}}
 -\frac\pi{12}(1+16\langle d_j^2\rangle).
\]
Indeed, the expression of Proposition~\ref{prop:height} at the
minimizing shifts touches the minimum from above. Its derivative
is positive by comparison with a chord to the right, and
$\partial_q e(2^{-1/3}X_q)=0$.

\subsection{A common supporting line for the three steps}
Fix a nonzero mode $p$. For one gap $1/2+d$ and shift $\alpha$ put
\[
 D(d,\alpha)=\frac{\cosh(t(1/2+d))-\cos(2\pi p\cdot\alpha)}
                   {\sinh(t(1/2+d))},\qquad
 D_j=D(d_j,\alpha_j)=\frac{|1-z_j|^2}{1-|z_j|^2}.
\]
For a repeated step $\mathcal S_p=1/D$. In general,
$\langle(1-z_j)A_j\rangle=1$ suggests comparing
$\mathcal S_p$ to $1/\langle D_j\rangle$.

\begin{lemma}[The odd cycle and its variance]\label{lem:odd}
For an $n$-periodic sequence $|z_j|\le\eta<1$, take indices
modulo $n$ and use $\langle u_j\rangle=n^{-1}\sum_{j=0}^{n-1}u_j$
in the definitions of $A_j,D_j,\mathcal S_p$. Then
$\mathcal S_p\langle D_j\rangle\ge1$. If $n$ is odd, equality
holds precisely when all $z_j$ coincide. More generally for odd
$n$ and real $\beta$,
\begin{equation}\label{positive}
 \mathcal S_p\ge 2\beta-\beta^2\langle D_j\rangle
   +\chi\langle(1-\beta D_j)^2\rangle
\end{equation}
whenever
\begin{equation}\label{newchi}
 0\le\chi\le\frac{1-\eta}{1+\eta}\sin^2\frac{\pi}{2n}.
\end{equation}
The factor $\sin^2(\pi/(2n))$ is best possible uniformly in $\eta$.
\end{lemma}
\begin{proof}
Set $b_j=(1-\overline z_j)/(1-|z_j|^2)$ and $e_j=A_j-\beta b_j$.
Completing the square gives
\begin{equation}\label{eq:oddsquare}
 \mathcal S_p-2\beta+\beta^2\langle D_j\rangle
     =\langle(1-|z_j|^2)|e_j|^2\rangle .
\end{equation}
Taking $\beta=1/\langle D_j\rangle$ gives the first inequality.
Since $z_jb_j=1-\bar b_j$ and $2\operatorname{Re}b_j=1+D_j$,
\[
 e_{j+1}-z_je_j=1+\beta-\beta(b_{j+1}+\bar b_j).
\]
By uniqueness of the cyclic solution, equality holds exactly
when the right side vanishes. Then $\operatorname{Im} b_j$ is
constant and $\operatorname{Re} b_j$ alternates about its mean.
For odd $n$, $b_j$ and hence $z_j=(1-\bar b_j)/b_j$ are constant.

For arbitrary $\beta$ put $r_j=1-\beta D_j$. Taking real parts
and using $|\cos(\pi k/n)|\ge\sin(\pi/(2n))$ for
$k=0,\ldots,n-1$ in the discrete Fourier expansion gives
\[
 \sin^2\frac{\pi}{2n}\langle r_j^2\rangle
 \le\left\langle\left(\frac{r_j+r_{j+1}}2\right)^2\right\rangle
 \le(1+\eta)^2\langle |e_j|^2\rangle .
\]
Now \eqref{eq:oddsquare} gives \eqref{positive}.
For sharpness take $\beta=1$, $z_j=\eta\cos(\pi(n-1)j/n)$.
As $\eta\downarrow0$,
\[
 r_j=2z_j+O(\eta^2),\qquad e_j=z_{j-1}+z_j+O(\eta^2),
 \qquad
 \frac{\langle(1-|z_j|^2)|e_j|^2\rangle}{\langle r_j^2\rangle}
 \to\sin^2\frac{\pi}{2n}.
\]
\end{proof}

Returning to $j=0,1,2$ modulo three, we have
$\sum_j(r_j+r_{j+1})^2=\sum_j r_j^2+(\sum_j r_j)^2$.
Retaining the dependence on $z_j$ sharpens \eqref{newchi}.

\begin{lemma}[A tangent with a variance term]\label{lem:threevar}
Suppose $n=3$, $s_j\ge s_*>0$ and $ts_*\ge1$. Set
\[
  c=\coth(ts_*),\qquad b=\frac1{\sinh(ts_*)}.
\]
If $0<1/\beta\le c+b$, then \eqref{positive} holds whenever
\begin{equation}\label{eq:gaincoeff}
 0\le\chi\le\frac1{8c+5b/2-4/\beta}.
\end{equation}
In this range $3\chi D<1+2\chi/\beta$ for every $D\le c+b$.
\end{lemma}
\begin{proof}
With $b_j,e_j,r_j$ as in the preceding proof, let
$\bar D=\langle D_j\rangle$, $u_j=D_j-\bar D$ and
$v=\beta^{-1}-\bar D$. Then $y_{j+1}=\beta(v/2+u_j)$ solves
$y_{j-1}+y_j=r_j$. Testing the recursion for $e_j$ against $y_j$
and taking real parts gives
\[
 \tfrac12\sum_j r_j^2
 =\operatorname{Re}\sum_j (y_{j-1}-z_jy_j)e_j .
\]
By Cauchy's inequality and \eqref{eq:oddsquare} it suffices to
bound the following sum. Since differences of squares telescope,
$\sum_j u_j=0$ and $\sum_j u_j^3=3u_0u_1u_2$,
\begin{align*}
 \sum_j\frac{|y_{j-1}-z_jy_j|^2}{1-|z_j|^2}
 &=\frac12\sum_j\frac{1+|z_j|^2}{1-|z_j|^2}(y_{j-1}-y_j)^2
      +\sum_jD_jy_{j-1}y_j\\
 &\le\beta^2\left(\frac{3\bar D}4v^2
   +\frac{3c-\beta^{-1}}2\sum_j u_j^2+\sum_j u_j^3\right).
\end{align*}
Relabel cyclically so that $u_0=\max_j u_j$ and write $V=\sum_j u_j^2$.
Since $|D_j-c|\le b$,
\[
 2\sum_j u_j^3=u_0 V-2u_0(u_1-u_2)^2\le(c+b-\bar D)V,
 \qquad V\le\sum_j(D_j-c)^2\le3b^2 .
\]
Hence the parenthesis is bounded by
\[
 \frac{3\bar D}4 v^2+
 \left(2c+\frac b2-\frac1\beta+\frac v2\right)V
 \ \le\ \left(2c+\frac{5b}8-\frac1\beta\right)(3v^2+V).
\]
Indeed $(v/2-b/8)V\le v^2 V/(2b)\le3bv^2/2$
and $2c+5b/8-1/\beta-\bar D/4\ge b/2$ since $c/b=\cosh(ts_*)\ge3/2$.
This gives \eqref{eq:gaincoeff} since $\beta^2(3v^2+V)=\sum_j r_j^2$.
Finally, $3D+2/\beta\le5(c+b)<8c+5b/2$.
\end{proof}

\paragraph{The choice of comparison step.}
Fix $0<s_*\le\min_{0\le j\le2}s_j$. At each primed frequency
take $\eta=\exp(-ts_*)$ and choose $\beta>0,\chi$ as in
Lemma~\ref{lem:odd} or \ref{lem:threevar}. These coefficients may
depend on $p$ but are common to the three steps. Assume
$\beta-1=O(\mathrm e^{-t/2})$ as $|p|\to\infty$.
Since $\sum_{j=0}^2d_j=0$, for any slope $\ell$ we have
\begin{align}
 \mathcal F&\ge\langle J(d_j,\alpha_j)\rangle,\notag\\
 J(d,\alpha)&=-2+2\sideset{}{'}\sum_p f(r)-e(B_0)q^{-1/3}
       +\pi q/12+Kd^2-\ell d\notag\\
 &\qquad+\sideset{}{'}\sum_p
 \frac{2\beta-1-\beta^2 D(d,\alpha)+\chi(1-\beta D(d,\alpha))^2}{r}.
 \label{eq:J}
\end{align}
At a repeated step $(0,\alpha)$ the choice
$\beta=1/D(0,\alpha)$ gives equality term by term.

For $w>0$ put
\begin{equation}\label{eq:chord}
 P_w(A,B)=\min(A,B)-\frac{(w-|A-B|)_+^2}{4w},
 \qquad P_0(A,B)=\min(A,B).
\end{equation}

\begin{lemma}[Interpolation from two values]\label{lem:chord}
Let $f(t)-Mt^2/2$ be concave on $[a,b]$ with $M\ge0$.
If $f(a)\ge A$ and $f(b)\ge B$, then
\[
 \min_{[a,b]} f\ge P_w(A,B),\qquad w=M(b-a)^2/2 .
\]
This bound is sharp. For $A,B>0$ it is positive precisely when
$\sqrt A+\sqrt B>\sqrt w$.
\end{lemma}
\begin{proof}
At $t=(1-u)a+ub$ concavity gives
\[
 f(t)\ge (1-u)A+uB-wu(1-u).
\]
The quadratic on the right attains $P_w(A,B)$ and is itself
admissible. For $A,B>0$ it equals
\[
 \big((1-u)\sqrt A-u\sqrt B\big)^2+
 u(1-u)\big((\sqrt A+\sqrt B)^2-w\big).
\]
The square vanishes at an interior point, proving the criterion.
\end{proof}

Thus $P_w$ increases weakly in each endpoint value, decreases
weakly in $w$, and equals $\min(A,B)$ if $|A-B|\ge w$.

For $\ell=0$ in \eqref{eq:J} put $h(d)=\min_\alpha J(d,\alpha)$,
where the single shift $\alpha$ ranges over $(\mathbb R/\mathbb Z)^2$.

\begin{lemma}[Concavity after minimizing the shift]\label{lem:support}
On a closed interval $I$ containing zero in its interior,
suppose $1/2+d\ge s_*>0$ and take the coefficients
as in \eqref{eq:J}. Then
$h(d)-Kd^2$ is concave. Moreover
\begin{equation}\label{ip:gap-curvature}
 \sup_\ell\min_{d\in I}\{h(d)-\ell d\}
 =\min_{a\le0\le b}\frac{b h(a)-a h(b)}{b-a},
\end{equation}
where $a,b\in I$ and the value at $a=b=0$ is $h(0)$.
In particular, if $H_a,H_b$ bound $h$ from below at the
ends of $[a,b]\subset I$, then for every slope $\ell$,
\begin{equation}\label{ip:two}
 \min_{a\le d\le b}\{h(d)-\ell d\}
 \ge P_{K(b-a)^2}(H_a-\ell a,H_b-\ell b).
\end{equation}

\end{lemma}
\begin{proof}
For $\alpha=(v_1,v_2)$, $u=t(1/2+d)$ and $\theta=2\pi p\cdot\alpha$,
the Poisson kernel
\[
 P=\frac1D=\frac{\sinh u}{\cosh u-\cos\theta}
   =1+2\sum_{m\ge1}\mathrm e^{-mu}\cos(m\theta)
\]
is harmonic in $(u,\theta)$. Thus all such kernels are harmonic
for the same operator
\[
 \partial_d^2+\frac{q^2}{y}
 \big((\partial_{v_1}+x\partial_{v_2})^2+
 y^2\partial_{v_2}^2\big)
 =t^2(\partial_u^2+\partial_\theta^2)
\]
on each mode. The summands of \eqref{eq:J} are concave in $P$, since
\[
 \frac{d^2}{dP^2}
 \left(-\frac1P+\chi\left(\frac1P-\frac1\beta\right)^2\right)
 =-2D^3(1+2\chi/\beta-3\chi D)\le0.
\]
Indeed $D\le(1+\eta)/(1-\eta)$ gives $3\chi D\le3/4$ under
\eqref{newchi} for $n=3$, and \eqref{eq:gaincoeff} gives the
sign by Lemma~\ref{lem:threevar}.

Hence $J-Kd^2$ is superharmonic. Subtract the chord of
$h-Kd^2$ on any subinterval. The minimum principle on its
product with the shift torus gives concavity of $h-Kd^2$,
also when the tail is replaced by a constant.

Every affine minorant lies below each chord at zero. Conversely,
for $E$ strictly below all those chords,
\[
 \max_{a<0}\frac{h(a)-E}{a}<\min_{b>0}\frac{h(b)-E}{b}.
\]
Both extrema are attained away from zero since $E<h(0)$.
Any intermediate slope gives a minorant with intercept $E$,
proving \eqref{ip:gap-curvature}. Lemma~\ref{lem:chord}
applied to $h(d)-\ell d$ gives \eqref{ip:two}.
\end{proof}

\subsection{The half-period comparison}\label{ip:anchor}

Take $\chi=0$, $\beta=1/D(0,\alpha_*)$ at each frequency and
choose $\ell$ to make $J_d(0,\alpha_*)=0$. We vary the shift
and the gap in turn.

\paragraph{Varying the shift.}
Write $s=1/2+d$. For each $p=(i,j)$ the coefficient of
$\cos(2\pi p\cdot\alpha)$ in the primed sum for $J/q$ is
\[
 \frac{\beta^2}{qr\sinh(2\pi s qr)}=
 \begin{cases}
 f_s(qr),&i+j\ \text{even},\\
 g_s(qr),&i+j\ \text{odd},
 \end{cases}
 \quad
 f_s(z)=\frac{\coth^2(\pi z/2)}{z\sinh(2\pi sz)},\quad
 g_s(z)=\frac{\tanh^2(\pi z/2)}{z\sinh(2\pi sz)} .
\]
The odd modes ($i+j$ odd) are minimized at $\alpha_*$. We compare
the two modes $(1,0),(0,1)$ with all nonzero even modes.
In the next two results $t=x^2+y^2$ is the squared length
of the second basis vector relative to the first.

\begin{lemma}[The shortest gap controls the shift]\label{lem:twoshapes}
Suppose that
\begin{equation}\label{eq:family}
 q/\sqrt y\ge a,\qquad 0\le x\le x_0\le1/2,\qquad
 1\le x^2+y^2\le h\le4,\qquad s\ge s_0>0 .
\end{equation}
Let $B$ be the tangent to $g_{s_0}(a\sqrt t)$ at $t=(3+h)/4$.
If for $t=1,h$ we have
\begin{equation}\label{ip:matrix}
 \begin{pmatrix}g_{s_0}(a)&0\\0&B(t)\end{pmatrix}
 >
 \sideset{}{'}\sum_{i+j\ {\rm even}}
 pp^{\mathsf T} f_{s_0}\!\left(a\sqrt{i^2+2ijx_0+j^2t}\right),
 \qquad p=(i,j)^{\mathsf T},
\end{equation}
then, uniformly for bounded $q,s$,
\[
 J(d,\alpha)-J(d,\alpha_*)\ge
 c\,\operatorname{dist}(\alpha-\alpha_*,\mathbb Z^2)^2
 \qquad(c>0).
\]
\end{lemma}
\begin{proof}
For each nonzero even mode,
$i^2+2ijx+j^2t\ge t$ by $4\ge t$ if $j=0$, $|i|\ge2x$
if $|j|=1$, and $4y^2\ge t$ otherwise.

Discard the odd modes other than $(1,0),(0,1)$ and divide by
the weight at $(0,1)$. As $q/\sqrt y$ or $s$ increases, the
relative weight of $(1,0)$ is nondecreasing and each even
weight is nonincreasing, by logarithmic differentiation
($w\coth w$ increases and $w/\sinh w$ decreases).
Thus we may take $q/\sqrt y=a$, $s=s_0$, since the divisor
is bounded away from zero on bounded ranges.

Both $f_s(\sqrt t)$ and $g_s(\sqrt t)$ are convex in $t$.
For $f_s$ use the positive exponential expansions of $\coth$
and $1/\sinh$. For $g_s$ use
$\tanh w/w=\int_0^1\cosh(rw)^{-2}\,dr$ and the Euler products
for $\cosh w$ and $\sinh w/w$. Both $\tanh w/w$ and
$w/\sinh w$, hence also $g_s(w)$, are positive mixtures of
Gaussians in $w$.

Replace the second unit weight by its tangent $B(t)$. Each
even weight multiplies a nonpositive cosine difference. The
lower bound is therefore concave on $[-x_0,x_0]\times[1,h]$ in
$(x,t)$, so by reflection only $(x_0,1),(x_0,h)$ remain.

Put $(u,v)=2\pi(\alpha-\alpha_*)$ and $U=1-\cos u$, $V=1-\cos v$.
For $i,j>0$ with $i+j$ even the weight at $(-i,j)$ dominates that at $(i,j)$.
Pairing the signs and using
\[
 1-\cos(iu)\cos(jv)\le i^2U+j^2V,\qquad
 |\sin(iu)\sin(jv)|\le2ij\sqrt{UV}
\]
bounds the even loss by the right side of \eqref{ip:matrix}
at $(\sqrt U,-\sqrt V)$. The left side at the same vector
bounds the unit gain from below. The difference dominates
$U+V$ up to a positive factor.
\end{proof}

\begin{numlemma}[The two layer shapes]\label{nc:fixed}
The comparison \eqref{ip:matrix} holds for $s_0=2/5$ in
\begin{equation}\label{ip:reference}
 (a,x_0,h)=(0.98,0.03,1.22),\qquad(1.72,0.34,1.13).
\end{equation}
For three sites the lower bound on the shortest gap allows us
to use the larger regions
\begin{equation}\label{ip:three}
 (a,x_0,h,s_0)=(0.96,0.07,1.22,0.414),\qquad
                 (1.64,0.353,1.13,0.453).
\end{equation}
More precisely, in either of the latter two regions the first
three bounds of \eqref{eq:family} and $e(X)\le e(B)$ imply
$s_j>s_0$ for all $j$, and the conclusion of
Lemma~\ref{lem:twoshapes} holds.
\end{numlemma}
\begin{proof}
In \eqref{ip:three}, $q\ge a(1-x_0^2)^{1/4}$ gives, respectively,
\[
 q>0.958,\quad \lambda<0.545,\qquad
 q>1.585,\quad \lambda<0.39 .
\]
In both cases \eqref{ar:linear} gives
\[
 \sqrt{w(\lambda)}\big(2\cos(2\pi s_0/3)-1\big)
 \ge\left(\frac{27}{50\lambda}-\frac{13\lambda}{20}\right)
    \big(2\cos(2\pi s_0/3)-1\big)>0.187
\]
by $\cos u\ge 1-u^2/2+u^4/24-u^6/720$. Since $0.187^2>0.034902$
and $1-4\sin^2(\pi s_0/3)=2\cos(2\pi s_0/3)-1$,
\eqref{gate} with $B=0$ gives $s_j>s_0$.

\emph{Four additional odd modes.}
Only the first region of \eqref{ip:three} needs a correction.
With $t,u,v,U,V$ as above, the four odd modes give
\[
 8(1-\cos(u-v))-7(U+V)\le P:=
 \sum_{(i,j)\in\{(\pm2,1),(\pm1,2)\}}\big(1-\cos(iu+jv)\big)\le10(U+V).
\]
Pairing signs gives the upper bound. For the lower bound set
$r=\cos((u-v)/2)$, $w=\cos((u+v)/2)$. The difference is
\[
 2+16r^2-2rw(1+4r^2+4w^2)\ge2(1-|r|)(2|r|-1)^2 .
\]

Normalize the second unit weight to $g_{s_0}(a\sqrt t)$ and put
\[
 \sigma=2\pi sq/\sqrt y,\qquad \sigma_0=2\pi s_0a,\qquad
 m=\mathrm e^{-(\sigma-\sigma_0)/4}.
\]
Each normalized even weight is at most $m$ times its value
at $q/\sqrt y=a$, $s=s_0$. Indeed its relative length
$R=\sqrt{i^2+2ijx+j^2t}$ satisfies $R\ge\sqrt{1+t-2x_0}$, so
\[
 \partial_\sigma\log\frac{\sinh(\sigma\sqrt t)}{\sinh(\sigma R)}
 \le\sqrt t\coth(\sigma_0)-\sqrt{1+t-2x_0}
 \le\sqrt h\coth(\sigma_0)-\sqrt{1+h-2x_0}<-1/4 .
\]
The other factors are nonincreasing. For the four odd modes,
$\sqrt t<R<5/2$ and
$(1-\mathrm e^{-2\sigma\sqrt t})/(1-\mathrm e^{-2\sigma R})$
increases in $\sigma$. Their normalized weights are at least
\[
 \frac{\tanh^2(\pi a/2)}{(5a/2)\sinh(5\sigma_0/2)}
 \mathrm e^{-(R-\sqrt t)(\sigma-\sigma_0)}>\frac{m^6}{800}.
\]
Since $m-m^6\le5(1-m)$ and both unit weights exceed $0.10$,
\[
 (1-m)\big(g_{s_0}(a)U+g_{s_0}(a\sqrt t)V\big)
 \ge(1-m)\frac P{160}\ge(m-m^6)\frac P{800}.
\]
Dividing by $m$ thus restores the endpoint comparison of
Lemma~\ref{lem:twoshapes} with an extra $P/800$ on the left.
By the lower bound on $P$, subtract $7/800$ from each unit
weight and $1/100$ from the even weight at $(-1,1)$.

\emph{The even modes.}
Put $c=2\pi s_0$ and $b=a\sqrt{1-x_0}$. Along each direction
sum over the positive multiples of its shortest even vector.
Since $\coth$ decreases and $\sinh(mw)\ge\mathrm e^{(m-1)w}\sinh w$
for $m\ge1$, $w>0$,
\[
 \sum_{m\ge1}m^2 f_{s_0}(mz)
 \le f_{s_0}(z)\sum_{m\ge1}m\mathrm e^{-(m-1)cz}
 =\frac{f_{s_0}(z)}{(1-\mathrm e^{-cz})^2}.
\]
This bounds each direction in both the matrix and angular
estimates, since $1-\cos(m\theta)\le m^2(1-\cos\theta)$.
Keep $(2,0),(0,2),(\pm1,1)$ with these enlarged weights.
The remaining nonzero even modes contribute at most
\begin{equation}\label{eq:mtail}
 \frac{14.5}b\mathrm e^{-\sqrt{10}bc}I .
\end{equation}
Here $I$ is the $2\times2$ identity. The argument is at least
$b|p|\ge2.9$, where $f_{s_0}(z)\le2.01\,\mathrm e^{-cz}/z$.
By symmetry and summation of squares, for each integer $n\ge1$,
\[
 \sideset{}{'}\sum_{\substack{\max(|i|,|j|)=n\\i+j\ {\rm even}}}
 pp^{\mathsf T}=\frac{n(4n^2+2)}3 I .
\]
Excluding the four directions above leaves no modes for $n=1,2$.
For $n=3,4$ only lengths $\sqrt{10},\sqrt{20}$ remain, with sums
$20I,40I$, respectively. We use the full shell for $n\ge5$.
For $v=bc>2.40$ the coefficient of $\mathrm e^{-\sqrt{10}v}/b$
is therefore at most
\[
 2.01\left(
 \frac{20}{\sqrt{10}}+
 \frac{40\mathrm e^{-(\sqrt{20}-\sqrt{10})v}}{\sqrt{20}}
 +\frac{34\mathrm e^{-(5-\sqrt{10})v}}{1-(6/5)^2\mathrm e^{-v}}
 \right)<14.5 .
\]
Apply the correction in the first region of \eqref{ip:three}
after grouping. The weight at $(-1,1)$ still exceeds that at
$(1,1)$. In all four regions, subtracting the four directions
and \eqref{eq:mtail} from the diagonal matrix in \eqref{ip:matrix} at $t=1,h$ gives
a first diagonal entry $>0.005$ and determinant $>4\cdot10^{-7}$.
For this substitution the tangent slope at $u=(3+h)/4$, $z=a\sqrt u$, is
\[
 \frac{g_{s_0}(z)}{2u}
 \left(\frac{2\pi z}{\sinh(\pi z)}-1-cz\coth(cz)\right).
\]
It suffices to enclose $\pi$ and the square roots between consecutive
multiples of $10^{-6}$ here and in the exponential estimates below.
For $0\le w\le1$ we use
\[
 \frac{3w}{3+w^2}\le\tanh w\le\frac{15w+w^3}{15+6w^2}.
\]
After clearing denominators and multiplying by $\cosh w$,
the derivative of the first difference is
$w(w\cosh w-\sinh w)\ge0$ and that of the second is $w$
times the first difference. Thus for $0\le t\le16$ we bound
$\mathrm e^{-t}$ by setting $w=t/32$ and squaring
$(1-\tanh w)/(1+\tanh w)$ four times.
\end{proof}

\begin{lemma}[Varying the gap]\label{lem:verticalmoment}
Suppose that $\pi q\min(\sqrt y,1/\sqrt y)\ge A$ and
$d\ge-\gamma/2$ for either
$(A,\gamma)=(3.07,1/5)$ or $(3,7/40)$.
For every $K\ge\pi q$ in \eqref{eq:J} we have
\[
 J(d,\alpha_*)-J(0,\alpha_*)\ge
                 (K-0.92\pi q)d^2 .
\]
\end{lemma}
\begin{proof}
For $p=(i,j)\ne0$ write $z=\pi qr$, $u=1+2d$, $c=(-1)^{i+j}$.
At the half-period
$D(d,\alpha_*)=\tanh(uz/2)^c$. Differentiating twice gives
\begin{equation}\label{eq:gaptheta}
 \frac{J_{dd}(d,\alpha_*)}{2\pi q}
 =\frac K{\pi q}+\sum_{p\ne0}c\,\frac{z}{\sinh(uz)}
     \mathrm e^{-ch},\qquad
 h=2\log\frac{\tanh(z/2)}{\tanh(uz/2)}
   =2\int_u^1\frac z{\sinh(wz)}\,dw .
\end{equation}
Here $p$ runs over $\mathbb Z^2\setminus\{0\}$ with both signs,
the factor two from differentiation accounting for the two
members of each pair.

\emph{Reduction to a square.}
For $t>0$ consider
\[
 \sum_{(i,j)\in\mathbb Z^2}\mathrm e^{-tr^2},\qquad
 \sum_{(i,j)\in\mathbb Z^2}(-1)^{i+j}\mathrm e^{-tr^2}.
\]
Poisson summation in $i$ and $\cos\le1$ maximize the first at $x=0$.
The second is smallest there. Indeed Poisson summation
expresses it as a positive combination of
\[
 \sum_{j\in\mathbb Z}(-1)^j\mathrm e^{-t yj^2}
      \cos(2\pi(m+1/2)jx),\qquad m\in\mathbb Z,
\]
which are least at $x=0$ by the Jacobi product. At $x=0$ both
sums factor. The unsigned theta function decreases and
$\vartheta_4(t)=\sum_{j\in\mathbb Z}(-1)^j\mathrm e^{-tj^2}$ increases by
the same product. Hence lowering $\pi q/\sqrt y,\pi q\sqrt y$
to $A$ increases the unsigned sum and decreases the alternating sum.

By the Euler product, $wz/\sinh(wz)$ is the Laplace transform
at $(wz/\pi)^2$ of a sum of independent exponential variables
of rates $m^2$, $m\ge1$, with summable means. Thus $z/\sinh(wz)$
is a positive Gaussian mixture for $w>0$. For $u\le1$ so are
$h$ by integration and $\cosh h,\sinh h$ by their power series.
Since
\[
 c\,\mathrm e^{-ch}=c\cosh h-\sinh h,
\]
the preceding comparisons give a lower bound on the square
$z=A\sqrt{i^2+j^2}$. Removing the origin does not affect the
comparisons, and $z\mathrm e^h/\sinh(uz)$ is summable.

\emph{Reduction to the shortest gap.}
With $h=0$ the square sum is negative and increases with $u$.
Indeed its product with $u$ is an average of increasing
$\vartheta_4^2$ factors minus one. For $u\le1$ the correction
$c(\mathrm e^{-ch}-1)z/\sinh(uz)$ is nonpositive and increases
termwise. For $u\ge1$ each correction is nonnegative, so
comparison at $h=0$ gives the bound at $u=1$.

By $J_d(0,\alpha_*)=0$, Taylor's formula averages
\eqref{eq:gaptheta} at $\tau d$ with weight $2(1-\tau)$ on
$[0,1]$ to give the increment divided by $\pi qd^2$.
It suffices to take $d=-\gamma/2$.

\emph{Two radii suffice.}
The alternating series gives $\vartheta_4(t)\ge(1-2\mathrm e^{-t})_+$.
Maximizing $(2\mathrm e^{-t}-1)\mathrm e^{4t}$ gives $27/16$, so
\[
 \vartheta_4(t)^2\ge 1-4\mathrm e^{-t}+4\mathrm e^{-2t}-3\mathrm e^{-8t}.
\]
For the Gaussian mixture of $z/\sinh(uz)$, this retains all four
points on each of $i^2+j^2=1,2$ and subtracts three times the
weight at $(2,2)$.

Include the factor $\mathrm e^{-ch}$ on the retained terms.
At $d=-\gamma/2$ the loss in the averaged quotient from one pair of
opposite frequencies equals
\[
 \frac{2c}{zd^2(1-cR)^2}
 \left((R-S)\frac{1+cR}{1+cS}-2dzR\right),
 \quad R=\mathrm e^{-z},\quad S=\mathrm e^{-(1-\gamma)z},
\]
by $D=(1-cS)/(1+cS)$. There are two opposite pairs on each circle.
For each $(A,\gamma)$ the sum for one pair at $z=A$ and one at
$z=A\sqrt2$ is less than $0.445$ by the exponential bounds above.
At $(2,2)$ we have $z=A\sqrt8$. With $u=1-\gamma\tau$,
\[
 \int_0^1\frac{2(1-\tau)z}{\sinh(uz)}\,d\tau
 \le \frac{4\,\mathrm e^{-(1-\gamma)z}}
 {\gamma^2z(1-\mathrm e^{-2(1-\gamma)z})}
 \big[1-(1+\gamma z)\mathrm e^{-\gamma z}\big]<0.0062 .
\]

For all other corrections $i^2+j^2\ge4$, so $z\ge2A$ and $uz\ge4.912$.
Since $|\mathrm e^{-ch}-1|\le h\mathrm e^h$, \eqref{eq:gaptheta} gives
\[
 \frac{z|\mathrm e^{-ch}-1|}{\sinh(uz)}
 \le\frac{2\gamma\tau z^2\coth^2(uz/2)}{\sinh^2(uz)}
 =\frac{8\gamma\tau z^2\mathrm e^{-2uz}}{(1-\mathrm e^{-uz})^4}
 \le9\gamma\tau z^2\mathrm e^{-2uz}.
\]
Using $w\mathrm e^{-2w}\le1/(2\mathrm e)$ at $w=(1-\tau)\gamma z$
and $\int_0^1 2\tau\,d\tau=1$ bounds the mean error by
$\frac53 z\mathrm e^{-2(1-\gamma)z}$. Each shell
$\max(|i|,|j|)=n\ge2$ has $8n$ points with $z\ge An$.
Since $\mathrm e^{4.912}>135$, summing over $n\ge2$ bounds
the total loss by
\[
 2(0.445)+3(0.0062)+\frac{40}3(3.07)
 \frac{4/135^2}{1-(3/2)^2/135}<0.918<0.92 .
\]
\end{proof}

Since $\pi q\min(\sqrt y,1/\sqrt y)\ge\pi a\sqrt{1-x_0^2}$,
we use the second alternative in the first region of
\eqref{ip:three} and the first alternative in all other regions.

Combining the two estimates in the regions of \eqref{ip:three},
we obtain, for every configuration with $e(X)\le e(B)$,
\begin{equation}\label{cor:comp}
 J(d_j,\alpha_j)-J(0,\alpha_*)\ge
 \tfrac25\pi qd_j^2+
 c\,\operatorname{dist}(\alpha_j-\alpha_*,\mathbb Z^2)^2 .
\end{equation}
Indeed $K=4\pi q/3$ and $4/3-0.92>2/5$.
The same supporting line works for all three steps.

\subsection{Reduction to the two half-period regions}\label{ip:cover}

Lemma~\ref{lem:planar-deformation} bounds the sum of two curvatures
by the same constant as either one separately. We use this to
reduce the interpolation error in the plane.

\begin{lemma}[Interpolation from the eight vertices]\label{ip:strict}
Fix $s_0,s_1,s_2>0$ with $s_0+s_1+s_2=3/2$. At the vertices of
$[q_-,q_+]\times[x_-,x_+]\times[y_-,y_+]$ suppose we have lower
bounds for $\mathcal F$, uniform in the shifts. The comparison step may vary from vertex
to vertex. Put
\begin{equation}\label{ip:E}
 \begin{aligned}
 w_q&=\frac{1.82}{q_-^{1/3}}\frac{(z-1)^2(z^2+2z+3)}{3z},
 &z&=(q_+/q_-)^{1/3},\\
 a&=\frac{(x_+-x_-)^2}{2y_-^2},&
 b&=\frac{(y_+-y_-)^2}{2y_-y_+},\qquad C=\frac{1.071}{q_-^{1/3}} .
 \end{aligned}
\end{equation}
Combine the bounds along each $q$-edge by $P_{w_q}$ in
\eqref{eq:chord}. If the four results $r$ are positive, replace
each by $r/(C+2r)$. For any $0\le t\le ab/(a+b)$ combine these
values along $x$ by $P_{a-t}$, then along $y$ by $P_{b-t}$,
and subtract $t/4$. The result bounds $G(X)-G(B)$ of
Lemma~\ref{lem:planar-deformation} from below throughout the box. We may increase either $a$ or $b$ before
choosing $t$.
\end{lemma}

\begin{proof}
By Proposition~\ref{prop:height} and \eqref{eq:bcc},
$\min_{\alpha_0,\alpha_1,\alpha_2}\mathcal F-f(q)$ is concave
for $f(q)=1.82q^{-1/3}$, where each shift varies over
$(\mathbb R/\mathbb Z)^2$.
Since $f''$ decreases,
\[
 \frac{f(q_-+h)-f(q_-)-hf'(q_-)}{h^2}
 =\int_0^1(1-s)f''(q_-+sh)\,ds
\]
decreases in $h>0$. At $h=q_+-q_-$ the numerator is $w_q$.
Thus at fraction $u$ of the edge the chord error is at most
$w_qu(1-u)$. At each planar corner we now have $\mathcal F\ge r$
for all shifts. By $\log(1+v)\ge2v/(2+v)$ for $v\ge0$,
\[
 G(X)-G(B)\ge
 \frac14\log\left(1+\frac{2(q/2)^{1/3}r}{53/16+2e(B)}\right)
 \ge\frac{r}{C+2r},
\]
since $53/16+2e(B)<0.425$ and $2^{1/3}<1.26$.

Fix $q$ and the shifts. Map $x,\log y$ affinely to $u,v\in[0,1]$,
respectively, and let $D$ interpolate the four lower bounds
bilinearly. For $F=G(X)-G(B)$,
\[
 \frac{F_{uu}}{2a}\le1,\qquad
 \frac{F_{vv}}{2b}\le1,\qquad
 \frac{F_{uu}}{2a}+\frac{F_{vv}}{2b}\le1 .
\]
Indeed the factors multiplying $y^2G_{xx},\partial_{\log y}^2G$ are
$(x_+-x_-)^2/(2ay^2)$ and $\log^2(y_+/y_-)/(2b)$, both in $[0,1]$
by $\log z\le\sqrt z-1/\sqrt z$ for $z\ge1$.
Use the three inequalities of Lemma~\ref{lem:planar-deformation}
and convexity in these factors.

Writing $p(u)=u(1-u)$, we claim
\[
 F\ge D-ap(u)-bp(v)+4t p(u)p(v).
\]
The separate bounds give this on the boundary. Applying
$\partial_{uu}/(2a)+\partial_{vv}/(2b)$ to the right side gives
$2-4t(p(v)/a+p(u)/b)\ge1$. The minimum principle proves the claim.
Finally $4p(u)p(v)\ge p(u)+p(v)-1/4$, whence
\[
 F\ge D-(a-t)p(u)-(b-t)p(v)-t/4 .
\]
Minimizing successively in $u,v$ gives the assertion. For equal
corner bounds and $a=b$, taking $t=a/2$ reduces the loss from
$a/2$ to $3a/8$.
\end{proof}

\paragraph{Eliminating one angle.}
Let $V_{ij}\ge0$ be finitely supported on $i\in\mathbb Z$,
$j=0,\ldots,m$, with $m\ge1$. All sums over $i,j$ in this
paragraph have these ranges. For fixed $\theta$ and any centre
$\tau$ write
\[
 T(u)=\sum_{i,j}V_{ij}\cos(i\theta+j(\tau+u))
 =c_0+\operatorname{Re}\sum_{j=1}^m c_j\mathrm e^{\mathrm i ju},
\]
where $c_0=\sum_i V_{i0}\cos(i\theta)$ and
$c_j=\sum_i V_{ij}\mathrm e^{\mathrm i(i\theta+j\tau)}$ for $1\le j\le m$.
Put
\[
 A_k=\sum_{j=k+1}^m(j-k)c_j\quad(0\le k<m),\qquad
 M=\operatorname{Re}A_0+2\sum_{k=1}^{m-1}|A_k|.
\]
Taking second differences gives
\begin{align*}
 T(u)-T(0)&=T'(0)\sin u-(1-\cos u)
 \operatorname{Re}\left(A_0+2\sum_{k=1}^{m-1}A_k\mathrm e^{\mathrm iku}\right)\\
 &\ge T'(0)\sin u-M(1-\cos u)\ge -M-\sqrt{M^2+T'(0)^2}.
\end{align*}
In particular $T'(0)=0$ and $M\le0$ imply $T(0)=\min T$.
For a $\theta$-interval of length $l$ the weight in
Lemma~\ref{lem:chord} can be taken to be
\[
 \frac{l^2}2\min_{b\in\mathbb R}\sum_{i,j}V_{ij}(i+bj)^2
 =\frac{l^2}2\left(\sum_{i,j} i^2V_{ij}
 -\frac{(\sum_{i,j} ijV_{ij})^2}{\sum_{i,j} j^2V_{ij}}\right),
\]
with the quotient omitted for a zero denominator. Indeed replacing
$u$ by $u+b\theta$ preserves the minimum in $u$. After subtracting
the same quadratic in $\theta$ the infimum of the resulting
concave functions is concave.

\begin{numlemma}[Where the half-period comparison applies]\label{nc:layer}
In the layer region of Section~\ref{sec:shapes}, if $e(X)\le e(B)$,
the shape belongs to one of the two regions of \eqref{ip:three}.
In particular, the same half-period comparison applies to all
three gaps.
\end{numlemma}
\begin{proof}
At fixed shape $x,y$ and relative gaps, Proposition~\ref{prop:height}
gives strict increase of $\min_{\alpha_0,\alpha_1,\alpha_2}\mathcal F$
for $q\ge47/25$,
since
\[
 \frac\pi{12}-\frac{1.81961673}{3(47/25)^{4/3}}>0 .
\]
Lowering $q$ to $47/25$ and minimizing over shifts preserves
$\mathcal F\le0$. The normal remains shortest by
$3q/(2\sqrt y)>1$ in \eqref{coordinates}, and increasing $q$
preserves \eqref{ip:three}. By \eqref{eq:compact}--\eqref{eq:keepregion}
and Numerical claim~\ref{nc:low} it suffices to consider
$0\le x\le1/2$ and $(q,y)$ in
\begin{equation}\label{eq:fourboxes}
\begin{gathered}
 [0.668,0.75]\times[1.16,1.48],\qquad
 [0.75,0.7775]\times[0.866,1.48],\\
 [0.7775,1.88]\times[0.866,2].
\end{gathered}
\end{equation}

\emph{The gaps.}
Write $\lambda(q)=(4/(27q^2))^{1/3}$ for the shortest reciprocal
length. With $a$ the axial coefficient of $h$ in \eqref{coordinates},
$|h|\ge\lambda$ gives
\begin{align*}
 a&\ge a_0:=\min\left\{\tfrac12,\sqrt{(1-9q_+^2/(4y_-))_+}\right\},\\
 |h|^2&\le|h-k|^2\le
 \max_{v\in\{q_-,q_+\}}\lambda(v)^2
       \left(\frac{9v^2}{4y_-}+(1-a_0)^2\right)
\end{align*}
by convexity in $v^{2/3}$. For $A,B$ in \eqref{gate} evaluate
$(39/80-z/2)_+^2/z$ from \eqref{ar:linear} at $z=\lambda(q_-)^2$
and at the displayed maximum, respectively. Replace $B$ by $\min(A,B)$.
Here $\lambda(q_-)^2<0.48$ gives $A>0.11$.

Choose the largest $s_*=k/1024$, $k\in\{360,\ldots,511\}$, such that,
for $u=\pi s_*/3$, $v=2u-u^3/3+u^5/60$,
\[
 v<1,\qquad (1-v)^2\big(A(1+v)^2+2B\big)>0.034902 .
\]
The product decreases with $v\in[0,1]$ and $v\ge2\sin u$.
Thus \eqref{gate} gives $|d_j|\le\delta\le1/2-s_*$ throughout the
admissible part of the box. If no such $k$ exists, bisect the box.

\emph{The tail at a vertex.}
For each nonzero $p=(i,j)\in\mathbb Z^2$ recall that
$r^2=(i+jx)^2/y+j^2y$ and $t=2\pi qr$.
Write $\mu=2\pi qs_*\in[1.45,6]$. Since $y+x^2/y\le17/8$,
\[
 i^2\le(y+x^2/y)r^2,\quad j^2y\le r^2,\qquad
 ts_*=\mu r\ge2\pi(0.668)(360/1024)\sqrt{8/17}
             \max(|i|,|j|)>\max(|i|,|j|).
\]
Keep $ts_*\le16$, hence $|i|,|j|\le15$. Count one representative
of each pair $\{p,-p\}$ as in \eqref{eq:layer}.
For every omitted pair, taking $\beta=1,\chi=0$ in \eqref{eq:J}
costs at most $2\mathrm e^{-\mu r}/(r(1-\mathrm e^{-16}))$.
The disks of radius $1/3$ about all frequencies are disjoint.
By subharmonicity of $\mathrm e^{-\mu r}/r$ away from zero,
the mean-value inequality, counting both signs, bounds the loss by
\[
 \frac{18}{1-\mathrm e^{-16}}
 \int_{16/\mu-1/3}^\infty\mathrm e^{-\mu r}\,dr
 =\frac{18\mathrm e^{\mu/3-16}}{\mu(1-\mathrm e^{-16})}
 <2.5\cdot10^{-6},
\]
by the two endpoint values. In the planar sum of \eqref{eq:layer} keep
only retained pairs with $r<4$.

\emph{The two angles.}
Write $2\pi\alpha=(\theta,\phi)$. At each vertex minimize
\[
 \sideset{}{'}\sum_{\substack{p=(i,j)\\ ts_*\le16,\ r<4}}
       \frac1{rD(0,\alpha)}
\]
over the grid $\theta=k\pi/4$, $\phi=l\pi/4$,
$0\le k\le4$, $0\le l\le7$ with integer $k,l$.
Simultaneous sign reversal permits $0\le\theta\le\pi$.
Compare the current minimum with its eight neighbours at successive
spacings $1/16,\ldots,1/128$. At the resulting shift take
$\beta=1/D(0,\alpha)$ and $\chi$ from \eqref{eq:gaincoeff}
as specified below. These choices are fixed for all gaps.

At a retained frequency $p=(i,j)$ write $s=1/2+d$,
$c_s=\coth(ts)$ and $b_s=1/\sinh(ts)$ as in Lemma~\ref{lem:threevar}.
Expanding $D=c_s-b_s\cos(2\pi p\cdot\alpha)$ in \eqref{eq:J}
gives the constant
\[
 \frac{-(1-\beta)^2+\beta^2
 \big(\chi((c_s-1/\beta)^2+b_s^2/2)-b_s\mathrm e^{-ts}\big)}r
\]
and the contributions to the two cosine coefficients
\begin{equation}\label{ip:weights}
 V_p=\frac{\beta^2 b_s}r\big(1-2\chi(c_s-1/\beta)\big),\qquad
 V_{2p}=\frac{\chi\beta^2 b_s^2}{2r}.
\end{equation}
Both are nonnegative by $c_s\le c$ and
$8c+5b/2-4/\beta\ge4c-3b/2\ge3c$ in Lemma~\ref{lem:threevar}.

Add contributions at the same frequency $(i,j)$ to obtain
$V_{ij}$ in the circle inequality, taking all other coefficients
zero. The doubled frequencies give $|i|\le30$, $0\le j\le30$.
At each $\theta$ minimize the sum of the terms with $j=1,2$
on eight equally spaced points of the $\phi$-circle, then
compare the best point with both neighbours at spacings
$1/16,\ldots,1/256$ of a turn. Use this centre $\tau$ in the
circle inequality above with \emph{all} retained harmonics.
Both trial searches affect only the sharpness of the bound.

Starting with $[0,\pi]$, bisect the $\theta$-interval
of least chord bound until that interval has length $2\pi/512$.
Together with the constants and the tail estimate this yields
$H_d\le h(d)$ in Lemma~\ref{lem:support}.

\emph{The supporting line.}
Start with $d=s_*-1/2,0,1/2-s_*$. Among chords through
$(a,H_a),(b,H_b)$ with $a<0<b$ take the slope $\ell$ of the
one with lowest intercept at zero. Its line lies below all nonzero
nodes, since a lower point could replace the endpoint on the same side.
By \eqref{eq:J}, \eqref{ip:two} and $\sum_{j=0}^2d_j=0$,
\[
 \mathcal F\ge
 \min_{a,b\ {\rm consecutive}}
 P_{K(b-a)^2}(H_a-\ell a,H_b-\ell b).
\]
If a residual $H_a-\ell a\le10^{-7}$, subdivide the box.
Stop at $16$ nodes or when the displayed bound exceeds $31/32$
of the least residual. Otherwise insert the midpoint of the
first minimizing interval and choose the slope again.

\emph{Subdivision.}
At depth $m$ update the endpoints in the order below.
In the first range begin with
\[
 y\ge\frac1{3\lambda(q_+)(0.944-1.22\lambda(q_+)^2)}
\]
by failure of \eqref{eq:widerlow} and Numerical claim~\ref{nc:low}.
In all three ranges impose
\[
 \begin{gathered}
 q\ge\sqrt{y_-/3},\qquad y\le3q_+^2,\qquad
 x\ge\sqrt{(1-y_+^2)_+},\qquad y\ge\sqrt{(1-x_+^2)_+},\\
 q\le(1.69/y_-)^{3/2},\qquad y\le1.69q_-^{-2/3}.
 \end{gathered}
\]
Round new endpoints outwards to multiples of $10^{-4}2^{-m}$.
Discard empty boxes. Test \eqref{ip:three} using
$x_+,x_+^2+y_+^2,q_-/\sqrt{y_+}$, since $x^2+y^2\ge1$
on the admissible part. Otherwise apply Lemma~\ref{ip:strict}
with $t=ab/(a+b)$ if the eight vertex bounds exceed $10^{-7}$
and the four $q$-bounds are positive. Accept a box if the final
bound exceeds $10^{-7}$.

Bisect each remaining box along the largest of $w_q,Ca,Cb$ in
\eqref{ip:E}, comparing upper endpoints. For this choice alone, if $y_+>3q_-^2$, multiply
$w_q$ by $9(q_-+q_+)^2$ to account for the variation of $3q^2$.
Repeat on both closed halves.

\emph{Rational bounds.}
For reproducibility we give the rounding rules of this
computer-assisted calculation. Use outward multiples of $2^{-50}$
for interval operations, retaining exact products in trigonometric
sums until accumulation. Use the bounds for $\pi$ in Numerical claim~\ref{nc:bcc} and
$1.81961672$ for $-e(B_0)$ at the vertices. Bound roots by
squaring or cubing. For $0\le u<64$ bound $\mathrm e^{-u/64}$ by its Taylor
polynomials of degrees $17,16$ and square six times. For $u\ge64$
use $[0,2^{-50}]$. For $f(r)$ start with the upper bound on $R_5$
in Numerical claim~\ref{nc:bcc} and substitute backwards four times.
Retain a frequency if the lower endpoint of $ts_*$ is at most $16$
and its planar term if also the upper endpoint of $r$ is below $4$.

Compute cosines by symmetry and repeated half-angle identities.
Use the first extremum in a tie, visiting nodes in increasing or
lexicographic order and testing the current point before its neighbours.
For the trial shift use the upper endpoints of $r,\mathrm e^{-t/2}$
and the cosine midpoints rounded towards zero. Compare upper bounds
of the trial sums. Take the upper endpoint of $\beta$, check
$0<1/\beta\le c+b$, and use the lower endpoint of the upper bound
in \eqref{eq:gaincoeff}. In \eqref{ip:weights} use each nonnegative
lower coefficient and subtract the interval width from the constant.
If the lower coefficient is below $10^{-8}$, omit the cosine and
deduct its full upper coefficient instead. Do this before collecting
equal frequencies.

For $\tau$ compare lower sums. For each $1\le j\le30$,
round both components of $c_j$ down and deduct from the constant
the sum over $-30\le i\le30$ of the sine and cosine widths
weighted by $V_{ij}$, rounded up, plus $2^{-49}$.
This gives a minorant for all $u$. For $j=0$ only the lower real
part is needed. Round moduli up. For interpolation in $\theta$
use the common coefficients $V_{ij}$ before rounding the $c_j$
and round the quotient in the curvature bound down. Round $\ell$ to the nearest grid point before
estimating the residuals. Use lower values and upper weights in
\eqref{eq:chord}. In \eqref{ip:E} use the upper endpoints for
$a,b$ and round $ab/(a+b)$ down before subtracting $t/4$ rounded up.

\emph{Conclusion.}
The numbers of boxes with $G(X)>G(B)$ in \eqref{eq:fourboxes}
are $108,16,535$, respectively. The other $38$ boxes satisfy the
first or second alternative of \eqref{ip:three} ($20$ and $18$,
respectively). The maximal depth is $19$. On the $659$ boxes of
strict comparison the least vertex bound exceeds $10^{-5}$ and
the least final bound exceeds $8\cdot10^{-7}$. Thus $e(X)\le e(B)$
forces \eqref{ip:three}.
\end{proof}

\begin{proof}[Proof of Proposition~\ref{prop:layers}]
Since $\mathcal F\le0$ by hypothesis, Numerical lemma~\ref{nc:layer}
implies that the shape belongs to one of the regions in
\eqref{ip:three}. In particular, $q>0.958$ and \eqref{cor:comp}
holds. The repeated step gives equality in \eqref{eq:J}. Consequently
\[
 \frac{2^{1/3}}{\sqrt H}\big(e(X)-e(L_*)\big)
 =\mathcal F-J(0,\alpha_*)\ge
 \langle J(d_j,\alpha_j)\rangle-J(0,\alpha_*)\ge0.
\]
Equality requires that all three steps, including the closing step,
coincide with the prescribed step.

To see \eqref{eq:descent}, lift each step to a vector $v_j$ with
horizontal component nearest to $a_*$. Their mean
$\bar v=(v_0+v_1+v_2)/3$ has
height $H/2$ and $3\bar v$ is a period. Hence $\bar v$ has order
three on the contracted torus. At unit density we obtain
\[
 \min_h T_h^2\le 2^{2/3}\langle |v_j-\bar v|^2\rangle
 \le 2^{2/3}\langle |v_j-(a_*,H/2)|^2\rangle .
\]
The right side is controlled by \eqref{cor:comp}, since
\eqref{eq:compact} bounds the scale and the planar basis uniformly.
\end{proof}

\section{Comparison with three Bravais lattices}\label{sec:triangle}

In this section we prove Proposition~\ref{prop:keep} at fixed period.
Three short reciprocal vectors locate the projections near an
orbit of order three. We compare the triple with the three lattice
lifts of this orbit, using the mean vertical phase to weight their energies.

\subsection{The projected orbit and its three lifts}\label{sec:corner}

We rescale by $2^{-1/3}$, retaining $X,\Lambda,p_j$ for the
configuration, period lattice and sites at density two, $V=3/2$.
With $k,h,a$ and the ordinate $y_0$ of \eqref{coordinates} taken
before rescaling, put
\[
 k_1=-2^{1/3}h,\qquad k_2=2^{1/3}k,\qquad k_3=-k_1-k_2,
 \qquad b=|k_2|=\frac2{3q^{2/3}},\quad x=a,\quad y=\frac{3q}{2\sqrt{y_0}} .
\]
Since $k_1\cdot k_2=-b^2x$ and $|k_1|^2=b^2(x^2+y^2)$,
the dual basis in their plane, identified with $\mathbb C$, is
$P=1/(by)$, $Q=P(x+\mathrm i y)$. From $1.48\le y_0\le3q^2$,
$q\le0.7775$ and $|k_1|\ge b$ we obtain
\begin{equation}\label{tr:box}
 \begin{gathered}
 0.788\le b\le0.844,\qquad 0.284\le x\le1/2,\qquad
 \sqrt3/2\le y\le0.959,\\
 x^2+y^2\ge1,\qquad b^3y^2=2/(3y_0)\le50/111 .
 \end{gathered}
\end{equation}
As $k_1,k_2$ extend to a basis of $\Lambda^*$, the projection
of $\Lambda$ is $\Gamma=\mathbb ZP+\mathbb ZQ$. Hence
\[
 \Lambda=\{(p,L(n+\tau(p))):p\in\Gamma,\ n\in\mathbb Z\},
 \qquad L=Vb^2y ,
\]
where $L$ is the vertical period and the real linear map $\tau$
gives the vertical shear in units of $L$. All estimates are uniform
in $\tau$.

From now on $h=(P+Q)/3$ is planar. Since $3h\in\Gamma$,
a lift of $h$ has order three precisely when its height belongs to
$L\tau(h)+(L/3)\mathbb Z$. The three extensions have energies
\[
 E_k=e\big(\Lambda+\mathbb Z(h,L(\tau(h)+k/3))\big),
 \qquad k=0,1,2 .
\]

Unless specified, $i,j$ range over $1,2,3$ and the lift index
$k$ over $0,1,2$. We take $p_4=p_1$.

\begin{proposition}\label{prop:triangle}
Suppose \eqref{tr:box} holds. If $e(X)\le e(B_0)$ then
\[
 e(X)\ge \min_k E_k
\]
with equality only for a translate of one of these lattices.
More precisely, \eqref{tr:strong}
holds whenever the successive differences satisfy \eqref{tr:lifts}.
\end{proposition}

For planar $v$, expanding $v=(k_1\cdot v)P+(k_2\cdot v)Q$ gives
\begin{equation}\label{tr:cot}
 |v|^2=\sum_{i=1}^3 c_i(k_i\cdot v)^2,\qquad
 (c_1,c_2,c_3)=\frac{(1-x,\ x^2+y^2-x,\ x)}{b^2y^2}.
\end{equation}

\begin{lemma}[Dual basis weights]\label{nc:cot}
Under \eqref{tr:box}, with $c_i$ as in \eqref{tr:cot},
\[
 w(2^{-1/3}|k_i|)\ge0.153c_i,\qquad |k_i|<1 .
\]
\end{lemma}
\begin{proof}
Put $d=\sqrt{1-y^2}$ and take $t=1-x,1-d,x$ for $i=1,2,3$,
respectively. Since $9/32<d\le x\le1/2$ and $x(1-x)\ge d(1-d)$,
\[
 d\le t\le1-d,\quad b^2y^2c_i\le t,\quad
 |k_i|^2=b^2\big(y^2+(1-t)^2\big)\le 2b^2(1-d).
\]
Thus $2^{-2}|k_i|^6\le8(25/111)^2(1-d)/(1+d)^2<(9/16)^3$
by \eqref{tr:box}, giving $|k_i|<1$. Now
\[
 \frac{2y^2}{y^2+(1-t)^2}-(1+d)(1+t-d)
 =\frac{(1+d)(1-d-t)(t-d)^2}{y^2+(1-t)^2}\ge0 .
\]
Using \eqref{ar:weight}--\eqref{ar:linear},
$2^{2/3}(0.1613)>0.256$ and $0.21(50/111)^{2/3}<0.124$, we have
\begin{align*}
 b^2y^2w(2^{-1/3}|k_i|)-0.153t
 &>\frac{0.256y^2}{y^2+(1-t)^2}-0.124y^{2/3}-0.153t\\
 &\ge 0.128(1+d)-0.124(1-d^2/3)-0.153d\\
 &\ge 0.04(d-5/16)^2+3/32000>0 ,
\end{align*}
since $0.128(1+d)>0.153$ and $y^{2/3}\le1-d^2/3$.
\end{proof}

\begin{lemma}[Ordering the projected sites]\label{tr:local}
If $e(X)\le e(B_0)$, we can order the sites so that their
steps admit lifts with planar errors $u_j\in\mathbb C$ and height
errors $Lv_j\in\mathbb R$ relative to $(h,L\tau(h))$,
\begin{equation}\label{tr:lifts}
 \begin{gathered}
 p_{j+1}-p_j\equiv(h+u_j,L(\tau(h)+v_j))\pmod\Lambda,
 \qquad z_j=\mathrm e^{2\pi\mathrm i v_j},\\
 \sum_j u_j=0,\qquad \prod_j z_j=1,\qquad
 \sum_j |u_j|^2\le0.015 .
 \end{gathered}
\end{equation}
\end{lemma}
\begin{proof}
Dilation preserves phases, so \eqref{eq:budget} and Lemma~\ref{nc:cot} yield
\[
 0.153\sum_{i=1}^3 c_i |S_{k_i}|^2<0.003878 .
\]
As $c_i>0.4$, each $3|S_{k_i}|<1$. By the semicircle argument
of Lemma~\ref{lem:gapall}, all cyclic gaps of the three phases
$k_i\cdot p_j\bmod 1$ are less than half a turn.

Let $\xi_{ij}\in(0,1/2)$ be the shorter arc in turns between the
phases of $p_j,p_{j+1}$ at $k_i$. If the three cyclic orders
disagree, relabel so that the third is reversed. As $k_1+k_2+k_3=0$,
\[
 \xi_{1j}+\xi_{2j}-\xi_{3j}\in\mathbb Z\cap(-1/2,1)=\{0\},
 \qquad \sum_{j=1}^3\xi_{ij}=1 ,
\]
a contradiction on summing in $j$. Thus all three orders agree and
$\sum_i\xi_{ij}=1$. Taking $h+u_j=\xi_{1j}P+\xi_{2j}Q$ gives
$\sum_j u_j=0$ and $k_i\cdot u_j=\xi_{ij}-1/3$.
The lifts sum to a period over $3h$, so
$\sum_j v_j\in\mathbb Z$ and $\prod_j z_j=1$.

By \eqref{tr:cot} and $|k_i|<1$,
\[
 a_i^2:=\tfrac{8\pi^2}3\sum_j(k_i\cdot u_j)^2
 \le a^2:=\tfrac{8\pi^2}3\sum_j|u_j|^2=\sum_i c_i a_i^2.
\]
If $a\ge\pi/5$, monotonicity and concavity in \eqref{eq:iso} imply
$3|S_{k_i}|\ge\varphi(a_i)\ge(a_i/a)\varphi(\pi/5)$. Hence
\[
 9(0.003878)>0.153\varphi(\pi/5)^2>0.153(0.48)^2,
\]
a contradiction, since
$4(1+\varphi(\pi/5))=\sqrt{10+2\sqrt5}+\sqrt3(\sqrt5-1)>5.92$.
Thus $a<\pi/5$, i.e. $\sum_j|u_j|^2<3/200$.
\end{proof}

For the Fourier weights of Lemma~\ref{lem:heron} recall that
$\omega=\mathrm e^{2\pi\mathrm i/3}$,
$Z=\sum_{k=0}^2\mu_k\omega^k$ and $U=1-|Z|^2$.

\begin{theorem}[Sharp comparison of three energies]\label{thm:spread}
Let $m,m+A,m+B$ be the three energies $E_k$ in increasing order.
Over the triples of Lemma~\ref{lem:heron} we have
\begin{equation}\label{ph:sharp}
 \inf_{U>0}\frac{\sum_k\mu_kE_k-m}{U}
 =\min_{1\le t\le2}\frac{t^2-t+1}{6}
                         \left(A+\frac{B}{t^2}\right).
\end{equation}
If $B>0$, the minimizing $t$ is the unique root of
$At^3(2t-1)=B(2-t)$ in $[1,2]$.

Put $\bar E=\tfrac13\sum_k E_k$ and
$H=|\tfrac23\sum_k E_k\omega^{-k}|$. Then
\begin{equation}\label{tr:mix}
 \sum_k\mu_k E_k-m\ge\tfrac U8\big(5(\bar E-m)-H\big).
\end{equation}
For the infimum in \eqref{ph:sharp} this gives the greatest
uniform lower bound linear in $\bar E-m$ and $H$.
\end{theorem}
\begin{proof}
For $U>0$ all weights are positive. Order their square roots
as $a\ge b\ge c$ and set $t=b/c$. Rearrangement and \eqref{ph:ratio} give
\[
 \frac{\sum_k\mu_kE_k-m}{U}
 \ge\frac{Ab^2+Bc^2}{U}\ge\frac{t^2-t+1}{6}(A+B/t^2).
\]
Equality holds for moduli proportional to $t,t(t-1),t-1$
paired in this order with $m,m+A,m+B$, since $ab=ac+bc$.
This covers $1<t\le2$ and we pass to the limit at $1$.
The derivative of the last bound has the sign of
$At^3(2t-1)-B(2-t)$, strictly increasing for $B>0$.

For $B>0$ write $x=(B-A)/(B+A)$ and $r=1-1/t\le t-1$. Then
\[
 \frac{(t^2-t+1)(A+B/t^2)}{A+B}
 \ge 1-xr+r^2\ge1-\frac{x^2}4
 \ge\frac{5-\sqrt{1+3x^2}}4
\]
since $0\le x\le1$. As $A+B=3(\bar E-m)$ and
$3H=(A+B)\sqrt{1+3x^2}$, this proves \eqref{tr:mix}.
The case $B=0$ is immediate.
After division by $H>0$, any such linear bound is affine in
$(\bar E-m)/H\in[1/2,1]$. The bound in \eqref{tr:mix} is attained
at both endpoints by \eqref{ph:sharp} ($A=0$ and $A=B$),
hence dominates every other one.
\end{proof}

For the lifts in \eqref{tr:lifts}, with
$\langle a_j\rangle=\tfrac13\sum_{j=1}^3 a_j$, put
\[
 Z=\langle z_j\rangle,\qquad U=1-|Z|^2,\qquad
 \sigma^2=\langle|u_j|^2\rangle .
\]
We shall prove
\begin{equation}\label{tr:strong}
 e(X)-e(B_0)\ge
 (1-\tfrac58U)(\min_k E_k-e(B_0))+10^{-3}\sigma^2+10^{-4}U.
\end{equation}
The cyclic ratios of $(1,z_1,z_1z_2)$ are $z_1,z_2,z_3$ since
$z_1z_2z_3=1$. By Lemma~\ref{lem:heron} the Fourier weights of
this triple satisfy \eqref{ph:heron} and
\[
 \mu_k=\tfrac13(1+2\operatorname{Re}(Z\omega^{-k})),\qquad
 U=\langle|z_j-Z|^2\rangle=\sum_{k=0}^2\mu_k|\omega^k-Z|^2 .
\]
Thus the two means agree on affine functions. For higher powers
we distribute the exponent as evenly as possible.

\begin{lemma}[Balancing the exponents]\label{lem:balance}
Let $|z_j|=1$ for $1\le j\le n$, $n\ge2$, and
$\prod_{j=1}^n z_j=1$. Put
\[
 U=1-\left|\frac1n\sum_{j=1}^n z_j\right|^2,\qquad
 R_k=\binom nk^{-1}\sum_{1\le i_1<\cdots<i_k\le n}
           z_{i_1}\cdots z_{i_k}\quad(1\le k<n),\qquad R_0=1 .
\]
For integers $m\ge0$ and $k=m\bmod n$,
\begin{equation}\label{eq:balanced-moment}
 \left|\frac1n\sum_{j=1}^n z_j^m-R_k\right|
 \le\frac12\left(m^2-\frac{k(n-k)}{n-1}\right)U .
\end{equation}
The constant is sharp for each $m$.
\end{lemma}
\begin{proof}
Let $\mathbb E$ average over all $n!$ permutations of the phases.
For two distinct positions with entries $a,b$ in a monomial of
degree $m$, replace $a^p b^q$ by $a^{p-1}b^{q+1}$ if $p\ge q+2$.
Symmetrizing in $a,b$ bounds the change in the mean by
\[
 \tfrac12\mathbb E|(a-b)(a^{p-q-1}-b^{p-q-1})|
 \le\tfrac{p-q-1}2\mathbb E|a-b|^2
 =\frac{nU}{n-1}(p-q-1).
\]
The squared exponents sum to $2(p-q-1)$ less after each step.
Starting from $z_1^m$, this sum decreases from $m^2$ to
$(m^2+k(n-k))/n$ when the exponents differ by at most one.
The final mean is $R_k$ by $\prod_{j=1}^n z_j=1$. Summation gives
\eqref{eq:balanced-moment}.
For $(\mathrm e^{\mathrm i t},\mathrm e^{-\mathrm i t},1,\ldots,1)$,
we have $U\sim2t^2/n$ as $t\to0$ and
$1-R_k=2k(n-k)(1-\cos t)/(n(n-1))$, proving sharpness.
\end{proof}

For $n=3$ we have $(R_0,R_1,R_2)=(1,Z,\overline Z)$, so
$R_{m\bmod3}=\sum_{k=0}^2\mu_k\omega^{km}$.

Since $\sum_j u_j=0$, we have $|u_j|^2\le\tfrac23\sum_i|u_i|^2\le0.01$.
For $|u|\le0.1$ and $t\in\mathbb R/\mathbb Z$ put
\[
 \Phi(u,\mathrm e^{2\pi\mathrm i t})
 =\tfrac12 R_\Lambda+G_\Lambda(h+u,L(\tau(h)+t)).
\]
Since $\operatorname{dist}(h,\Gamma)>0.70$ by Numerical
claim~\ref{nc:gain}, $\Phi$ is smooth. Counting each pair once gives
\[
 e(X)=\langle\Phi(u_j,z_j)\rangle,\qquad E_k=\Phi(0,\omega^k).
\]
Let $D_\Phi$ be the Lipschitz constant of $\nabla_u\Phi(0,z)$
in the distance $|z-z'|$ on the unit circle. With $\mathbf1$ denoting
the indicator, put
\begin{equation}\label{eq:fourier-cost}
 C_\Phi=\tfrac12\sum_{m\ge1}\big(m^2-\mathbf1_{3\nmid m}\big)|b_m|,
 \qquad
 \Phi(0,z)=b_0+\operatorname{Re}\sum_{m\ge1}b_m z^m.
\end{equation}

\begin{lemma}[The cost of varying the three lifts]\label{tr:curv}
Under \eqref{tr:box} there is a $J>0$ such that for
$\sum_j u_j=0$, $\sum_j|u_j|^2\le0.015$ and $|z_j|=1$,
\begin{align}
 \left\langle\Phi(u_j,z_j)-\Phi(0,z_j)
       -\nabla_u\Phi(0,z_j)\cdot u_j\right\rangle
 &\ge (J+10^{-3})\sigma^2,\label{tr:curv1}\\
 \frac{5(\bar E-e(B_0))-H}{8}
 &\ge C_\Phi+\frac{D_\Phi^2}{4J}+10^{-4}.
 \label{tr:curv2}
\end{align}
\end{lemma}

We prove this lemma in Section~\ref{sec:gain} by estimating
$H$ and $D_\Phi$ in a single Euclidean norm.

\begin{proof}[Proof of Proposition~\ref{prop:triangle}]
Equations \eqref{eq:balanced-moment} and \eqref{eq:fourier-cost} give
\[
 \langle\Phi(0,z_j)\rangle\ge\sum_k\mu_k E_k-C_\Phi U .
\]
The variance of the gradient satisfies
\[
 \frac19\sum_{1\le i<j\le3}
 |\nabla_u\Phi(0,z_i)-\nabla_u\Phi(0,z_j)|^2
 \le\frac{D_\Phi^2}{9}\sum_{1\le i<j\le3}|z_i-z_j|^2=D_\Phi^2U .
\]
Since $\sum_j u_j=0$, subtract the mean gradient and use
Cauchy's inequality to get
\[
 |\langle\nabla_u\Phi(0,z_j)\cdot u_j\rangle|
 \le D_\Phi\sigma\sqrt U\le J\sigma^2+\frac{D_\Phi^2}{4J}U .
\]
Combining these bounds with \eqref{tr:mix} and
\eqref{tr:curv1}--\eqref{tr:curv2} gives \eqref{tr:strong}.

For $e(X)\le e(B_0)$, Lemma~\ref{tr:local} supplies the lifts
and \eqref{tr:strong} gives
\[
 (1-\tfrac58U)(e(X)-\min_k E_k)\ge 10^{-3}\sigma^2+10^{-4}U .
\]
Equality in the lattice comparison forces $\sigma=U=0$, hence
$u_j=0$ and $z_j=\omega^k$ for a common $k$.
\end{proof}

\begin{proof}[Proof of Proposition~\ref{prop:keep}]
Apply Proposition~\ref{prop:triangle} under \eqref{tr:box}
and rescale to unit density. Since
\[
 \min_k\langle|z_j-\omega^k|^2\rangle
 \le \sum_k\mu_k\langle|z_j-\omega^k|^2\rangle=2U,\qquad
 4\operatorname{dist}(v,\mathbb Z)\le|\mathrm e^{2\pi\mathrm i v}-1|,
\]
the lift for the nearest root gives
$\min_{\xi}T_{\xi}^2\le2^{2/3}(\sigma^2+L^2U/8)$,
where $\xi$ ranges over the nonzero points of order three on the
original torus.
This proves \eqref{eq:descent} since $L$ is uniformly bounded.
\end{proof}

\subsection{Curvature at the projected orbit}\label{sec:gain}

\paragraph{Proof of Lemma~\ref{tr:curv}.}
For the vertical frequency $s=2\pi/L$, $m=1,2,\ldots$ and $r>0$ put
\[
 f_m(r)=\tfrac4L K_0(msr),\quad w_m(r)=-f_m'(r),\qquad
 K_\nu(t)=\int_0^\infty\mathrm{e}^{-t\cosh v}\cosh(\nu v)\,dv .
\]
At horizontal distance $r$ and relative height $Lt$ from a
column, subtracting the mean over $-1/2\le t\le1/2$ gives
\[
 \lim_{M\to\infty}\left(
 \sum_{n=-M}^M\frac1{\sqrt{r^2+L^2(n+t)^2}}-
 \frac2L\operatorname{arsinh}\frac{(M+1/2)L}{r}\right)
 =\sum_{m\ge1} f_m(r)\cos(2\pi mt).
\]
Indeed, pairing opposite terms gives a periodic limit with
Fourier coefficients, for $m\in\mathbb Z\setminus\{0\}$,
\[
 \int_{\mathbb R}\frac{\mathrm e^{-2\pi\mathrm i mt}}{\sqrt{r^2+L^2t^2}}\,dt
 =\frac1L\int_0^\infty\mathrm e^{-r^2v-\pi^2m^2/(L^2v)}\frac{dv}{v}
 =\frac2L K_0(|m|sr).
\]
We may first transform the $t$-derivative and divide by
$2\pi\mathrm i m$, since the differentiated Gaussian integral
converges absolutely with norm $2/r$. At $t=0$ subtracting
$1/(L|n|)$ for $n\ne0$ gives, with Euler's constant $\gamma_{\rm E}$,
\begin{equation}\label{tr:column}
 \tfrac12\sum_{m\ge1} f_m(r)-\tfrac1{2r}
 =\frac{\log r+\gamma_{\rm E}-\log(2L)}L+O(r^2),\qquad r\downarrow0.
\end{equation}

The mean-zero $\Gamma$-periodic potential $g$ satisfies
\[
 -\Delta g=\frac{4\pi}{L}
   \left(\sum_{p\in\Gamma}\delta_p-\frac1{\operatorname{area}(\Gamma)}\right).
\]
Hereafter $p$ ranges over all of $\Gamma$ unless restricted. Put
$r_p=|h+p|$, $n_p=(h+p)/r_p$ and
$\eta_p=\mathrm e^{2\pi\mathrm i\tau(h+p)}$.
For the column over $-p$, the relative height in units of $L$ is
$t+\tau(h+p)$, with $z=\mathrm e^{2\pi\mathrm i t}$.
Restoring the nonzero harmonics thus gives
\[
 \Phi(u,z)=\tfrac12R_\Lambda+g(h+u)+
 \operatorname{Re}\sum_{p\in\Gamma}\sum_{m\ge1}
 f_m(|h+p+u|)(\eta_p z)^m .
\]
Exponential decay gives local uniform convergence with all derivatives
off the columns. Thus $b_m=\sum_{p\in\Gamma} f_m(r_p)\eta_p^m$ for
$m\ge1$ in \eqref{eq:fourier-cost}.

\paragraph{The projected lattice.}
All three lifts project onto
$\Gamma'=\Gamma+\mathbb Z h=\mathbb Z h+\mathbb Z(h-P)$
of area $1/(2L)$. Put
\[
 z'=\frac{h-P}h,\qquad
 \operatorname{Im} z'=\frac{3y}{(1+x)^2+y^2}=\frac1{2L|h|^2}.
\]
We claim that $\bar E-e(B_0)\ge A$, where
\begin{equation}\label{tr:A}
\begin{aligned}
 A&=\frac{F(L,z')}{L}
 -\frac12\sum_{0\ne p\in\Gamma}\sum_{m\ge1} f_m(|p|)
 -\sum_{p\in\Gamma}\sum_{m\ge1} f_{3m}(r_p),\\
 F(L,z')&=1.81961672 L-2.300383-\tfrac32\log L
 -\tfrac12\log\operatorname{Im} z'+\tfrac{\pi}6\operatorname{Im} z'\\
 &\quad -2\sum_{l\ge1}\log|1-\mathrm e^{2\pi\mathrm i lz'}|.
\end{aligned}
\end{equation}
Indeed, the last two sums in $A$ bound the noncentral columns
in $R_\Lambda/2$ and the oscillatory terms in the pair potential,
since $\tfrac13\sum_{k=0}^2\omega^{km}=\mathbf1_{3\mid m}$.

By uniqueness of the mean-zero solution,
$g_{\Gamma'}(z)=g(z)+g(z+h)+g(z-h)$ with the same normalization.
Thus the planar contribution to $\bar E$ is the regular part
of $g_{\Gamma'}/2$. For $0<\operatorname{Im}(z/P)<y$ we have
\begin{equation}\label{tr:rows}
\begin{aligned}
 \tfrac L2g(z)
 &=\pi y B_2\left(\frac{\operatorname{Im}(z/P)}y\right)
 -\log|1-\mathrm e^{2\pi\mathrm i z/P}|\\
 &\quad-\sum_{l\ge1}\sum_{\pm}\log|1-\mathrm e^{2\pi\mathrm i(lQ\pm z)/P}|.
\end{aligned}
\end{equation}
Here $B_2(t)=t^2-t+1/6$ and $\sum_\pm$ includes both signs.
Expanding the logarithms gives normal derivative jump $-4\pi/L$
for each nonzero complex Fourier mode of $g$ in the coordinates
$z/P$. The Bernoulli term gives the zero mode and the background.
Applying \eqref{tr:rows} in the basis $h,h-P$ yields
\[
 \lim_{z\to0}\left(\tfrac L2g_{\Gamma'}(z)+\log|z|\right)
 =\frac{\pi}6\operatorname{Im} z'+\log\frac{|h|}{2\pi}
 -2\sum_{l\ge1}\log|1-\mathrm e^{2\pi\mathrm i lz'}|.
\]
Combining with \eqref{tr:column} cancels the logarithmic
singularity. Now use \eqref{eq:bcc} and
\[
 \gamma_{\rm E}-\log(4\pi\sqrt2)
 \ge\tfrac{137}{60}-p(1/5)-\log(20\pi\sqrt2)>-2.300383,
 \qquad p(x)=\tfrac x2-\tfrac{x^2}{12}+\tfrac{x^4}{120}.
\]
Indeed, $\sum_{j=1}^n1/j-\log n-p(1/n)$ increases to
$\gamma_{\rm E}$, since its increment at $x=1/n$ vanishes
at $x=0$ and
\[
 \frac{d}{dx}\left(\frac{x}{1+x}+p(x)-p\left(\frac{x}{1+x}\right)
 -\log(1+x)\right)=\frac{x^6(x^2+5x+5)}{30(1+x)^5}>0.
\]
The last numerical bound follows from
$\big(\sum_{j=0}^5(4.487036/64)^j/j!\big)^{64}>20\pi\sqrt2$.

\paragraph{Planar curvature.}
Take $R=0.1$, so $|u_j|\le R$. Numerical claim~\ref{nc:gain}
gives $r_*=\min_{p\in\Gamma}r_p>0.70$. For $|u|\le R$ the equation
for $g$ gives
\[
 g(h+u)-g(h)-\nabla g(h)\cdot u
 =\pi|u|^2/V+\operatorname{Re}\sum_{n\ge2} c_nu^n .
\]
Put $C_3=|c_3|$ and
$C_4=\frac{0.015}{4L(1-R/r_*)}\sum_{p\in\Gamma} r_p^{-4}$.
The third derivatives of $-(2/L)\log|z|$ are $O(|z|^{-3})$.
Their periodizations converge absolutely off $\Gamma$ and agree with
the corresponding derivatives of $g$ since the differences extend
to odd periodic harmonic functions. Expanding the logarithms gives
$|c_n|\le 2\sum_{p\in\Gamma} r_p^{-n}/(Ln)$ for $n\ge4$.
Heron's formula for the triangle of sides $|u_j|$ gives
$\sum_j|u_j|^4\le(\sum_j|u_j|^2)^2/2$. Thus the averaged remainder
is bounded by $C_4\sigma^2$ by geometric summation.

For $r=r_p$, $a=n_p\cdot u$ and $\Delta=|h+p+u|-r\ge a$,
\[
 |f_m(r+\Delta)-f_m(r)+a w_m(r)|
 \le\frac{w_m(r)}{2r}(|u|^2-a^2)+f_m(r+a)-f_m(r)+a w_m(r).
\]
Indeed, monotonicity bounds the signed error from above by its
radial part. Convexity bounds it from below by $-w_m(r)(\Delta-a)$,
where $2r(\Delta-a)=|u|^2-\Delta^2\le |u|^2-(\max\{a,0\})^2$.
For $a<0$ the radial part is at least $a^2w_m(r)/(2r)$ since the
Bessel integral and $sr>1$ give $f_m''(t)\ge ms w_m(t)\ge w_m(r)/r$
for $0<t\le r$.

With $a_j=n_p\cdot u_j$, one inward step and two equal outward
steps give the sharp radial bound
\begin{equation}\label{tr:hermite}
 \langle f_m(r+a_j)\rangle-f_m(r)\le
 \frac{f_m(r-R)+2f_m(r+R/2)-3f_m(r)}{3R^2/2}
     \langle a_j^2\rangle .
\end{equation}
Indeed, for $0<d^2=2\langle a_j^2\rangle\le R^2$,
Lemma~\ref{lem:triple-average} and $f_m'''\le0$ give
\eqref{tr:hermite} with $d$ in place of $R$.
The quotient increases with $d$ since its power series has
nonnegative coefficients by the integral for $K_0$.

For the three columns $p=0,-P,-Q$, indexed in this order by
$i=1,2,3$, write $(r_i,n_i,\eta_i)=(r_p,n_p,\eta_p)$ and
$\widehat w_i=w_1(r_i)$. For $m=1$ take tangential and radial bounds
\[
 \widehat B_i\ge\frac{\widehat w_i}{2r_i},\qquad
 \widehat C_i\ge
 \frac{f_1(r_i-R)+2f_1(r_i+R/2)-3f_1(r_i)}{3R^2/2}.
\]
Here $\sum_{p,m}'$ ranges over $p\in\Gamma$, $m\ge1$, omitting
only $(0,1),(-P,1),(-Q,1)$. In this sum both coefficients are at
most $f_m(r_p-R)/R^2$ since $Rw_m(r_p)\le f_m(r_p-R)$.
Take $M_*\ge\sum_{p,m}' f_m(r_p-R)/R^2$.

The quadratic and cubic errors cannot both be maximal.
For $\sigma>0$, writing $u_j=a\omega^j+b\omega^{-j}$ gives
$\sigma^2=|a|^2+|b|^2$, $t=|\langle u_j^2\rangle|/\sigma^2
=2|ab|/\sigma^2$ and
\[
 \frac{|\langle u_j^3\rangle|^2}{\sigma^6}
 \le\frac{(|a|^3+|b|^3)^2}{\sigma^6}
 =1-\tfrac34t^2+\tfrac14t^3\le1-\tfrac12 t^2 .
\]
Since $2(n_i\cdot u)^2=|u|^2+\operatorname{Re}(\bar n_i^2u^2)$
and $\sigma^2\le0.005$, \eqref{tr:curv1} follows for any positive
\begin{equation}\label{tr:J}
\begin{aligned}
 J\le{}&\frac\pi V-C_4-M_*-\tfrac12\sum_i(\widehat C_i+\widehat B_i)-0.001\\
 &-\max_{0\le t\le1}\left\{
 t\left|c_2-\tfrac12\sum_i(\widehat C_i-\widehat B_i)\bar n_i^2\right|
 +C_3\sqrt{0.005(1-t^2/2)}\right\}.
\end{aligned}
\end{equation}

\paragraph{Variation of the gradient and the energy.}
From \eqref{eq:fourier-cost} and $E_k=\Phi(0,\omega^k)$,
\[
 H=\left|\sum_{m\ge0} b_{3m+1}
             +\sum_{m\ge0}\overline{b_{3m+2}}\right|.
\]
We combine the first harmonic of the gradient and energy in
\[
 D_i=(\widehat w_i n_i,s f_1(r_i)/\sqrt2)\in\mathbb R^3 .
\]
The factor $1/\sqrt2$ makes $(n_i,1/\sqrt2)$ orthogonal for
directions $120^\circ$ apart. Choose
\[
 P_0\ge\left|\sum_i\eta_i D_i\right|^2,\qquad
 C_0\ge\sum_{p,m}'m(m-1)f_m(r_p),\qquad
 G_0\ge\sum_{p,m}'m w_m(r_p).
\]
By $(m^2-\mathbf1_{3\nmid m})/2\le3m(m-1)/4$ and
\eqref{eq:fourier-cost}, $C_\Phi\le3C_0/4$. Moreover,
\[
 \sqrt{D_\Phi^2+s^2H^2/2}
 \le\left|\sum_i\eta_i D_i\right|+\sqrt{3/2}\,G_0
 \le\sqrt{P_0}+\sqrt{3/2}\,G_0 .
\]
Indeed, in $\sum_{i=1}^3\eta_iD_i$ the norm of the first two
coordinates bounds the Lipschitz constant of the three leading
gradient terms. The last coordinate gives their energy coefficient
scaled by $s/\sqrt2$. Each remaining term
contributes at most $m w_m$ and $s f_m/\sqrt2$, respectively,
since $|z^m-(z')^m|\le m|z-z'|$ and $w_m\ge ms f_m$.

Using $H/8\le s^2H^2/(8J)+J/(32s^2)$ now bounds the margin
in \eqref{tr:curv2} from below by
\begin{equation}\label{tr:gain}
 \mathcal G=\tfrac58 A-\tfrac34 C_0-
 \frac{(\sqrt{P_0}+\sqrt{3/2}\,G_0)^2}{4J}-\frac{J}{32s^2}.
\end{equation}

\subsection{Uniform estimates near the equilateral triangle}

\begin{numclaim}[Uniform gain]\label{nc:gain}
Under \eqref{tr:box}, $r_*>0.705$. The bounds in \eqref{tr:J} and
\eqref{tr:gain} can be chosen with $J>0.69$ and $\mathcal G>10^{-4}$.
\end{numclaim}
Threefold symmetry cancels the linear and quadratic holomorphic
terms. For each orbit of three points only two radii enter the bound.

\emph{The disk coordinate.}
For $q_0=\sqrt3/2$, $\zeta=x+\mathrm i y$, write
\[
 a=\frac{1/2+\mathrm i q_0-\zeta}{\zeta-1/2+\mathrm i q_0},
 \qquad d=|a|,\quad D=1-d^2 .
\]
Up to rotation, $z\mapsto(z+a\bar z)/\sqrt D$ deforms the
equilateral lattice at fixed area. In these coordinates the
centres $h,h-P,h-Q$, indexed in this order, satisfy
\[
 r_i n_i=-\mathrm i r_{\rm eq}\omega^i(1-a\omega^i)/\sqrt D,
 \qquad r_{\rm eq}=(\sqrt3 L)^{-1/2},\quad i=1,2,3 .
\]
Here $r_{\rm eq}$ is the undeformed radius and $\omega=\mathrm e^{2\pi\mathrm i/3}$.
Every $\sum_i$ below runs over these three centres.

Label each point of $\Gamma'$ by its undeformed squared radius in
units of $r_{\rm eq}^2$,
\[
 N(jh+k(P-h))=j^2+jk+k^2,\qquad j,k\in\mathbb Z.
\]
Indeed the initial angle between $h$ and $P-h$ is $60^\circ$.
The residues $j-k\equiv0,1,-1\pmod3$ give $\Gamma,h+\Gamma,-h+\Gamma$,
respectively. Since $N\equiv(j-k)^2\pmod3$, the last two cosets split
each shell $N\equiv1\pmod3$ into opposite halves.

By \eqref{tr:box}, $d<0.15$ and $-\pi\le\arg a\le-2\pi/3$
for $a\ne0$. Hence
\[
 0.959\ge y=\frac{q_0D}{|1+a|^2}\ge\frac{q_0D}{1-d+d^2}.
\]
The last function is increasing and concave, with derivative
$q_0(1-4d+d^2)/(1-d+d^2)^2$, and exceeds $0.959$ at $0.129$.
In $\tfrac32(0.788)^2 y\le L\le\tfrac32(50/111)^{2/3}y^{-1/3}$
substitute this lower bound for $y$. The chords at $0,0.129$ give
\begin{equation}\label{tr:strip}
 d\le0.129,\quad 0.806+0.64d\le L\le\ell:=0.925-0.236d,\quad
 r_*\ge r_{\rm eq}\sqrt{(1-d)/(1+d)}>0.705 .
\end{equation}
Moreover
\[
 d/2\le-\operatorname{Re}a\le v:=0.049+0.952d^2,\qquad
 \operatorname{Re}(a^3)\ge3vd^2-4v^3
\]
by the formula for $y$ and monotonicity on $[d/2,\infty)$.

\emph{The regular part.}
Write $\zeta=1/2+\mathrm i q_0(1-a)/(1+a)$ and
\[
 \mathcal H(a)=\log(1+a)-\pi\mathrm i\zeta/6
       -2\sum_{j\ge1}\log(1-\mathrm e^{2\pi\mathrm i j\zeta}),
 \qquad
 \Psi(a)=-\tfrac12\log(q_0D)+\operatorname{Re}\mathcal H(a).
\]
For a deformed lattice $M$ of covolume $|M|$, expand its
mean-zero planar potential at the pole,
\[
 g_M(z)=-\tfrac2L\log|z|+R_M+\frac{\pi |z|^2}{L|M|}
        +\operatorname{Re}(B_Mz^2)+O(|z|^4).
\]
By \eqref{tr:rows},
\[
 \tfrac L2 R_M=\log\frac{\sqrt{|M|}}{2\pi}+\Psi(a),\qquad
 B_M=-\frac{\pi}{L|M|}(\bar a+D\mathcal H'(a)).
\]
Indeed, for the first period $P=\sqrt{|M|/(q_0D)}(1+a)$ the row through zero
contributes $\pi^2/(3LP^2)$ to $B_M$. Including the other rows
and the background gives
\[
 B_M=\frac{\pi^2}{3LP^2}
 \left(1-24\sum_{j,n\ge1}n\mathrm e^{2\pi\mathrm i nj\zeta}\right)
 -\frac{\pi\bar P}{L|M|P}.
\]
For $\Gamma'$ the initial rotation by $\pi/6$ replaces
$(|\Gamma|,a)$ by $(|\Gamma|/3,\xi a)$, $\xi=\mathrm e^{-\pi\mathrm i/3}$,
and the return rotation multiplies the quadratic coefficient by $\xi$.
Thus the shape term in $F(L,z')$ is $\Psi(\xi a)$. We have
\[
 2c_2=B_{\Gamma'}-B_\Gamma,\qquad
 3LC_3=\exp\big(\tfrac{3L}4(R_{\Gamma'}-3R_\Gamma)\big).
\]
The first identity follows by expanding $g_{\Gamma'}$.
For the second, $L\partial_z^2g$ has a single double pole
$1/z^2$ modulo $\Gamma$. By evenness and the argument principle
$L(\partial_z^2g(z)-\partial_z^2g(h))$ has simple zeros at $\pm h$
and no others. Hence
\[
 \log|L(\partial_z^2g(z)-\partial_z^2g(h))|
 +\tfrac L2(g(z+h)+g(z-h)-2g(z))
\]
is harmonic and periodic. Equate the limits at $0,h$ using
$L|\partial_z^3g(h)|=3LC_3$ and $2g(h)=R_{\Gamma'}-R_\Gamma$.

\emph{A bound for all higher coefficients.}
For $h_n=\mathcal H^{(n)}(0)/n!$, invariance of the regular part under rotation by $2\pi/3$ gives
$h_n=0$ unless $3\mid n$. Thus
$\mathcal H(a)-\mathcal H(0)=\sum_{j\ge1}h_{3j}a^{3j}$.
Expanding the logarithms and summing over positive divisors gives
\begin{align*}
 \binom{\Psi(0)}{h_3}
 &=\binom{\pi q_0/6-\tfrac12\log q_0}{1/3-\pi q_0/3}\\
 &\quad+2\sum_{k\ge1}(-1)^k\mathrm e^{-2\pi q_0k}
 \left(\sum_{j\mid k}\frac1j\right)
 \binom{1}{4\pi q_0k-(4\pi q_0k)^2+(4\pi q_0k)^3/6}.
\end{align*}
Taking $k=1,2,3$ gives
$0.51675<\Psi(0)<0.517$ and $-1.433<h_3<-1.432$.
Indeed, for $n=0,3$ the respective tails over $k\ge4$ are bounded by
\[
 \frac{8(0.00434)^4\,44^n}{n!(1-0.00434(5/4)^{n+1})}
\]
since $\mathrm e^{-2\pi q_0}<0.00434$, $\sum_{j\mid k}1/j\le k$ and $4\pi q_0<11$.

For every $|a|<1$, $\Psi$ depends only on the lattice shape.
In a reduced basis of height $y\ge q_0$,
\[
 \Psi(a)\ge\frac{\pi y}6-\tfrac12\log y-\frac2{\mathrm e^{2\pi q_0}-1}
 \ge\tfrac12(1+\log(\pi/3))-\frac2{\mathrm e^{2\pi q_0}-1}>0.51.
\]
Thus $0.84+\operatorname{Re}(\mathcal H(a)-\mathcal H(0))>0$
on $|a|=0.9$. Its Fourier coefficients are bounded in modulus by
its mean $0.84$, so $|h_n|\le1.68(0.9)^{-n}$ for $n\ge1$.
Summing over $n=3j$, $j\ge2$, gives
\[
 |\mathcal H(a)-\mathcal H(0)-h_3a^3|\le3.2d^6,\qquad
 |\mathcal H'(a)-3h_3a^2|\le20d^5 .
\]
Since $\xi^3=-1$ and $0.001d^3<0.00004$, we obtain
\begin{align}
 F(L,z')&\ge1.81961672L-1.783673-\tfrac32\log L
 +\tfrac12d^2+1.433(3vd^2-4v^3)-3.2d^6,\label{tr:meananalytic}\\
 |c_2+\tfrac\pi V\bar a+18Da^2|&<0.0032,\qquad
 C_3\sqrt{0.005}<0.30 .\label{tr:c2disk}
\end{align}
Indeed $|18+6\pi h_3/V|d^2+(40\pi/V)d^5<0.0032$.
Also $4(1.433d^3+3.2d^6)\le d^2$ yields
$\Psi(\xi a)-3\Psi(a)\le-2\Psi(0)$, whence
\[
 C_3\le\frac{(2\pi)^3\sqrt L\,\mathrm e^{-3\Psi(0)}}
                 {3^{7/4}V^{3/2}}<4.20\sqrt L .
\]

\emph{Radial sums.}
The Bessel integral gives
\[
 f_m(r)\le F_L(msr),\quad w_m(r)\le mW_L(msr),\qquad
 F_L(t)=\frac4L\sqrt{\frac\pi{2t}}\,\mathrm e^{-t},\quad
 W_L(t)=sF_L(t)(1+3/(8t)).
\]
Indeed, $v=\cosh u-1$ gives the first bound by
$(1+v/2)^{-1/2}\le1$. The difference $F_L(msr)-f_m(r)$
is completely monotone in $r$, so convexity gives the same comparison
in \eqref{tr:hermite}.
For $K_1$ integrate by parts and use
\[
 K_1(t)=t\int_0^\infty\mathrm e^{-t(1+v)}\sqrt{v(2+v)}\,dv,
 \qquad \sqrt{1+v/2}\le1+v/4 .
\]
On an orbit of three undeformed points with directions
$u,\omega u,\omega^2u$, $|u|=1$, the ratios of squared radii
after and before deformation are
$(1+d^2+2\operatorname{Re}(a\omega^j\bar u^2))/D$ for $j=0,1,2$.
Their mean and variance are $(1+d^2)/D$
and $2d^2/D^2$. By Lemma~\ref{lem:triple-average}, sums of
completely monotone functions of these ratios are largest at
\[
 X_-=\frac{(1-d)^2}{D},\qquad
 X_+=\frac{1+d+d^2}{D}\quad\text{(twice)}.
\]
This applies to the above bounds and their products, since
$r\mapsto r^{-p}\mathrm e^{-br}$, $p,b>0$, is completely
monotone in $r^2$.

\begin{numclaim}[The three nearest columns and the remaining shells]\label{nc:shells}
Under \eqref{tr:box} we may take
\begin{align}
 \sum_{i=1}^3\widehat w_i^2
 &\le(0.019+0.016d-0.30d(0.129-d))
              \mathrm e^{-13.3(\ell-L)},\label{tr:squarew}\\
 A&\ge F(L,z')/L-0.00055,\qquad
 C_0<0.00024,\quad G_0<0.00455,\notag\\
 M_*&<0.081,\qquad C_4<0.048 .\label{tr:tailanalytic}
\end{align}
\end{numclaim}
\begin{proof}
At $L=\ell$,
\[
 sr_{\rm eq}\sqrt{X_\pm}\ge t_\pm>4.95,\qquad
 \begin{cases}
 t_-=5.3664-3.313d+0.9d^2,\\
 t_+=5.3664+4.73d+6.3d^2 .
 \end{cases}
\]
Indeed $sr_{\rm eq}\ge5.3664(1+3u/2+15u^2/8)$ with
$u=0.236d/0.925$. Multiply by
$\sqrt{X_-}\ge1-d+0.43d^2$ and $\sqrt{X_+}\ge1+d/2+7d^2/8$
from squaring. Since $sr_p$ varies as $L^{-3/2}$,
\[
 \frac{d}{dL}\log W_L(sr_p)^2\ge(3sr_p-2.5)/L>13.3.
\]
This gives the exponential in \eqref{tr:squarew}.
Likewise $F_L(ms(r_p-R))$, $F_L(msr_p)$ and $W_L(msr_p)$
increase with $L$, so we take $L=\ell$ below.

\emph{The first orbits.}
With the multiplicities of $X_-,X_+$ we obtain
\begin{align*}
 W_\ell(t_-)^2+2W_\ell(t_+)^2&\le0.019+0.016d-0.30d(0.129-d),\\
 F_\ell(2t_-)+2F_\ell(2t_+)&<0.000109,\\
 F_\ell(\sqrt3t_-)+2F_\ell(\sqrt3t_+)&<0.000491 .
\end{align*}
Indeed each summand, before counting multiplicity, has the form
$f(d)=\ell^{-k}\varphi(t_\pm)$, where
\[
 \lambda(t)=-\varphi'(t)/\varphi(t)=
 \begin{cases}
 c+1/(2t),& k=1,\quad F_\ell(ct),\ c=2,\sqrt3,\\
 2+1/t+6/(t(8t+3))\in[2.16,2.24],&k=4,\quad W_\ell(t)^2 .
 \end{cases}
\]
Since $\lambda'<0$, $-t_-'>3.08$ and $4.73\le t_+'<6.36$,
\[
 f''/f\ge(0.236k/\ell-\lambda(t_\pm)t_\pm')^2-\lambda(t_\pm)t_\pm''>0.
\]
For $k=4$ this exceeds $50$, $f(0)>0.006$, and
$f'/f\ge7,-14$ at $t_-,t_+$, respectively. Thus
\[
 \big(W_\ell(t_-)^2+2W_\ell(t_+)^2\big)''
 >0.30(\mathrm e^{7d}+2\mathrm e^{-14d})\ge0.90/2^{1/3}>0.60 .
\]
The chord bounds at $d=0,0.129$ suffice. The first sum is
less than $0.019,0.021064$, respectively. For all three sums
we bound $\mathrm e^{-t/16}$ by the alternating sums through
degrees $13,14$ and square four times.

\emph{The remaining orbits.}
Let $E=\Gamma$ or $h+\Gamma$. In each case the undeformed
disks of radius $q_0$ about its points, in units of $r_{\rm eq}$,
have disjoint interiors. Thus
\[
 \#\{z\in E:\sqrt{N(z)}\le u\}\le4(u+q_0)^2/3 .
\]
For $b,c>0$ subtract $k\le\#\{z\in E:\sqrt{N(z)}<c\}$ and
integrate against $b\mathrm e^{-bu}\,du$ on $[c,\infty)$ to get
\[
 \sum_{\substack{z\in E\\\sqrt{N(z)}\ge c}}\mathrm e^{-b\sqrt{N(z)}}
 \le\mathrm e^{-bc}\left[\tfrac43\big((c+q_0+1/b)^2+1/b^2\big)-k\right].
\]
For $E=h+\Gamma$ the choices $(b,c,k)=(9.9,2,0),(4.95,\sqrt7,6)$
give upper bounds $3\cdot10^{-8},0.000026$, respectively.
For $E=\Gamma$ take $(4.95,3,0)$ to obtain $0.000008$.
Since $sr_p\ge4.95\sqrt{N(h+p)}$ and $F_\ell(t)\le1.55\mathrm e^{-t}$
for $t\ge4.95\sqrt7$, adding the leading orbits gives
\begin{align*}
 \sum_{p\in\Gamma} F_\ell(2sr_p)&<0.00011,\qquad
 \sum_{\substack{p\in\Gamma\\ N(h+p)\ge4}}F_\ell(sr_p)<0.00015,\\
 \frac12\sum_{0\ne p\in\Gamma}F_\ell(s|p|)&<0.00051 .
\end{align*}
Indeed $h+\Gamma$ has three points on each of $N=1,4$, the latter
being $-2$ times the former. In $\Gamma$ the shell $N=3$ consists
of three opposite pairs, each counted once in the last sum.

For $m\ge2$, $F_\ell(msr_p)\le(0.0071)^{m-2}F_\ell(2sr_p)$.
Summing over $m\ge2$ with weights $m(m-1)$ and $m^2$ gives
factors at most $2.05$ and $4.07$. Also $W_\ell(t)\le7.3F_\ell(t)$
for $t\ge9.9$. With $N=N(h+p)$ we have
$sR<0.703$ and $R/r_p<0.142/\sqrt N$, whence
\begin{align*}
 \frac{F_\ell(s(r_p-R))}{F_\ell(sr_p)}
 &\le\frac{\mathrm e^{0.703}}{\sqrt{1-0.071}}<2.1\quad(N\ge4),\\
 \frac{\sum_{m\ge2} F_\ell(ms(r_p-R))}{F_\ell(2sr_p)}
 &\le\frac{\mathrm e^{1.406}}{\sqrt{1-0.142}(1-\mathrm e^{0.703-4.95})}<4.48 .
\end{align*}
In \eqref{tr:A} the sums over $m\ge1$ have geometric factors at
most $(1-\mathrm e^{-4.95\sqrt3})^{-1}<1.001$ relative to $F_\ell(s|p|)$
and $\mathrm e^{-4.95}/(1-\mathrm e^{-3(4.95)})<0.008$ relative to
$F_\ell(2sr_p)$, respectively. Consequently
\[
 10^5\begin{pmatrix} F(L,z')/L-A\\ C_0\\G_0\\ M_*\end{pmatrix}
 \le\begin{pmatrix}
 1.001(51)+0.008(11)\\2.05(11)\\
 7.3(15+4.07(11))\\100(2.1(15)+4.48(11))
 \end{pmatrix}
 <\begin{pmatrix}55\\24\\455\\8100\end{pmatrix}.
\]
Finally the distortion factor for inverse fourth powers satisfies
\[
 X_-^{-2}+2X_+^{-2}\le\frac{(1+d)^2}{(1-d)^2}+\frac2{(1+d)^2}
 <3.26
\]
by convexity on $[0,0.13]$. Keeping the three centres at each of
$N=1,4$ and averaging the subharmonic function $|z|^{-4}$
on the remaining disks gives
\[
 \sum_{p\in\Gamma} r_p^{-4}\le 3.26L^2\left(3+\frac3{16}
            +\frac4{3(\sqrt7-q_0)^2}\right),
\]
since $r_{\rm eq}^{-4}=3L^2$. Thus $C_4<0.048$ by \eqref{tr:strip}.
\end{proof}

\begin{proof}[Proof of Numerical claim~\ref{nc:gain}]
\emph{Planar curvature.}
For $\nu_i=\operatorname{Re}(a\omega^i)$ we may take
\[
 \widehat C_i=0.365+2.22\nu_i,\qquad \widehat B_i=0.053+0.35\nu_i .
\]
Indeed $-0.065\le-v\le\operatorname{Re}a\le \nu_i\le0.129$.
Fix $u=\nu_i$. At fixed $r_i/r_{\rm eq}$ the integral formulas for
$w_1(r_i)$ and $f_1''(r_i+w)$, $|w|\le0.1$, and their majorants
increase with $L$. Take $L=0.925-0.236|u|$ since $d\ge|u|$. Then
\[
 sr_i\ge5.366(1+0.382|u|)(1-u)(1+u^2/2)
       \ge t:=5.366(1+0.382|u|-u)
\]
by $|1-a\omega^i|\ge1-u$. Thus the radial and tangential coefficients
are bounded by
\[
 \frac{F_L(t-0.1s)+2F_L(t+0.05s)-3F_L(t)}{0.015},
 \qquad \frac{sW_L(t)}{2t}.
\]
Both are convex on either side of zero. Expanding the shifts
in powers of $s$ leaves positive multiples of
$L^{-j}t^{-p}\mathrm e^{-t}$, log-convex where $L,t$ are affine.
The second bound has the same form. At $u=-0.065,0,0.129$,
subtracting $2.22u$ and $0.35u$ gives upper bounds $0.364$ and
$0.0521$, respectively, proving the assertion.

Since $\sum_i \nu_i=0$, the half sum in \eqref{tr:J} is $0.627$.
Summing $\bar n_i/n_i$ and $r_i^2\bar n_i^2$ gives
\[
 \sum_i\bar n_i^2=\frac{3(\bar a-a^2)}{1-a^3},\qquad
 \sum_i \nu_i\bar n_i^2=\frac{1+d^2}2\sum_i\bar n_i^2-3\bar a .
\]
By \eqref{tr:c2disk}, with $b=1.8705+1.4025d^2$,
\begin{align*}
 \left|c_2-\tfrac12\sum_i(\widehat C_i-\widehat B_i)\bar n_i^2\right|
 &\le\left|(2.805-\pi/V-b)\bar a+(b-18D)a^2\right|
     +0.0032+\frac{b(d+d^2)d^3}{1-d^3}\\
 &\le U:=1.2d+16.18d^2+0.004<0.43 .
\end{align*}
For $0\le t\le1$,
$tU+0.30\sqrt{1-t^2/2}\le0.30+0.8U$
by linearity in $U$. At $U=0$ this is clear and at $U=0.43$
the maximum is $0.43+0.30/\sqrt2<0.644$. Thus \eqref{tr:J}
holds with
\[
 J=1.033-0.96d-13d^2>0.69 .
\]

\emph{The three augmented directions.}
Let $T$ be the real $2\times3$ matrix with columns $n_i$
and $\lambda=(|1-a\omega^i|)_{i=1}^3$.
Since $\sum_i r_i n_i=0$, we have, with the Euclidean operator norm,
\[
 T\lambda=0,\qquad \|T\|^2=\frac{3+|\sum_i n_i^2|}2\le1.5+1.71d .
\]
Write $D_i/\widehat w_i=(n_i,k_i)$, where
$k_i=k(t\lambda_i)$, $t=sr_{\rm eq}/\sqrt D$,
$k(t)=K_0(t)/(\sqrt2K_1(t))$.
In the Bessel integral $K_1/K_0>1$ is the mean of $\cosh v$,
so its derivative is minus the variance. Also
$(tK_1/K_0)'=t((K_1/K_0)^2-1)>0$ by integration by parts.
Thus $k$ increases and $k(t)/t$ decreases, placing $k_i$ between
$k(t)$ and $\lambda_i k(t)$. Subtract $k(t)\lambda$ and use
$k(t)<1/\sqrt2$, $\lambda_i^2-1=d^2-2\nu_i$ to get
\[
 \left|\sum_i k_i n_i\right|^2\le
 \frac{\|T\|^2}2\sum_i(\lambda_i-1)^2\le
 \frac{\|T\|^2}2\,\frac{6d^2+3d^4}{(2-d)^2}\le1.5d^2 .
\]
Since $\sum_i k_i^2\le3/2$ and $(2.35-1.71)2.35>1.5$, the largest
eigenvalue of $\sum_i(n_i,k_i)(n_i,k_i)^{\mathsf T}$ is at most
$1.5+2.35d$. Applying this to $(\eta_i\widehat w_i)$ gives
$P_0=(1.5+2.35d)\sum_i\widehat w_i^2$ as an admissible bound.

\emph{A square in the two shape parameters.}
In this last estimate write $x=\ell-L\in[0,0.119]$ and
$u=0.925-L=x+0.236d$.
Since $\sqrt{3/2}\,G_0<0.0056$ and
$(\sqrt{P_0}+0.0056)^2\le1.03P_0+0.001078$,
\eqref{tr:meananalytic}, \eqref{tr:squarew}, \eqref{tr:tailanalytic}
and \eqref{tr:gain} give
\[
\begin{aligned}
 \tfrac85(\mathcal G-10^{-4})\ge P(x,d):={}&
 0.01646-0.19566u+0.736u^2+1.47u^3\\
 &+(0.671d^2+3.19d^4)
 \left(\frac1{0.925}+\frac{0.236d}{0.925^2}\right)\\
 &-0.000448-0.001267JL^2-\frac{0.0004312}J\\
 &-\frac{0.412(1.5+2.35d)(0.019-0.0227d+0.30d^2)}J\mathrm e^{-13.3x}.
\end{aligned}
\]
Here we expanded $3vd^2-4v^3$, used $d^6\le0.129^2d^4$ and
truncated $1.81906672-(1.784348+\tfrac32\log L)/L$ at degree
three in $u$, rounding down. Indeed the coefficient of $u^n$, $n\ge1$,
is
\[
 \frac{\tfrac32\sum_{j=1}^n1/j-1.784348-\tfrac32\log(0.925)}
 {0.925^{n+1}}>0\qquad(n\ge2).
\]
At $x=0$, using $d^j\le0.129^{j-3}d^3$ for negative terms of
degree $j\ge4$, we get
\[
\begin{aligned}
 J[P(0,d)-(0.4d-0.05)^2]
 &\ge0.000627-0.021d+0.32d^2-1.43d^3\\
 &\ge0.00016+(0.129-d)(0.0036-0.135d+1.43d^2)\ge0.00016 .
\end{aligned}
\]
For $x>0$ we use the rational bound
\[
 \frac{1-\mathrm e^{-13.3x}}x\ge
 \frac{13.3}{1+6.65x+(13.3x)^2/12}\ge12-48x .
\]
Indeed
\[
 \mathrm e^t(1-t/2+t^2/12)-(1+t/2+t^2/12)
 =\sum_{n\ge5}\frac{(n-3)(n-4)t^n}{12n!}\ge0
 \quad(t\ge0).
\]
The second inequality reduces to
\[
 1.3-31.8x+142.31x^2+707.56x^3
 \ge700x(x-0.07)^2+240x^2-35.23x+1.3>0 .
\]
Clearing denominators gives $J(2\ell-x)\ge1.033(1.85-x)-6d$ and
\[
 \frac{0.412(1.5+2.35d)(0.019-0.0227d+0.30d^2)}J
 \ge0.011366+0.014d .
\]
Hence
\[
\begin{aligned}
 \frac{P(x,d)-P(0,d)}x+\frac1{16}-\frac{25x}{64}
 &\ge \tfrac12d+0.00565-0.2016x+1.47x^2\\
 &>\tfrac12d-0.0013 .
\end{aligned}
\]
Since $0.119(0.0013)<0.00016/1.033$, we conclude that
$P(x,d)>(5x/8+2d/5-1/20)^2$.
\end{proof}

This proves \eqref{tr:curv2} and completes the proof of
Lemma~\ref{tr:curv}.

\section{Equality cells and quantitative stability}\label{sec:stability}

In this section we classify the BCC cells and their minimizing
triples. We prove quadratic stability under strain and displacement
and extend it to nearby Riesz exponents and weak Yukawa screening.

\subsection{The three types of equality cells}

One cell is a product of a triangular torus and a circle.
We first compare this torus with a shear of it.

\begin{proposition}\label{prop:twist}
Let $\Gamma$ be triangular of area one, with deep holes $\pm a$
modulo $\Gamma$. For $H>0$ and $\theta\in\mathbb R^2$ put
\[
 \Lambda_\theta=(\Gamma\times\{0\})+\mathbb Z(\theta,3H).
\]
On the torus of $\Lambda_0$, for every $0<s<3$ and $\kappa\ge0$,
the only minimizing triples up to translation are
\[
               0,\quad(\pm a,H),\quad(\mp a,2H).
\]
On the torus of $\Lambda_a$, for all sufficiently large $H$,
the triple $0,(a,H),(2a,2H)$ has strictly lower Coulomb energy
than every Bravais triple with that period.
\end{proposition}
\begin{proof}
For $t>0$ the periodized Gaussian in \eqref{eq:mellin} factors on the
product torus. The planar factor is least precisely at $\pm a$
by Baernstein's theorem \cite[Theorem~1]{Baernstein}. By Poisson
summation and the Jacobi product, the factor at height difference $v$ is
proportional to
\[
 \prod_{m=1}^\infty(1+2r^{2m-1}w+r^{4m-2}),
 \qquad r=\mathrm e^{-\pi/(9H^2t)},\quad w=\cos(2\pi v/(3H)).
\]
This product is strictly increasing and strictly convex in $w\in[-1,1]$.
Indeed, all coefficients in $1+w$ are nonnegative and those of
degrees one and two are positive. With $\phi_j=2\pi(p_j)_3/(3H)$,
\[
 \sum_{1\le i<j\le3}\cos(\phi_i-\phi_j)
 =\tfrac12\left(\left|\sum_{j=1}^3\mathrm e^{\mathrm i\phi_j}\right|^2-3\right)
 \ge-3/2.
\]
Jensen's inequality therefore minimizes the sum of the three
vertical factors precisely at equal spacing. Since $3a\in\Gamma$, all three planar differences can
be deep holes, in exactly the two orders stated. Integrating in
$t$ proves the first assertion.

On the sheared torus the proposed triple has shifts $a,a,-a$.
A Bravais triple at distinct heights has gaps $H$ and a common
shift $b$ with $3b\equiv a\pmod\Gamma$. Choose shortest vectors
$\xi,\eta\in\Gamma^*$ with $|\xi|=|\eta|=|\xi-\eta|=r_0$.
By the horizontal expansion in \eqref{eq:layer} at the present
density, the Bravais energy minus the proposed energy equals
\[
 \frac{\mathrm e^{-2\pi r_0H}}{r_0}
   \left|1+\mathrm e^{2\pi\mathrm i \xi\cdot b}
           +\mathrm e^{2\pi\mathrm i \eta\cdot b}\right|^2
   +O(\mathrm e^{-2\pi\sqrt3\,r_0H}).
\]
Indeed, the square is $3+\sum_{k\in\{\pm\xi,\pm\eta,\pm(\xi-\eta)\}}
\cos(2\pi k\cdot b)$. It vanishes precisely at $\pm a$, hence at none of
the nine possible $b$. The next radius is $\sqrt3\,r_0$, and
separations of at least $2H$ contribute $O(\mathrm e^{-4\pi r_0H})$.

For a coplanar Bravais triple the zero mode $6\pi H B_2(\{v/(3H)\})$
gives $3\pi H/2$ per site, compared with $\pi H/6$ for the proposed
triple. The remaining terms are bounded by finiteness of the planar
arrangements and exponential decay between planes. The comparison
persists under dilation to unit density.
\end{proof}

Write $\lambda_1(L)=\min_{v\in L\setminus\{0\}}|v|$.
At density two, for $v\in B_0^*\setminus3B_0^*$ put
$\Lambda_v=\{p\in B_0:v\cdot p\in3\mathbb Z\}$.

\begin{proposition}\label{prop:classes}
The index-three sublattices of $B_0$ fall into three isometry
classes. The numbers of minimizing triples on the corresponding
fixed tori, up to translation and permutation, are as follows.
\begin{itemize}
\item[\textup{(i)}] $v=(2,0,0)$, $\lambda_1(\Lambda_v^*)=2/3$,
$q=1$. The triple is unique.
\item[\textup{(ii)}] $v=(1,1,0)$, $\lambda_1(\Lambda_v^*)=\sqrt2/3$,
$q=2^{3/4}$. The triple is unique.
\item[\textup{(iii)}] $v=(-2,1,1)$, $\lambda_1(\Lambda_v^*)=\sqrt6/3$,
$q=(2/3)^{3/4}$. There are exactly two triples.
\end{itemize}
\end{proposition}
\begin{proof}
The kernels of the nonzero characters modulo three exhaust the
index-three sublattices. Since $B_0^*$ consists of integer vectors
of even coordinate sum,
\[
 B_0^*/3B_0^*\simeq(\mathbb Z/3\mathbb Z)^3,\qquad
 \Lambda_v^*=B_0^*+\mathbb Z v/3 .
\]
The number of nonzero residues determines the orbit under
signed permutations. If the least absolute residues have odd
sum, we replace one $\pm1$ by $\mp2$ at minimal cost.
Thus each displayed $v$ is shortest in its class and
$\lambda_1(\Lambda_v^*)=|v|/3=2/(3q^{2/3})$ distinguishes the three orbits.

By Theorem~\ref{thm:main}, a minimizing triple generates up to
translation a lattice $OB_0$, with $O$ orthogonal and
$3OB_0\subset\Lambda_v\subset OB_0$. In (i) and (ii), $\Lambda_v$
contains a coordinate unit vector. As these and their negatives
are the only unit vectors of $B_0$, one column of $O$ is axial.
The other columns of $3O$ have a zero coordinate and belong to
$B_0$, hence are integral. Since $j^2+k^2=9$ implies $jk=0$
for integers $j,k$, we obtain $OB_0=B_0$.

In (iii),
\[
 \Lambda_v=\big(\mathbb Z^3\cap(1,1,1)^\perp\big)
             \oplus\tfrac12\mathbb Z(1,1,1).
\]
Inclusion and $\sqrt3\cdot\sqrt3/2=3/2$ give equality.
Proposition~\ref{prop:twist} and scaling yield the two triples.
\end{proof}

\subsection{Second variation and uniform stability}

At a Bravais triple, inversion cancels the forces for every
strain. Thus the mixed second variation vanishes, as in the
parametrization of Coulangeon and Sch\"urmann \cite{CS}.

\begin{lemma}[Stiffness of the three BCC cells]\label{lem:local-bcc}
For every symmetric trace-free $S$ and every index-three sublattice
$\Delta\subset B_0$, we have
\[
 \left.\frac{d^2}{dt^2}e(\exp(tS)B_0)\right|_{t=0}
 \ge 0.08\|S\|_{\mathrm F}^2,\qquad
 \nabla^2G_\Delta(p)\ge 0.019 I
 \quad(p\in B_0\setminus\Delta).
\]
\end{lemma}
\begin{proof}
\emph{Two variations from one shear.}
In (i) and (ii) of Proposition~\ref{prop:classes} let $n$
be the unit layer normal and $H=q^{2/3}$. For $w\perp n$ put
\[
 A(w)=e\big((I+2wn^{\mathsf T}/H)B_0\big).
\]
The shear adds $w$ to each step. By polar decomposition and
stationarity, $A''(0)[w,w]$ is the strain Hessian on
$(wn^{\mathsf T}+nw^{\mathsf T})/H$.

At fixed period, adding $w+zn$ to one step and subtracting it
from another changes the energy by one third of the second
difference of $G_\Delta$ at $p$.
In \eqref{eq:J} take $\chi=0$, $\beta=1/D(0,\alpha_*)$.
At the half-period $\nabla_\alpha D=0$ for every gap. Thus the
mixed derivative vanishes and $2\beta-\beta^2D$ and $1/D$ have
the same shift Hessian at $d=0$. The two shapes
\[
 (q,x,y)=(1,0,1),\qquad (2^{3/4},1/3,2\sqrt2/3)
\]
lie in \eqref{ip:reference}. Applying Lemma~\ref{lem:verticalmoment}
with $d=z/H$, $K=4\pi q/3$, $q=H^{3/2}$ and undoing the
normalization in \eqref{eq:J} gives
\[
 \nabla^2G_\Delta(p)[w+zn,w+zn]\ge
 A''(0)[w,w]+2\sqrt H(K-0.92\pi q)(z/H)^2
 \ge A''(0)[w,w]+\tfrac{4\pi}5 z^2 .
\]

By signed permutations, the strain Hessian is scalar on the
diagonal and off-diagonal trace-free subspaces, with zero mixed
terms (see also B\'etermin \cite{Bet}). In the standard basis,
case (ii) has $H=\sqrt2$, $n=(e_1+e_2)/\sqrt2$.
The choices $w=(e_1-e_2)/\sqrt2,e_3$
yield unit strains of the two types. Thus $A''(0)\ge0.08I$
in (ii) suffices and implies $A''(0)\ge0.16I$ in (i) since $H=1$.

\emph{The angular bound in \textup{(ii)}.}
The basis $\gamma_\pm=e_3\pm(e_1-e_2)/2$ of $\Gamma^*$ satisfies
$\sum_{\epsilon\in\{+,-\}}(\gamma_\epsilon\cdot w)^2=|w|^2+(e_3\cdot w)^2$.
As in the proof of Numerical lemma~\ref{nc:fixed}, take
$(a,x_0,h,s_0)=(\sqrt3,1/3,1,1/2)$. Since $\mathrm e^{2\pi}>535$,
\[
 \frac{f_{1/2}(z)}{(1-\mathrm e^{-\pi z})^2}
 =\frac{2\mathrm e^{-\pi z}(1+\mathrm e^{-\pi z})}{z(1-\mathrm e^{-\pi z})^5}
 \le 2.03\,\frac{\mathrm e^{-\pi z}}z \quad(z\ge2).
\]
Count each pair $\pm(i,j)$ once. For odd $i+j$ keep only
$(1,0),(0,1)$. For even $i+j$ group positive multiples as in
\eqref{eq:mtail}. The scaled length $H|i\gamma_++j\gamma_-|$
is at least $2$ on the orthogonal directions $(\pm1,1)$ and
equals $2\sqrt3$ at $(2,0),(0,2)$. Thus $\sqrt H\,q=2$ gives
\[
 \frac{A''(0)[w,w]}{8\pi^2(|w|^2+(e_3\cdot w)^2)}
 \ge g_{1/2}(\sqrt3)
 -2.03\left(\mathrm e^{-2\pi}+\frac{2\mathrm e^{-2\pi\sqrt3}}{\sqrt3}\right)
 -\frac{14.5}{\sqrt2}\mathrm e^{-\pi\sqrt{20}}
 >0.00491-0.00386
\]
for $w\ne0$, using $230<\mathrm e^{\pi\sqrt3}<231$ and
$\mathrm e^7>1000$. This proves $A''(0)\ge0.08I$.

\emph{The triangular product.}
In (iii) every periodized Gaussian has nonnegative planar Hessian
at a deep hole by Proposition~\ref{prop:twist}. Threefold symmetry
makes this block scalar and cancels the mixed terms. The vertical
second derivative is positive by the same product formula at
angle $2\pi/3$. For each image in $p+\Delta$ let $r,v$ be its
planar and vertical distances from zero. The factors
multiplying the Gaussian in half the planar Laplacian and in the
vertical second derivative are
\[
 2\pi t(\pi t r^2-1),\qquad 2\pi t(2\pi t v^2-1).
\]
For $t\ge2$ both are at least $2\pi t(\pi t/6-1)>0$ since
$r^2\ge2/3$, $v^2\ge1/12$. Keeping the three nearest images,
\[
 \nabla^2G_\Delta(p)\ge
 6\pi I\int_2^\infty\sqrt t\,(\pi t/6-1)\mathrm e^{-3\pi t/4}\,dt
 \ge\frac{16\sqrt2}9\mathrm e^{-3\pi/2} I>0.019 I
\]
by $\pi t/6-1\ge\pi(t-2)/6$.
\end{proof}

We return to density one. For $[B:\Delta]=3$ and linear $F$
with $F\Delta=\Lambda$, let $(a_1,a_2,a_3)$ run through all
ordered representatives of $B/\Delta$. Minimizing over
$\Delta,F,(a_i)_{i=1}^3$ and $z\in\mathbb R^3$, set
\begin{equation}\label{eq:distance}
 \mathcal D(X,\Lambda)^2=\min\left\{
 \tfrac14\|\log(F^{\mathsf T}F)\|_{\rm F}^2+
 \sum_{i=1}^3|F^{-1}p_i-z-a_i|^2\right\}.
\end{equation}
The first term sums the squared logarithms of the singular
values of $F$. Since $3B\subset\Delta\subset B$, only finitely
many $\Delta$ occur. Bounded strain allows finitely many images
of a basis in $\Lambda$. We may take $z$ modulo $\Delta$ and
each lift nearest to $F^{-1}p_i-z$. Thus the minimum exists
and vanishes precisely at equality in Theorem~\ref{thm:main}.

\begin{theorem}[Stability under strain and displacement]\label{thm:stab}
There exists an absolute constant $c>0$ such that every triple
in Theorem~\ref{thm:main} satisfies
\[
              e(X)-e(B)\ge c\,\mathcal D(X,\Lambda)^2 .
\]
\end{theorem}

\begin{corollary}\label{cor:perturb}
For some $\varepsilon,c>0$, every triple in Theorem~\ref{thm:main}
satisfies
\[
 E_{s,\kappa}(X)-E_{s,\kappa}(B)\ge c\,\mathcal D(X,\Lambda)^2
                   \qquad (|s-1|+\kappa\le\varepsilon).
\]
\end{corollary}

\begin{proof}[Proof of Theorem~\ref{thm:stab} and Corollary~\ref{cor:perturb}]
On compact collision-free families $E=E_{s,\kappa}$ depends
continuously in $C^2$ on $(s,\kappa)\in[1/2,3/2]\times[0,1]$.
Indeed, in \eqref{eq:mellin}, Poisson summation \eqref{eq:poisson}
and the direct sum give
\[
 \Theta_X(t)-1-t^{-3/2}=
 \begin{cases}
 -1+O(\mathrm e^{-c/t}),&t\downarrow0,\\
 -t^{-3/2}+O(\mathrm e^{-ct}),&t\to\infty ,
 \end{cases}
\]
with the same estimates on the remainders after two configuration
derivatives. We may therefore differentiate \eqref{eq:mellin}.

\emph{Near equality.}
Up to rigid motion, \eqref{eq:distance} and polar decomposition give
\[
 \Lambda=(\exp S)\Delta,\qquad p_i=(\exp S)(a_i+u_i),\qquad
 S=S^{\mathsf T},\quad\operatorname{tr}S=0,\quad\sum_{i=1}^3 u_i=0 .
\]
Here $[B:\Delta]=3$, the strain $S$ and displacements
$u=(u_1,u_2,u_3)$ are small, and $u_4=u_1$. Subscripts
denote derivatives in these variables. For every $S$,
inversion gives $E_u(S,0)=E_{Su}(S,0)=0$, and cubic symmetry
gives $E_S(0,0)=0$. At density one, \eqref{eq:energy},
homogeneity and Lemma~\ref{lem:local-bcc} yield
\[
 \begin{aligned}
 e_{SS}(0,0)[S,S]&\ge 2^{-1/3}(0.08)\|S\|_{\mathrm F}^2,\\
 e_{uu}(0,0)[u,u]&\ge\frac{0.019}{6}
 \sum_{i=1}^3|u_{i+1}-u_i|^2=\frac{0.019}2\sum_{i=1}^3|u_i|^2 .
 \end{aligned}
\]
Indeed, the three $a_{i+1}-a_i$ agree modulo $\Delta$ ($a_4=a_1$)
and the Green Hessian scales as the inverse cube of length.
Finiteness of the reference cells and continuity give uniform
strict convexity near the origin for $(s,\kappa)$ near $(1,0)$.
Taylor's formula gives
\[
 E(X)-E(B)\ge c\left(\|S\|_{\mathrm F}^2+\sum_{i=1}^3|u_i|^2\right)
            \ge c\,\mathcal D(X,\Lambda)^2 .
\]

\emph{Compactness.}
Let $\delta$ be the least distance in $X$, including periodic
copies. For $\delta\le1$ the two ordered nearest-pair terms give
$\Theta_X(t)-1\ge\tfrac23\mathrm e^{-\pi}$ on $[1,\delta^{-2}]$.
Here the screening factor is bounded below. Using
$\Theta_X(t)\ge t^{-3/2}$ below one and integrating the
background above one, \eqref{eq:mellin} gives uniformly
\[
 E(X)\ge c\int_1^{\delta^{-2}}t^{-3/4}\,dt-C
       \ge c'\delta^{-1/2}-C'.
\]

Choose a shortest period, then shortest vectors in successive
orthogonal projections. By primitivity their lifts give a basis.
Reducing along earlier Gram--Schmidt vectors to coefficients in
$[-1/2,1/2]$ bounds the unit triangular factor and its inverse.
The Gram--Schmidt lengths satisfy
\[
 l_1l_2l_3=3,\qquad l_1\ge\delta,\qquad
 l_{i+1}^2\ge l_i^2-(l_i/2)^2\quad(i=1,2) .
\]
Mapping a fixed reference basis to this one gives, in operator norm,
$\|F\|=O(\delta^{-2})$, $\|F^{-1}\|=O(\delta^{-1})$ for $\delta\le1$.
Since displacements are measured on the reference torus,
\[
 \mathcal D(X,\Lambda)^2\le C(1+|\log\delta|^2)=o(\delta^{-1/2})
 \qquad(\delta\downarrow0).
\]
This proves stability for small $\delta$. For $\delta$ bounded below,
the reduced bases and sites in closed fundamental cells form a
compact family. Outside the equality neighbourhoods,
Theorem~\ref{thm:main} gives a positive gap which persists near
$(1,0)$. Since $\mathcal D$ is bounded there, the proof is complete.
\end{proof}

\subsection{Stability on a fixed torus}
For periods near equality we retain the full lattice energy
and estimate only the displacement error.

\begin{theorem}[Reduction on nearly minimizing tori]\label{thm:tori}
There exist $c,\eta,\varepsilon>0$ such that, for $E=E_{s,\kappa}$
with $|s-1|+\kappa\le\varepsilon$, every torus of volume three
satisfies
\begin{equation}\label{eq:torus}
 \min_h E(L_h)\le E(B)+\eta
 \quad\Longrightarrow\quad
 E(X)\ge\min_h\{E(L_h)+cT_h^2\}
\end{equation}
for all triples on it. Thus on each such torus the minimizers
are precisely the translates of the minimizing subgroups of
order three. If the period also varies, the only critical
configurations with $E(X)\le E(B)+\eta$ are rigid images of $B$.
\end{theorem}

\begin{proof}
By Corollary~\ref{cor:perturb}, for small $\eta$ the sublevel
$E(X)\le E(B)+2\eta$ lies in the balls of strict convexity above.
This proves the critical point assertion. At fixed $S$ take
$h=(\exp S)(a_2-a_1)$ modulo $\Lambda$. Since the three steps of
$B/\Delta$ agree, $L_h=(\exp S)B$ and, for some $c_0>0$,
\[
 \begin{aligned}
 E(X)-E(L_h)&\ge c_0\sum_{i=1}^3 |u_i|^2,\\
 T_h^2&\le\tfrac13\|\exp S\|^2\sum_{i=1}^3|u_{i+1}-u_i|^2
 =\|\exp S\|^2\sum_{i=1}^3|u_i|^2 .
 \end{aligned}
\]
Here the first inequality uses $E_u(S,0)=0$. This proves
\eqref{eq:torus} on the sublevel.
Outside it choose $h$ minimizing $E(L_h)$. By hypothesis this
lattice triple lies in the sublevel. Hence the torus has bounded
diameter, so $T_h$ is bounded and $E(X)-E(L_h)>\eta$ suffices.
At the least lattice energy, \eqref{eq:torus} forces $T_h=0$
for a minimizing $h$.
\end{proof}

The period hypothesis is essential. On the product torus of
Proposition~\ref{prop:twist} all minimizers in \eqref{eq:mellin}
are lattice triples. A shear can place a nonlattice triple strictly
below them all for the Coulomb energy.

As an application, consider the equal-charge $\mathrm{MgB}_2$
structure of \cite{Kozhberov,KP}, with fractional coordinates
\[
 0,\qquad (1/3,2/3,1/2),\qquad (2/3,1/3,1/2)
\]
in any basis of a period lattice of covolume three.
Since $3(p_2-p_1)$ has order two and $3(a_2-a_1)\in\Delta$,
\eqref{eq:distance} gives
\[
 \frac{\lambda_1(B)}2\le\frac{\lambda_1(\Delta)}2
 \le 3\sum_{i=1}^2 |F^{-1}p_i-z-a_i| .
\]
Thus $\mathcal D^2\ge\lambda_1(B)^2/72$ by Cauchy--Schwarz.
Corollary~\ref{cor:perturb} gives a gap of at least
$c\lambda_1(B)^2/72$ for all such affine images and
$|s-1|+\kappa\le\varepsilon$.

For tori far from equality the following bound holds independently
of Theorem~\ref{thm:main}.

\begin{lemma}[Control of degenerating tori]\label{lem:heat}
Suppose $\Lambda$ has covolume $n$, $X$ has $n$ sites per cell
and $L$ is any lattice containing $\Lambda$ with index $n$.
Then
\[
 e(L)+\operatorname{diam}(\mathbb R^3/\Lambda)^2
 \le C_n\big(e(X)+2\big).
\]
\end{lemma}
\begin{proof}
For $v\in\Lambda^*$ the diagonal terms of the Fej\'er kernel give
\[
 (n+1)+2\sum_{k=1}^n(n+1-k)|S_{kv}|^2
 =\frac1{n^2}\sum_{i,j=1}^n
   \left|\sum_{k=0}^n \mathrm e^{2\pi\mathrm i k v\cdot(p_i-p_j)}\right|^2
 \ge\frac{(n+1)^2}n ,
\]
and consequently
\begin{equation}\label{eq:fejer}
 \sum_{k=1}^n(n+1-k)|S_{kv}|^2\ge\frac{n+1}{2n}.
\end{equation}

Splitting \eqref{eq:mellin} at $a>0$ gives
\[
 2e(X)+2\sqrt a+a^{-1}=P_X(a)+Q_X(a),
\]
\[
 P_X(a)=\sum_{v\in\Lambda^*\setminus\{0\}}
     |S_v|^2\frac{\mathrm e^{-\pi|v|^2/a}}{\pi|v|^2},
 \qquad Q_X(a)=\int_a^\infty(\Theta_X(t)-1)\frac{dt}{\sqrt t}.
\]
The sum counts both signs. For $P_L$ the structure factor
equals one on $L^*\setminus\{0\}$. Since $L^*\subset\Lambda^*$,
\eqref{eq:fejer} and injectivity of $v\mapsto kv$ give
\[
 P_L(1)\le\frac{2n}{n+1}\sum_{k=1}^n(n+1-k)k^2 P_X(n^2)
        \le n^4 P_X(n^2).
\]
Since $\Theta_L(t)=\sum_{p\in L}\mathrm e^{-\pi t|p|^2}$ and
$nL\subset\Lambda$,
\[
 \Theta_L(t)\le\Theta_\Lambda(t/n^2)\le\Theta_X(t/n^2),
 \qquad Q_L(1)\le n Q_X(n^{-2}).
\]
Both $P_X,Q_X$ are nonnegative and $2e(X)+3\ge0$, proving the energy bound.

For a shortest $v\ne0$ in $\Lambda^*$ with $|v|\le1$, retaining
$v,\ldots,nv$ in $P_X(n^2)$ yields $P_X(n^2)\ge c_n|v|^{-2}$
by \eqref{eq:fejer}. For any $|v|$, the preceding reduction
of $\Lambda^*$ gives Gram--Schmidt lengths at least $3|v|/4$.
The dual basis thus has lengths $O(1/|v|)$, proving the diameter bound.
\end{proof}

\begin{proof}[Proof of Theorem~\ref{thm:global}]
In the range $e(X)\le e(B)+\eta$ the fixed-strain argument in
the proof of Theorem~\ref{thm:tori} gives
$e(X)\ge e(L_h)+cT_h^2$ for some $h$. Outside this range,
Lemma~\ref{lem:heat} gives, for every $h$,
\[
 e(L_h)-e(B)+T_h^2\le C(e(X)+2)\le C_\eta(e(X)-e(B)).
\]
The upper bound for the fixed-period minimum follows by placing
the charges on the three cosets.
\end{proof}

\paragraph{Why the power is two.}
Moving one BCC site by small $w$ gives
$e(X)-e(B)=O(|w|^2)$ and $\min_hT_h=\sqrt{2/3}\,|w|$,
excluding smaller powers. For larger powers take
\[
 \Lambda=R^{-1/2}\mathbb Z^2\times3R\mathbb Z,\qquad
 p_j=(0,0,3R(j-1)/4)\quad(1\le j\le3),\qquad R\ge1.
\]
The first gap gives $T_h\ge R/(4\sqrt3)$ since the height of
$h$ lies in $R\mathbb Z$. All differences lie in the rectangular
lattice with spacings $R^{-1/2},R^{-1/2},3R/4$, each at least
$3/(4\sqrt R)$. Thus
\[
 Q_X(1)\le \tfrac{4\sqrt R}3
 \int_{9/(16R)}^\infty(\Theta_{\mathbb Z^3}(t)-1)\frac{dt}{\sqrt t}
 =O(R^{3/2})
\]
by Poisson summation and exponential decay. Separating the
vertical axis in $\Lambda^*=\sqrt R\,\mathbb Z^2\times(3R)^{-1}\mathbb Z$,
we get
\[
 P_X(1)\le\frac{18R^2}{\pi}\sum_{m=1}^\infty m^{-2}
 +\frac1{\pi R}\sum_{k\in\mathbb Z^2\setminus\{0\}}\mathrm e^{-\pi R|k|^2}
       \sum_{m\in\mathbb Z}\mathrm e^{-\pi m^2/(9R^2)} .
\]
The two Gaussian sums are $O(\mathrm e^{-\pi R})$ and $O(R)$,
respectively, so $e(X)=O(R^2)$ as required.

\section{Two comparisons for arbitrary periods}\label{sec:polygon}

We extend the layer comparison of Section~\ref{ip:anchor} to
arbitrary periods and shears without the subdivision of
Section~\ref{ip:cover}. We then determine the sharp contraction
bound for the mean of $n$ phases of product one.

Let $\Gamma$ be the planar lattice of Section~\ref{sec:shapes},
$H=q^{2/3}$ and $|\mathbb R^2/\Gamma|=1/H$. For a period of $n\ge1$
layers with horizontal shear $b\in\mathbb R^2$, write
\[
 a_{j+n}=a_j+b,\qquad h_{j+n}=h_j+n/2,\qquad
 (a_j,h_j)\in\mathbb R^2\times\mathbb R,\quad j\in\mathbb Z.
\]
The relative gaps $s_j=h_{j+1}-h_j$ and deviations
$\eta_j=h_j-j/2$ are $n$-periodic. We use the mean
$\langle u_j\rangle=n^{-1}\sum_{j=0}^{n-1}u_j$ and fix the
vertical translation by $\langle\eta_j\rangle=0$.
Let $\alpha_j$ and $\alpha_*=(1/2,1/2)$ be the coordinates of
$a_{j+1}-a_j$ and $a_*$ modulo $\Gamma$, dual to the basis of $\Gamma^*$.
At density two we compare
\[
 Y=\bigcup_{j\in\mathbb Z}(\Gamma+a_j)\times\{Hh_j\},
 \qquad L=(\Gamma\times\{0\})+\mathbb Z(a_*,H/2).
\]

\begin{theorem}[Arbitrary layer periods]\label{thm:square}
Throughout the two regions \eqref{ip:reference}, if
$s_j\ge2/5$ for every $j$, then
\begin{equation}\label{eq:alllayers}
 \frac{e(Y)-e(L)}{\sqrt H}\ge
 \frac{4\pi q}{25}\langle\eta_j^2\rangle+
 c\big\langle\operatorname{dist}
   (\alpha_j-\alpha_*,\mathbb Z^2)^2\big\rangle .
\end{equation}
If $n$ is odd, we can multiply the first term on the right by
$1+24\sin^2(\pi/(2n))$.
Here $c>0$ is independent of $n$ and $b$ and can be chosen
uniformly for $q\le3$. Equality holds precisely for translates
of $L$. In particular, for $\Gamma=\mathbb Z^2$ we have the explicit bound
\[
 e(Y)-e(B_0)\ge
 \frac{4\pi}{25}\langle\eta_j^2\rangle+
 \frac1{200}\big\langle\operatorname{dist}
   (\alpha_j-\alpha_*,\mathbb Z^2)^2\big\rangle .
\]
\end{theorem}
\begin{proof}
With $\{u\}=u-\lfloor u\rfloor$ and $B_2(u)=u^2-u+1/6$, the
normalized zero mode in \eqref{eq:layer} for $n$ layers is
\[
 \frac{\pi q}{2}\sum_{i,j=0}^{n-1}
 B_2\left(\left\{\frac{2(h_i-h_j)}n\right\}\right)
 =\frac{\pi q}{12}+4\pi q\langle\eta_j^2\rangle .
\]
Indeed, the layer order fixes the integer parts. At equal spacing
each residue occurs $n$ times, giving $n\sum_{k=0}^{n-1}B_2(k/n)=1/6$.
Cyclic symmetry cancels the linear terms. For
$d_j=s_j-1/2=\eta_{j+1}-\eta_j$,
\[
 4\langle\eta_j^2\rangle
 =\langle d_j^2\rangle+\langle(\eta_{j+1}+\eta_j)^2\rangle .
\]
Thus in \eqref{eq:J} take $K=\pi q$ and, for each pair of opposite
frequencies, $\beta=1/D(0,\alpha_*)$, $\chi=0$ as in
Section~\ref{ip:anchor}. Dropping the square in \eqref{eq:oddsquare}
is exact for the repeated step. Hence
\begin{equation}\label{eq:squarebound}
 \frac{e(Y)-e(L)}{\sqrt H}\ge
 \pi q\langle(\eta_j+\eta_{j+1})^2\rangle+
 \langle J(d_j,\alpha_j)-J(0,\alpha_*)\rangle .
\end{equation}

Lemma~\ref{lem:verticalmoment} gives
$J(d,\alpha_*)-J(0,\alpha_*)\ge 2\pi qd^2/25$.
For $s=1/2+d\ge2/3$, half this bound controls the shift,
\[
 \frac{\pi q}{25}d^2\ge\frac{\pi q}{900}
 \ge\frac{\pi q}{450}\operatorname{dist}(\alpha-\alpha_*,\mathbb Z^2)^2 .
\]
For $2/5\le s\le2/3$ Lemma~\ref{lem:twoshapes} controls the shift
uniformly for $q\le3$. In either case the remaining vertical
bound in \eqref{eq:squarebound}, divided by $\pi q$, is
\[
 \langle d_j^2\rangle/25+\langle(\eta_j+\eta_{j+1})^2\rangle
 =\tfrac4{25}\langle\eta_j^2\rangle+
  \tfrac{24}{25}\langle(\eta_j+\eta_{j+1})^2\rangle .
\]
This gives \eqref{eq:alllayers}. For odd $n$, Lemma~\ref{lem:odd}
bounds the last average below by
$4\sin^2(\pi/(2n))\langle\eta_j^2\rangle$.
For sufficiently small $c$, equality requires $s_j=1/2$ and
$\alpha_j\equiv\alpha_*$ for all $j$. Thus equality holds exactly
on translates of $L$, possible precisely when $b-na_*\in\Gamma$.

For the square lattice $\pi/450>1/200$. On $[2/5,2/3]$ the first
diagonal margin in \eqref{ip:matrix} exceeds $1/200$ at
$t=1$, $a=0.98$, $x_0=0.03$ by the proof of Numerical lemma~\ref{nc:fixed}
and increases by convexity as $x_0$ decreases to zero. At zero
the even matrix is scalar and the unit weights coincide by symmetry.
By Lemma~\ref{lem:twoshapes} the margin at $a=1$ is at least
\[
 \frac1{200}\frac{g_{2/3}(1)}{g_{2/5}(0.98)}
 \ge\frac1{200}\frac{0.98\sinh(0.784\pi)}{\sinh(4\pi/3)}
 >\frac1{1600},
\]
since the numerator exceeds $5$ and the denominator is less than
$40$. Now use $1-\cos(2\pi t)\ge8\operatorname{dist}(t,\mathbb Z)^2$.
\end{proof}

We now take $n\ge3$ and read the phase indices modulo $n$.
Given $|z_j|=1$ with $\prod_{j=0}^{n-1}z_j=1$, put
$y_0=1$, $y_{j+1}=y_jz_j$, so $y_n=y_0$. The Fourier weights are
\[
 \mu_k=\left|\frac1n\sum_{j=0}^{n-1} y_j\omega^{-jk}\right|^2,
 \qquad \omega=\mathrm e^{2\pi\mathrm i/n},\quad 0\le k<n .
\]
For $1\le\ell<n$, Parseval gives
\[
 \left\langle\prod_{r=0}^{\ell-1}z_{j+r}\right\rangle
 =\langle\overline y_j y_{j+\ell}\rangle
 =\sum_{k=0}^{n-1}\mu_k\omega^{k\ell}.
\]
Averaging the left side over all permutations of the $n$ phases
gives $R_\ell$ of Lemma~\ref{lem:balance}. Since
$\sum_{k=0}^{n-1}\mu_k=1$, the case $\ell=1$ gives
\[
 Z=\langle z_j\rangle=\sum_{k=0}^{n-1}\mu_k\omega^k\in
 \mathcal T_n=\operatorname{conv}\{\omega^k:0\le k<n\},
 \qquad U=1-|Z|^2.
\]

For symmetric real costs $E_k=E_{-k}\ge E_0$ the infimum
over all such phase tuples with $U>0$ satisfies
\[
 \inf_{U>0}\frac{\sum_{k=0}^{n-1}\mu_k E_k-E_0}{U}
 =\min_{1\le k<n}\frac{E_k-E_0}{|1-\omega^k|^2}.
\]
Indeed $\sum_{k=0}^{n-1}\mu_k|1-\omega^k|^2=U+|1-Z|^2$. For sharpness
choose a minimizing $k$ and take
$y_j=\exp\big(\mathrm i\delta(\cos(2\pi jk/n)-1)\big)$.
To order $\delta^2$ only $\pm k$ carry mass away from zero
and $1-Z=O(\delta^2)$, also for $2k=n$.

\begin{proposition}[Sharp contraction of a regular polygon]\label{prop:polygon}
Let $n\ge3$, $\theta=\pi/n$, $m=1-2/n$ and
$c=(\cos\theta-m)/(1-m^2)$. For $0\le a\le1$,
\begin{equation}\label{tr:polygon}
 \sup_{U>0}\frac{\operatorname{dist}(Z,(1-aU)\mathcal T_n)}U
 =\max\{0,a\cos\theta-c,a-1/2\},
\end{equation}
where we vary the $n$ phases subject to the product constraint.
\end{proposition}
\begin{proof}
Taking $n-1$ phases equal to $\mathrm e^{\mathrm i\theta}$
and one opposite gives $Z=m\mathrm e^{\mathrm i\theta}$.
Projection onto the edge normal gives $a\cos\theta-c$ as a lower
bound. Taking two conjugate phases tending to $1$ and all others
equal to $1$ gives $a-1/(1+Z)\to a-1/2$.

\emph{One exceptional phase.}
Let $b$ be the maximum in \eqref{tr:polygon}. By symmetry and
supporting lines it suffices to show
\begin{equation}\label{eq:phase-support}
 \operatorname{Re}(\mathrm e^{-\mathrm i\phi}Z)
             +(a\cos\phi-b)U\le\cos\phi,\qquad 0\le\phi\le\theta .
\end{equation}
Maximize the left side over phases of product one.
Since $Z\in\mathcal T_n$, we may assume $U>0$ and
$0<a\cos\phi-b\le a-b\le1/2$. The gradient
$\mathrm e^{\mathrm i\phi}-2(a\cos\phi-b)Z$ is then nonzero.
Opposite rotations of $z_j,z_k$ give the variation
$\mathrm i(z_j-z_k)/n$. Thus all differences are parallel to
the gradient, so all phases lie on one chord. Its endpoint
with negative projection on the gradient occurs once. Indeed,
rotating two copies by $\pm\varepsilon$ adds
$2(\cos\varepsilon-1)/n$ times that endpoint to $Z$, strictly
increasing the objective for small $\varepsilon$.

Up to rotation by powers of $\omega$ and reflection, the repeated
phase is $\mathrm e^{2\mathrm i t/n}$, $0<t\le\pi/2$. Hence
\[
 Z=\mathrm e^{-\mathrm i mt}(\cos t+\mathrm i m\sin t),\quad
 U=(1-m^2)\sin^2 t,\quad
 Z'=-(1-m^2)\sin t\,\mathrm e^{-\mathrm i mt}.
\]
Since $\operatorname{Im}(\overline Z Z')\ge0$, $\arg Z$
increases from $0$ to $\theta$. This representative therefore
maximizes the projection in direction $\phi$.

\emph{The edge.} We have
\[
 \operatorname{Re}(\mathrm e^{-\mathrm i\theta}Z)+cU\le\cos\theta.
\]
Indeed the endpoints give equality and
\[
 \frac{(\operatorname{Re}(\mathrm e^{-\mathrm i\theta}Z)+cU)'}
      {(1-m^2)\sin t\cos t}
 =2c-\frac{\sin(m(\pi/2-t))}{\cos t}
\]
increases with $t$ since $v\cot v$ decreases on $(0,\pi/2)$.
As $a\cos\theta-b\le c$, this proves \eqref{eq:phase-support}
for $\phi=\theta$.

\emph{Between a vertex and an edge.} Put
\[
 X=\frac{|1-Z|^2}{2U},\qquad Y=\frac{\operatorname{Im}Z}{U}.
\]
Since $(1-\operatorname{Re}Z)/U=X+1/2$, it remains to show
\[
 (a-1/2-X)\cos\phi+Y\sin\phi\le b .
\]
A maximum exceeding $b$ must be interior. Indeed $X,Y\to0$ as
$t\to0$, $\phi=0$ is immediate, and $\phi=\theta$ is settled.
For $t=\pi/2$ the left side equals
$(a-1/U)\cos\phi+(m/U)\cos(\theta-\phi)$, increasing in $\phi$.
At an interior maximum the value is positive, so stationarity in
$\phi$ gives $a-1/2>X$ and the squared value
\[
 (a-1/2)^2+X\left(X+Y^2/X-2a+1\right)>b^2\ge(a-1/2)^2 .
\]
The parenthesis is positive. Thus it suffices to show that
$X$ increases strictly and $Y^2/X$ is nondecreasing in $t$,
since the maximizing angle stays interior for nearby $t$.

Write $1-Z=\rho\mathrm e^{-\mathrm i\beta}$. Its tangent has
argument $-mt$, so $\rho,\beta$ increase and $0<\beta<mt$.
In fact $\beta\le2mt/3$. Indeed, $1-Z$ is proportional to
$\int_0^{mt}\sin(v/m)\mathrm e^{-\mathrm i v}\,dv$. For $u=2mt/3$,
\[
 \int_0^{mt}\sin v\sin(u-v)\,dv
 =\tfrac14\cos u\,(\tan u+2\sin u-3u)\ge0,
\]
by $\sec^2u+2\cos u\ge3$. Replacing $\sin v$ by $\sin(v/m)$
preserves the sign since their ratio $\sin(v/m)/\sin v$ decreases
and $\sin(u-v)$ changes sign at $u$. Thus $\beta\le u$, whence
\[
 \frac{d}{dt}\frac{1-\cos\beta}{\rho}
 =\frac{|Z'|}{\rho^2}\big(\cos(mt-2\beta)-\cos(mt-\beta)\big)\ge0.
\]
Since $U=\rho(2\cos\beta-\rho)$, each factor below increases,
\[
 X=\frac{\rho}{2(2\cos\beta-\rho)},\qquad
 \frac{Y^2}{X}=\frac{2(1-\cos\beta)}{\rho}
                   \frac{1+\cos\beta}{2\cos\beta-\rho}.
\]
\end{proof}

\bigskip
\noindent
{\bfseries Acknowledgements.}
We used AI assistance in developing and checking some of the mathematical arguments.  The research of J. Wei is partially supported by GRF of RGC of Hong Kong entitled ``On critical and supercritical Fujita equation''.


\bigskip

\begin{thebibliography}{99}

\bibitem{Baernstein}
A.~Baernstein II,
{A minimum problem for heat kernels of flat tori},
in \emph{Extremal Riemann Surfaces},
Contemp. Math. \textbf{201}, Amer. Math. Soc., Providence, RI,
227--243 (1997).

\bibitem{Bet}
L.~B\'etermin,
\href{https://doi.org/10.1007/s13324-017-0205-5}
{Local optimality of cubic lattices for interaction energies},
\emph{Anal. Math. Phys.} \textbf{9}, 403--426 (2019).

\bibitem{BP}
L.~B\'etermin and M.~Petrache,
\href{https://doi.org/10.1063/1.4995401}
{Dimension reduction techniques for the minimization of theta functions on lattices},
\emph{J. Math. Phys.} \textbf{58}, 071902 (2017).

\bibitem{BST}
L.~B\'etermin, L.~\v{S}amaj and I.~Trav\v{e}nec,
\href{https://doi.org/10.1111/sapm.12533}
{Three-dimensional lattice ground states for Riesz and Lennard-Jones--type energies},
\emph{Stud. Appl. Math.} \textbf{150}, 69--91 (2023).

\bibitem{BL}
X.~Blanc and M.~Lewin,
\href{https://doi.org/10.4171/EMSS/13}
{The crystallization conjecture: a review},
\emph{EMS Surv. Math. Sci.} \textbf{2}, 255--306 (2015).

\bibitem{CKMRV}
H.~Cohn, A.~Kumar, S.~D.~Miller, D.~Radchenko and M.~Viazovska,
\href{https://doi.org/10.4007/annals.2022.196.3.3}
{Universal optimality of the $E_8$ and Leech lattices and interpolation formulas},
\emph{Ann. of Math. (2)} \textbf{196}, 983--1082 (2022).

\bibitem{CP}
C.~Cotar and M.~Petrache,
Equality of the Jellium and Uniform Electron Gas next-order asymptotic terms
for Coulomb and Riesz potentials,
preprint (2019), \href{https://arxiv.org/abs/1707.07664v5}{arXiv:1707.07664v5}.

\bibitem{CS}
R.~Coulangeon and A.~Sch\"urmann,
\href{https://doi.org/10.4310/CNTP.2021.v15.n3.a2}
{Local energy optimality of periodic sets},
\emph{Commun. Number Theory Phys.} \textbf{15}, 489--516 (2021).

\bibitem{HSS}
D.~P.~Hardin, E.~B.~Saff and B.~Simanek,
\href{https://doi.org/10.1063/1.4903975}
{Periodic discrete energy for long-range potentials},
\emph{J. Math. Phys.} \textbf{55}, 123509 (2014).

\bibitem{Kozhberov}
A.~Kozhberov,
\href{https://doi.org/10.1103/PhysRevE.98.063205}
{Electrostatic energy and phonon properties of Yukawa crystals},
\emph{Phys. Rev. E} \textbf{98}, 063205 (2018).

\bibitem{KP}
A.~A.~Kozhberov and A.~Y.~Potekhin,
\href{https://doi.org/10.1103/PhysRevE.103.043205}
{Electrostatic energy of Coulomb crystals with polarized electron background},
\emph{Phys. Rev. E} \textbf{103}, 043205 (2021).

\bibitem{Lau}
A.~B.~Lauritsen,
\href{https://doi.org/10.1063/5.0053494}
{Floating Wigner crystal and periodic jellium configurations},
\emph{J. Math. Phys.} \textbf{62}, 083305 (2021).

\bibitem{Lewin}
M.~Lewin,
\href{https://doi.org/10.1063/5.0086835}
{Coulomb and Riesz gases: The known and the unknown},
\emph{J. Math. Phys.} \textbf{63}, 061101 (2022).

\bibitem{LLS}
M.~Lewin, E.~H.~Lieb and R.~Seiringer,
\href{https://doi.org/10.1103/PhysRevB.100.035127}
{Floating Wigner crystal with no boundary charge fluctuations},
\emph{Phys. Rev. B} \textbf{100}, 035127 (2019).

\bibitem{LN}
E.~H.~Lieb and H.~Narnhofer,
\href{https://doi.org/10.1007/BF01012066}
{The thermodynamic limit for jellium},
\emph{J. Stat. Phys.} \textbf{12}, 291--310 (1975).
\href{https://doi.org/10.1007/BF01040705}{Erratum},
\emph{ibid.} \textbf{14}, 465 (1976).

\bibitem{LWSS}
S.~Luo and J.~Wei,
On Sarnak--Str\"ombergsson conjecture,
preprint (2026), \href{https://arxiv.org/abs/2609.17356}{arXiv:2609.17356}.

\bibitem{LWY}
S.~Luo and J.~Wei,
On exact solutions to three-dimensional Yukawa lattice model
and BCC to FCC phase transitions,
preprint (2026), \href{https://arxiv.org/abs/2610.31456}{arXiv:2610.31456}.

\bibitem{MN}
C.~B.~Muratov and M.~Novaga,
BCC optimality for the three-dimensional Coulomb lattice energy,
preprint (2026), \href{https://arxiv.org/abs/2610.29732}{arXiv:2610.29732}.

\bibitem{MS}
C.~B.~Muratov and T.~M.~Simon,
Wigner crystallization in the plane,
preprint (2026), \href{https://arxiv.org/abs/2612.00414}{arXiv:2612.00414}.

\bibitem{PS}
M.~Petrache and S.~Serfaty,
\href{https://doi.org/10.1017/S1474748015000201}
{Next order asymptotics and renormalized energy for Riesz interactions},
\emph{J. Inst. Math. Jussieu} \textbf{16}, 501--569 (2017).

\bibitem{PSU}
M.~Petrache and S.~Serfaty,
\href{https://doi.org/10.1090/proc/15003}
{Crystallization for Coulomb and Riesz interactions as a consequence of the Cohn--Kumar conjecture},
\emph{Proc. Amer. Math. Soc.} \textbf{148}, 3047--3057 (2020).

\bibitem{RS}
N.~Rougerie and S.~Serfaty,
\href{https://doi.org/10.1002/cpa.21570}
{Higher-dimensional Coulomb gases and renormalized energy functionals},
\emph{Comm. Pure Appl. Math.} \textbf{69}, 519--605 (2016).

\bibitem{SS}
P.~Sarnak and A.~Str\"ombergsson,
\href{https://doi.org/10.1007/s00222-005-0488-2}
{Minima of Epstein's zeta function and heights of flat tori},
\emph{Invent. Math.} \textbf{165}, 115--151 (2006).

\bibitem{Wigner}
E.~Wigner,
\href{https://doi.org/10.1103/PhysRev.46.1002}
{On the interaction of electrons in metals},
\emph{Phys. Rev.} \textbf{46}, 1002--1011 (1934).

\end{thebibliography}
\end{document}